\documentclass[preprint,12pt,authoryear]{elsarticle}
\usepackage{amsmath,amssymb,amsthm}
\usepackage{booktabs}
\usepackage{enumitem}
\usepackage{microtype}
\usepackage{longtable,array}
\usepackage{float}
\usepackage{algorithm,algpseudocode}
\usepackage{placeins}

\usepackage[hidelinks]{hyperref}
\newcommand{\doi}[1]{\href{https://doi.org/#1}{\path{#1}}}
\newtheorem{proposition}{Proposition}
\newtheorem{theorem}{Theorem}
\newtheorem{lemma}{Lemma}

\journal{Computers \& Chemical Engineering}

\begin{document}
\begin{frontmatter}

\title{Parametric-Programming-Inspired Decomposition for Mixed-Integer Linear Bilevel Programs}

\author[udel]{Zhifei Yuliu}
\author[udel]{Dustin Kenefake}
\author[udel]{Marianthi Ierapetritou\corref{cor1}}
\ead{mgi@udel.edu}
\cortext[cor1]{Corresponding author.}
\hypersetup{pdfauthor={Zhifei Yuliu, Dustin Kenefake, Marianthi Ierapetritou}}
\affiliation[udel]{organization={Department of Chemical and Biomolecular Engineering, University of Delaware},
                   addressline={151 Academy St.},
                   city={Newark},
                   postcode={19716},
                   state={Delaware},
                   country={United States}}

\begin{abstract}
Mixed-integer linear bilevel programs arise when hierarchical decisions must account for continuous and discrete follower choices.
Multiparametric programming represents follower responses over critical regions, but constructing a complete representation can be expensive as the number of integer assignments and active-set combinations grows.
We propose parametric-programming-inspired decomposition (PPID), in which the leader problem guides the generation of regional follower descriptions.
Each description pairs a follower-integer assignment with an admissible linear programming basis and provides an affine follower objective value over its critical region.
Conditional comparisons with these values yield an equivalent single-level reformulation.
PPID solves a partial-catalog master, verifies its proposed response using the original follower problem, and generates violated regional comparisons as needed.
The exact master provides a lower bound, and follower verification provides an upper-bound candidate.
We prove finite catalog enrichment and show that exact extraction recovers a violated pair whenever the proposed response is suboptimal for the follower. 
We establish finite convergence under the stated assumptions on exact solves and attainment of the bilevel and master minima.
In numerical solves, a positive separation margin can restrict the master feasible set.
PPID reaches numerical convergence on all 15 small instances and has shorter median runtimes at all five sizes than the multiparametric implementation, which completes 14 runs.
Within one hour, PPID reaches numerical convergence on 52 of 65 generated instances with the tree-based master and on 41 with the full-indicator formulation.
\end{abstract}


\end{frontmatter}

\begingroup
\setlength{\textfloatsep}{14pt plus 3pt minus 3pt}
\setlength{\intextsep}{12pt plus 3pt minus 3pt}
\setlength{\floatsep}{12pt plus 3pt minus 3pt}

\section{Introduction}
\label{sec:introduction}

Bilevel optimization models hierarchical decisions in which the feasible choices of one decision maker depend on the optimizing behavior of another.
The leader chooses a decision while anticipating a response that is optimal for the follower.
In the optimistic setting considered in this work, multiple follower-optimal responses are resolved in favor of the leader; the optimistic convention does not allow the leader to select a response that is suboptimal for the follower \citep{bard1998practical,dempe2002foundations,colson2007overview}.
This work concerns mixed-integer linear bilevel programs, in which continuous and integer variables may occur at both decision levels.
While the hierarchical nature of the bilevel problem is inherently complicated, the follower integer variables can cause more challenges in the feasible and optimal responses due to nonconvexity \citep{moore1990mixed}.
Reformulations based on the Karush-Kuhn-Tucker (KKT) conditions or strong duality cannot be applied directly to characterize the optimality of the mixed-integer follower problem.

Exact methods address this difficulty through several related, rather than mutually exclusive, approaches.
Broad reviews of bilevel optimization and its solution methods are provided by \citet{vicente1994bilevel,colson2007overview,sinha2018review}, while \citet{kleinert2021survey} specifically review mixed-integer programming techniques for bilevel optimization.
Branch-and-bound and branch-and-cut methods combine relaxations with bilevel-specific feasibility tests, branching rules, and valid inequalities.
Representative developments include \citet{audet2007new,fischetti2017new,tahernejad2020branch}, together with separation, intersection-cut, and follower-optimality-cut approaches \citep{lodi2014bilevel,fischetti2018intersection,mattia2023follower}.
The effectiveness of this class of methods depends on the formulation and assumptions.
For example, the framework in \citet{fischetti2017new} allows continuous variables at the upper level provided that they do not appear in the lower-level problem.
This illustrates why the location and role of continuous variables, not merely their presence, matter when comparing methods.

Exact algorithms have also been developed through discrete search, value-function reformulations, and projection-based constructions.
Early work includes algorithms for discrete linear bilevel problems \citep{bard1992discrete,vicente1996discrete}.
\citet{xu2014exact} develop a finite exact algorithm for a class of bilevel mixed-integer linear programs (MILPs) under three simplifying assumptions, while \citet{lozano2017value} formulate lower-level optimality through the follower optimal-value function and develop an exact finite method for a class with integer upper-level variables and mixed-integer follower variables.
More recently, \citet{merkert2022projection} develop an exact projection-based method for a broader mixed-integer class under an additional restriction that continuous upper-level variables do not appear in lower-level constraints, which also ensures attainment under their stated assumptions.

Reformulation-and-decomposition methods instead organize lower-level optimality through an expanded single-level representation and generate selected parts of that representation during optimization.
\citet{saharidis2009resolution} develop a decomposition method based on a restricted master problem and associated slave problems.
\citet{zeng2014solving} develop such a scheme using column-and-constraint generation, in which generated follower integer assignments introduce associated continuous-response optimality blocks.
\citet{yue2019projection} develop a projection-based extension for a class with continuous and integer variables at both levels, including upper-level constraints involving follower variables, under their stated boundedness and feasibility assumptions.
Their projection strategy avoids requiring the relatively complete response property.
A generalized Benders perspective for multilevel mixed-integer optimization is developed by \citet{bolusani2022framework}.
Thus, this class of methods uses the principle of generating the lower-level information only when needed.
The connection to column-and-constraint generation in robust optimization \citep{zhao2012exact,zeng2013solving} is useful at the level of iterative relaxation and enrichment, while the information generated and the corresponding validity arguments depend on the problem being solved.

Parametric programming provides another route to representing follower behavior.
Treating the leader decision as a parameter exposes how lower-level optimal solutions and values change across the parameter domain.
In multiparametric linear programming, an optimal basis defines a response and value expression on an associated critical region \citep{gal1972multiparametric}.
This perspective extends to mixed-integer parametric optimization and to bilevel solution methods \citep{dua2008multiparametric,avraamidou2019multiparametric}.
Parametric integer programming also supports algorithms for discrete bilevel problems \citep{koppe2010parametric}, although its direct application faces a scalability challenge as the number of follower-integer assignments and possible regional descriptions grows.
More recently, \citet{tsai2026prs} introduce Parametric Region Search (PRS), a primal heuristic that selectively explores critical regions to identify high-quality bilevel-feasible solutions without requiring a complete parametric map.

We develop parametric-programming-inspired decomposition (PPID) to build a catalog of regional follower descriptions as needed during optimization.
The algorithm alternates between solving a partial-catalog master and verifying the proposed response through the original follower problem.
When verification identifies a follower-suboptimal response, PPID generates a missing regional comparison to strengthen the master.

The generated representation distinguishes PPID from the specific formulations of \citet{zeng2014solving,yue2019projection}.
Their master problems add continuous-response optimality blocks for selected follower-integer assignments; in the projection-based extension, these blocks apply where the corresponding fixed-integer follower linear program (LP) is feasible.
PPID adds a follower-integer assignment paired with an admissible LP basis.
Each pair supplies an explicit affine follower-value comparison conditional on membership in its critical region.
The methods share selective enrichment of a master relaxation while using different representations of follower optimality.

The contributions of this work are:
\begin{enumerate}[label=(\arabic*),leftmargin=*,itemsep=3pt,topsep=4pt]
\item A finite response-catalog formulation based on follower-integer assignments and admissible LP bases.
Conditional objective comparisons yield an equivalent formulation of the optimistic bilevel problem while retaining the follower variables as decision variables.

\item A decomposition algorithm that selectively strengthens a partial-catalog master through follower verification and regional extraction.
We establish bound validity, the existence and finite recovery of a missing violated pair, and finite global convergence under the stated assumptions, including exact solution and attainment conditions.

\item A tree-based procedure for solving the partial-catalog master that reuses node information as the catalog grows.
The computational study evaluates selective regional generation against a multiparametric implementation using the same MILP solver and assesses the master solution strategy against a single indicator MILP at each master solve.
\end{enumerate}

The remainder of this paper is organized as follows.
Section~\ref{sec:motivating-example} introduces a decentralized supply-chain example and uses it to review the multiparametric programming ideas underlying the proposed method.
Section~\ref{sec:ppid} develops PPID and presents its main theoretical properties.
Section~\ref{sec:master-tree} describes the tree-based procedure for solving the master problem.
Section~\ref{sec:illustrative-examples} presents illustrative examples and the computational evaluation to assess the algorithm's scalability.
Finally, Section~\ref{sec:conclusion} summarizes the main findings, limitations, and directions for future work.

\section{Problem formulation and the multi-parametric programming approach}
\label{sec:motivating-example}

This section introduces the bilevel problem class through a decentralized supply-chain example and reviews the existing multiparametric solution approach.
Subsection~\ref{subsec:problem-and-example} presents the motivating example and its mathematical formulation.
Subsection~\ref{subsec:multiparametric-solution} then summarizes how the existing method constructs and substitutes a complete regional representation of the follower response.

\subsection{Motivating example and bilevel problem formulation}
\label{subsec:problem-and-example}

We begin with the decentralized supply chain shown in Figure~\ref{fig:supply-chain}, consisting of two supply nodes and two retail nodes.
The leader selects the supply-node openings $x^{\mathsf{Z}} = \left( x_{1}^{\mathsf{Z}},x_{2}^{\mathsf{Z}} \right)$ and installed capacities $x^{\mathsf{R}} = \left( x_{1}^{\mathsf{R}},x_{2}^{\mathsf{R}} \right)$.
After observing these decisions, the follower selects the retail-node activations $y^{\mathsf{Z}} = \left( y_{1}^{\mathsf{Z}},y_{2}^{\mathsf{Z}} \right)$ and the shipment quantities $y^{\mathsf{R}} = \left( y_{1}^{\mathsf{R}},y_{2}^{\mathsf{R}},y_{3}^{\mathsf{R}},y_{4}^{\mathsf{R}} \right)$ on the four routes shown in the figure.
Figure~\ref{fig:supply-chain} displays the network structure and shipment variables, while the numerical data are summarized in Table~\ref{tab:supply-chain-data}.

The leader incurs supply-node opening and capacity costs and earns revenue from the total quantity supplied.
The follower balances retail-node activation costs against the route-specific net revenues from the shipments it receives.
Because the follower's preferred operating plan depends on the capacities installed by the leader, the leader must anticipate this response when making its investment decisions.

\begin{figure}[!htbp]
\centering
\includegraphics[width=0.74\linewidth,height=0.30\textheight,keepaspectratio]{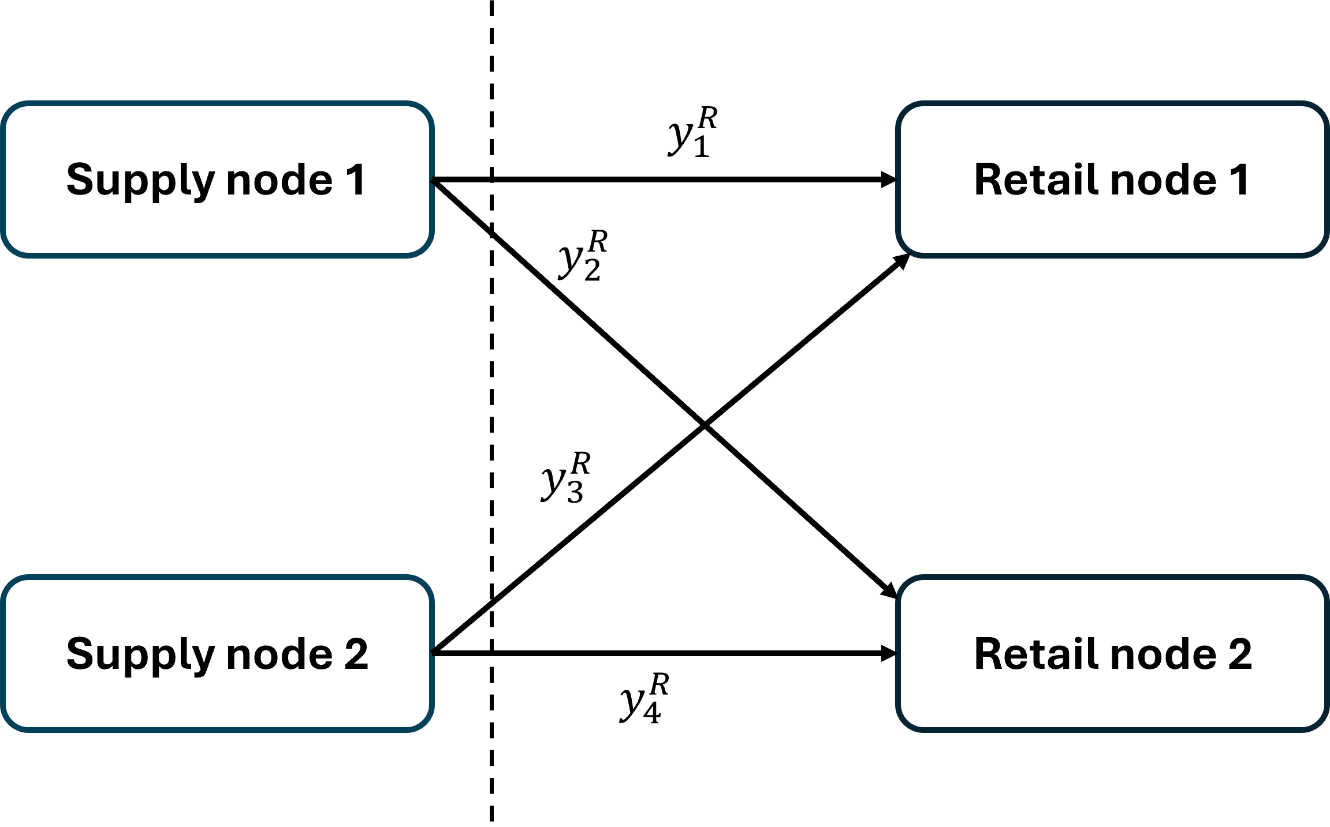}
\caption{Network structure of the motivating supply-chain example. The arrows are labeled by the shipment variables. Numerical parameters are summarized in Table~\ref{tab:supply-chain-data}.}
\label{fig:supply-chain}
\end{figure}
\FloatBarrier

\begin{table}[H]
\centering
\caption{Numerical data for the motivating supply-chain example.}
\label{tab:supply-chain-data}
\small
\setlength{\tabcolsep}{4pt}
\begin{tabular*}{\linewidth}{@{\extracolsep{\fill}}lcccccc@{}}
\toprule
\multicolumn{7}{@{}l}{\textbf{(a) Supplier data}}\\
\midrule
Supplier & \multicolumn{2}{c}{Opening cost} & \multicolumn{3}{c}{Unit capacity cost} & Capacity limit\\
1 & \multicolumn{2}{c}{10} & \multicolumn{3}{c}{1.0} & 5\\
2 & \multicolumn{2}{c}{9} & \multicolumn{3}{c}{1.2} & 6\\
\midrule[0.9pt]
\multicolumn{7}{@{}l}{\textbf{(b) Retail market data}}\\
\midrule
\multicolumn{2}{l}{Market} & \multicolumn{3}{c}{Activation cost} & \multicolumn{2}{c}{Maximum demand}\\
\multicolumn{2}{l}{1} & \multicolumn{3}{c}{7} & \multicolumn{2}{c}{4}\\
\multicolumn{2}{l}{2} & \multicolumn{3}{c}{8} & \multicolumn{2}{c}{5}\\
\midrule[0.9pt]
\multicolumn{7}{@{}l}{\textbf{(c) Follower unit net margins}}\\
\midrule
\multicolumn{4}{l}{} & \multicolumn{2}{c}{Market 1} & Market 2\\
\multicolumn{4}{l}{Supplier 1} & \multicolumn{2}{c}{5} & 4\\
\multicolumn{4}{l}{Supplier 2} & \multicolumn{2}{c}{4} & 6\\
\midrule[0.9pt]
\multicolumn{7}{@{}l}{\textbf{(d) System-wide data}}\\
\midrule
\multicolumn{6}{l}{Parameter} & Value\\
\multicolumn{6}{l}{Leader unit sales revenue} & 4\\
\multicolumn{6}{l}{Total installed-capacity limit} & 8\\
\bottomrule
\end{tabular*}
\end{table}

\FloatBarrier

The resulting bilevel problem is given below, with individual objective and constraint rows labeled for reference.

\begin{subequations}
\label{eq:app-supply-bilevel}

\begin{align}
\min_{x,y}\quad
&
10x^{\mathsf Z}_1+9x^{\mathsf Z}_2
+x^{\mathsf R}_1+1.2x^{\mathsf R}_2
-4\sum_{k=1}^{4}y^{\mathsf R}_k
\label{eq:supply-leader-objective}
\\
\text{s.t.}\quad
&
0\le x^{\mathsf R}_1\le5x^{\mathsf Z}_1
\label{eq:supply-node1-capacity}
\\
&
0\le x^{\mathsf R}_2\le6x^{\mathsf Z}_2
\label{eq:supply-node2-capacity}
\\
&
x^{\mathsf R}_1+x^{\mathsf R}_2\le8
\label{eq:supply-total-capacity}
\\
&
x^{\mathsf Z}\in\{0,1\}^2
\label{eq:supply-leader-domain}
\\
&
y\in\mathcal R_{\mathrm{SC}}(x).
\label{eq:supply-reaction-membership}
\end{align}

\begin{align}
\mathcal R_{\mathrm{SC}}(x)
:=
\arg\min_{\tilde y}\quad
&
7\tilde y^{\mathsf Z}_1+8\tilde y^{\mathsf Z}_2
-5\tilde y^{\mathsf R}_1-4\tilde y^{\mathsf R}_2
-4\tilde y^{\mathsf R}_3-6\tilde y^{\mathsf R}_4
\label{eq:supply-follower-objective}
\\
\text{s.t.}\quad
&
\tilde y^{\mathsf R}_1+\tilde y^{\mathsf R}_3
\le4\tilde y^{\mathsf Z}_1
\label{eq:supply-retail1-limit}
\\
&
\tilde y^{\mathsf R}_2+\tilde y^{\mathsf R}_4
\le5\tilde y^{\mathsf Z}_2
\label{eq:supply-retail2-limit}
\\
&
\tilde y^{\mathsf R}_1+\tilde y^{\mathsf R}_2
\le x^{\mathsf R}_1
\label{eq:supply-node1-shipment}
\\
&
\tilde y^{\mathsf R}_3+\tilde y^{\mathsf R}_4
\le x^{\mathsf R}_2
\label{eq:supply-node2-shipment}
\\
&
\tilde y^{\mathsf R}\in\mathbb R_+^4,
\qquad
\tilde y^{\mathsf Z}\in\{0,1\}^2.
\label{eq:supply-follower-domain}
\end{align}

\end{subequations}

The leader objective in \eqref{eq:supply-leader-objective} minimizes the negative of the leader's profit.
The terms $10x_{1}^{\mathsf{Z}}$ and $9x_{2}^{\mathsf{Z}}$ are the fixed costs of the supply nodes 1 and 2, while $x_{1}^{\mathsf{R}}$ and $1.2x_{2}^{\mathsf{R}}$ are costs proportional to their installed capacities.
The final term represents revenue earned at a unit sales price of 4 for the quantity purchased by the follower, determined by the follower's problem.
The leader therefore chooses its network investments while anticipating the follower's purchasing decision.
At the strategic planning level, the leader can bring only a limited amount of new capacity online across the two suppliers.
Constraints \eqref{eq:supply-node1-capacity} and \eqref{eq:supply-node2-capacity} require a supplier to be opened before capacity can be installed and impose supplier-specific capacity limits of 5 and 6 units, respectively.
Constraint \eqref{eq:supply-total-capacity} further limits the combined installed capacity to 8 units, requiring the leader to allocate this capacity between the two suppliers.
Finally, \eqref{eq:supply-leader-domain} defines the binary supply-opening decisions.
Constraint \eqref{eq:supply-reaction-membership} requires the operating response selected in the upper-level problem to belong to the follower reaction set $\mathcal R_{\mathrm{SC}}(x)$.

This set is defined by the lower-level problem in \eqref{eq:supply-follower-objective}--\eqref{eq:supply-follower-domain}.
The leader may therefore select among responses that are equally optimal for the follower, but it cannot impose a follower-suboptimal operating plan.
The follower objective in \eqref{eq:supply-follower-objective} minimizes the negative of the follower's profit and includes fixed retail-node activation costs and route-specific net margins from the shipment decisions.
The terms $7{\widetilde{y}}_{1}^{\mathsf{Z}}$ and $8{\widetilde{y}}_{2}^{\mathsf{Z}}$ are the costs of activating retail nodes 1 and 2.
The negative shipment terms represent the revenue from retail sales after accounting for the payment made to the leader and the associated route-specific transportation costs, as shown in Table~\ref{tab:supply-chain-data}(c).
Because the follower minimizes costs minus these net margins, it selects shipments only when their economic benefit justifies the required activation costs.
Constraints \eqref{eq:supply-retail1-limit} and \eqref{eq:supply-retail2-limit} require retail nodes 1 and 2 to be activated before receiving shipments and impose market demand limits of 4 and 5 units, respectively.
These values represent the maximum demand in each market rather than requirements that all demand be satisfied.
Constraints \eqref{eq:supply-node1-shipment} and \eqref{eq:supply-node2-shipment} limit the total shipments leaving each supply node by the capacity installed there by the leader.
Finally, \eqref{eq:supply-follower-domain} defines the nonnegative shipment quantities and binary retail-node activation decisions.

\subsection{Existing multiparametric bilevel solution approach}
\label{subsec:multiparametric-solution}

The multiparametric bilevel solution approach of \citet{avraamidou2019multiparametric} characterizes how the follower's optimal response changes with the leader decision.
The lower-level mixed-integer problem is treated as a multiparametric mixed-integer linear program in which the upper-level decisions act as parameters.
Solving this parametric problem partitions the relevant leader-decision space into critical regions.
A critical region (CR) is a subset of this space over which one parametric follower solution applies.
Within each critical region, the follower decisions and objective value are represented explicitly as functions of the leader decision.
We refer to this solution together with its region of validity as a regional follower description.
The complete construction and assumptions of the existing method are provided by \citet{avraamidou2019multiparametric}, while the formal regional notation used by PPID is introduced in Subsection~\ref{subsubsec:parametric-follower-representation}.

Their approach constructs the complete collection of regional follower descriptions before solving the upper-level problem.
For each description, the corresponding follower response is substituted into the upper-level model together with the critical-region conditions that define where the response is valid.
This produces one independent region-wise single-level optimization problem for each regional description.
The resulting problems are solved, and their objective values are compared to identify the best bilevel candidate.

For the supply-chain problem in \eqref{eq:app-supply-bilevel}, the installed capacities $x^{\mathsf{R}}$ serve as the parameters of the follower problem.
Fixing the retail-node activation decisions leaves an LP in the shipment quantities.
We use the Python Parametric OPtimization Toolbox (PPOPT) \citep{kenefake2022ppopt} to construct the critical regions and corresponding affine responses of these fixed-integer follower LPs.
The computation identifies 10 regional descriptions, whose critical-region definitions and affine responses are reported in \ref{app:supply-chain-regions} of the Supplementary Information (SI).
For each regional description, the follower response is substituted into the upper-level problem and the corresponding critical-region constraints are imposed.
This produces one region-wise upper-level MILP for each description, giving 10 region-wise MILPs in total.

For each region-wise upper-level solution, we solve the original follower MILP at the returned leader decision to verify the substituted follower response.
This calculation illustrates the regional substitution procedure using fixed-integer follower descriptions, rather than constructing the complete representation of globally optimal follower responses.
Table~\ref{tab:cr_substitution_validation_supply_chain} reports the leader objective $F(x,y)$, the follower objective $\psi(y)$ of the substituted regional response, and the optimal follower value $\psi^{\star}(x)$ obtained from this verification problem.
A candidate is accepted only when $\psi(y) = \psi^{\star}(x)$ within numerical tolerance.

CR 9 gives the lowest leader objective before follower verification, but its regional response has follower value $- 19$, while the original follower problem attains $- 22$ at the same leader decision.
The candidate is therefore rejected because its regional response is not optimal for the original follower MILP.
CRs 2 and 3 both return the best accepted solution, with $x^{\mathsf{R}} = (0,5)$ and the follower activating only retail node 2 and purchasing 5 units from supply node 2.
The duplicate result reflects overlapping regional descriptions at a degenerate boundary; the corresponding regional descriptions are reported in \ref{app:supply-chain-regions}.
The validated leader and follower objective values are $- 5$ and $- 22$, respectively.

Constructing this complete representation can become computationally demanding as the number of follower-integer assignments and regional solutions grows.
These limitations motivate the top-down approach developed in Section~\ref{sec:ppid}, in which the leader problem guides the generation of regional follower responses.

\begin{table}[tbp]
\centering
\caption{Region-wise upper-level solutions and follower-optimality checks for the motivating example through multiparametric programming.}
\label{tab:cr_substitution_validation_supply_chain}
\small
\setlength{\tabcolsep}{4pt}
\renewcommand{\arraystretch}{1.15}
\begin{tabular}{@{}cccrrrl@{}}
\toprule
CR
& $x^{\mathsf R}$
& $y^{\mathsf Z}$
& $F(x,y)$
& $\psi(y)$
& $\psi^\star(x)$
& Check \\
\midrule
1  & $(0,0)$ & $(0,0)$ & $0$    & $0$   & $0$   & Accepted \\
2  & $(0,5)$ & $(0,1)$ & $-5$   & $-22$ & $-22$ & Accepted \\
3  & $(0,5)$ & $(0,1)$ & $-5$   & $-22$ & $-22$ & Accepted \\
4  & $(5,0)$ & $(0,1)$ & $-5$   & $-12$ & $-13$ & Rejected \\
5  & $(0,4)$ & $(1,0)$ & $-2.2$ & $-9$  & $-16$ & Rejected \\
6  & $(4,0)$ & $(1,0)$ & $-2$   & $-13$ & $-13$ & Accepted \\
7  & $(0,4)$ & $(1,0)$ & $-2.2$ & $-9$  & $-16$ & Rejected \\
8  & $(5,0)$ & $(1,1)$ & $-5$   & $-9$  & $-13$ & Rejected \\
9  & $(0,6)$ & $(1,1)$ & $-7.8$ & $-19$ & $-22$ & Rejected \\
10 & $(0,5)$ & $(1,1)$ & $-5$   & $-15$ & $-22$ & Rejected \\
\bottomrule
\end{tabular}
\end{table}

\section{Parametric-programming-inspired decomposition}
\label{sec:ppid}

Parametric-programming-inspired decomposition (PPID) uses the regional follower descriptions introduced in Subsection~\ref{subsec:multiparametric-solution} to guide the solution of the bilevel problem.
Each description supplies a reference follower response over a region of leader decisions.
A follower-optimal response cannot have a worse follower-objective value than any reference response that is feasible at the same leader decision.
PPID uses these comparisons to construct a relaxation of the bilevel problem, referred to as the master problem.
Rather than constructing all regional descriptions in advance, PPID maintains a collection of the descriptions generated so far, referred to as the working catalog.
When further iterations are required after initialization, an initial collection of regional descriptions, referred to as the seed catalog, provides the comparisons for the first master problem.
The working catalog is subsequently enlarged as needed to exclude follower-suboptimal responses.
Figure~\ref{fig:ppid-flowchart} illustrates Algorithm~\ref{alg:ppid} (PPID).
The mathematical construction of the regional descriptions and the proofs of catalog equivalence and bound validity are provided in \ref{app:fixed-integer-mplp} and \ref{app:catalog-bound-proofs}, respectively, while the complete pseudocode of Algorithm~\ref{alg:ppid} is provided in \ref{app:initialization-presolve}.

As illustrated in Figure~\ref{fig:ppid-flowchart}, Algorithm~\ref{alg:ppid} is organized around three routines: \textsc{Initialize}, \textsc{SolveMaster}, and \textsc{Extract}.
The procedure begins with \textsc{Initialize}, which establishes the initial bounds and a bilevel-feasible solution, consisting of a feasible leader decision and a corresponding optimal follower response.
When further iterations are required, it also generates the seed catalog (Subsection~\ref{subsec:initialization}).
At each iteration, \textsc{SolveMaster} uses the available regional comparisons to solve a relaxation of the bilevel problem and obtain a lower bound on the best achievable value of the leader objective (Subsection~\ref{subsec:solve-master}).
If this bound reaches the objective value of the best bilevel-feasible solution found so far, that solution is globally optimal.
Otherwise, \textsc{SolveMaster} returns an optimal solution of the current relaxation, consisting of a leader decision and a proposed follower response.
The original follower problem is then solved at this leader decision to determine whether the proposed response is optimal for the follower and to update the best bilevel-feasible solution if a better one is found.
If the proposed response is follower-optimal or the updated upper bound equals the lower bound, global optimality is established.
Otherwise, \textsc{Extract} generates a missing regional comparison, which is added to the working catalog before the next master solve (Subsection~\ref{subsec:verification-extraction}).
The correctness and finite-convergence guarantees of this procedure are established in Subsection~\ref{subsec:ppid-convergence}.

\begin{figure}[!htbp]
\centering
\includegraphics[width=0.84\linewidth,height=0.46\textheight,keepaspectratio]{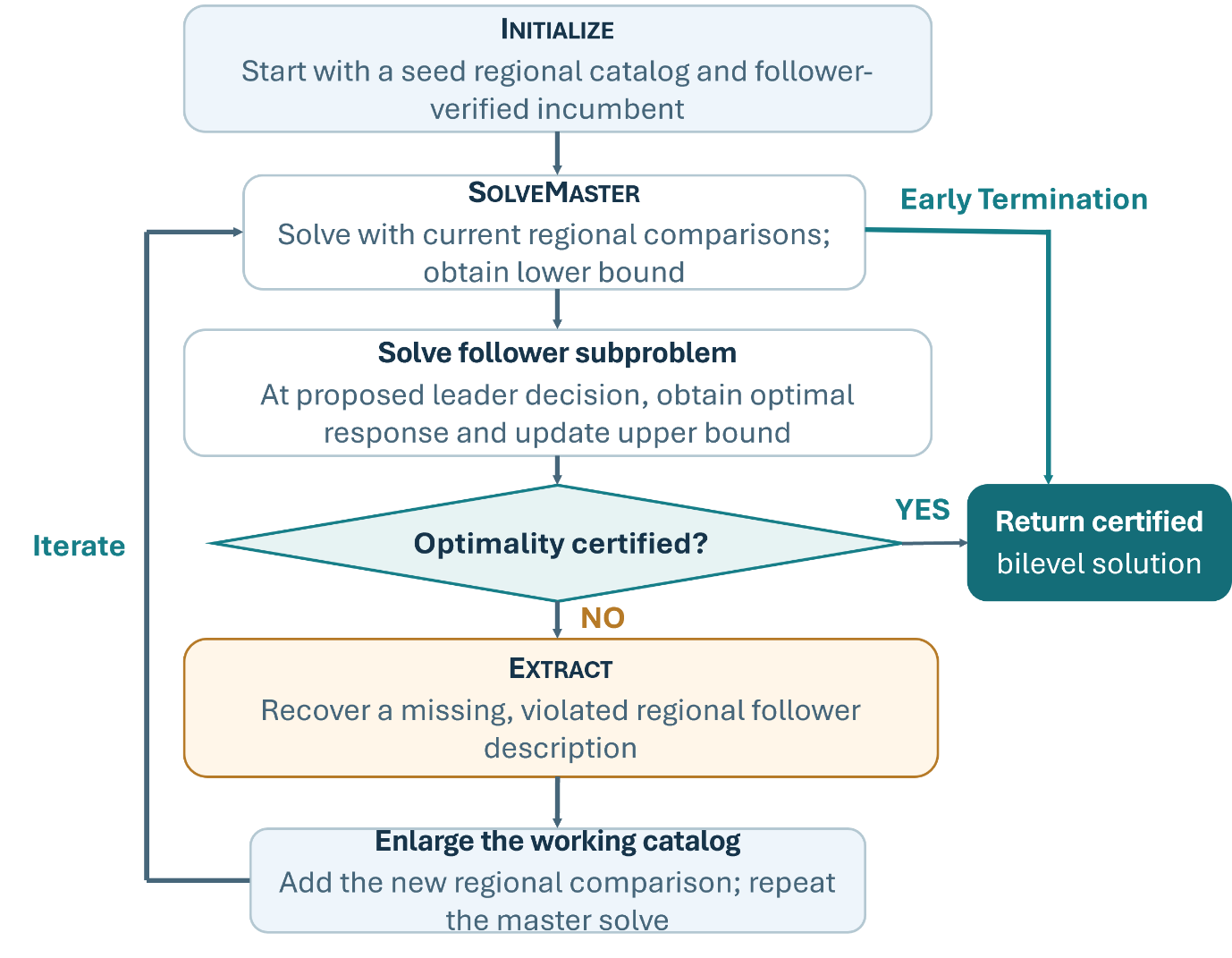}
\caption{High-level flowchart of Algorithm~\ref{alg:ppid} (PPID). The three named routines, \textsc{Initialize}, \textsc{SolveMaster}, and \textsc{Extract}, are shown in small capitals. The master provides a lower bound, while the follower subproblem provides a bilevel-feasible response and an upper-bound candidate. Missing regional descriptions are added to the working catalog only when optimality cannot yet be certified.}
\label{fig:ppid-flowchart}
\end{figure}

\subsection{Problem formulation and initialization}
\label{subsec:initialization}

The purpose of initialization is to obtain initial lower and upper bounds on the bilevel objective and, when further iterations are required, to generate the first regional comparisons used by the master problem.
To explain how these bounds are obtained, we first introduce the general bilevel formulation and distinguish between follower feasibility and bilevel feasibility.
While a follower-feasible response satisfies the follower constraints at a given leader decision, bilevel feasibility additionally requires the leader decision to be feasible and the follower response to be optimal.

\subsubsection{General optimistic bilevel formulation}
\label{subsubsec:general-bilevel-formulation}

Let $x = \left( x^{\mathsf{R}},x^{\mathsf{Z}} \right)$ denote the leader, or upper-level, decision vector, and let $y = \left( y^{\mathsf{R}},y^{\mathsf{Z}} \right)$ denote the follower, or lower-level, decision vector.
The superscripts $\mathsf{R}$ and $\mathsf{Z}$ identify continuous and integer components, respectively.
We restrict attention to formulations whose upper-level feasibility constraints depend only on $x$, although the upper-level objective may depend on both $x$ and $y$.
Constraints in the follower problem that depend on the leader decision are referred to as lower-level linking constraints.
In the supply-chain example, constraints \eqref{eq:supply-node1-shipment} and \eqref{eq:supply-node2-shipment} are linking constraints because the quantities that the follower can purchase are limited by the capacities installed by the leader.

Let $X^{\mathsf{Z}}$ and $Y^{\mathsf{Z}}$ denote the sets of admissible integer assignments for the leader and follower, respectively.
We distinguish between the set of feasible leader decisions $X$, the set of feasible follower responses $\mathcal{P}(x)$ at a given leader decision $x$, and the reaction set $\mathcal{R}(x)$ containing all optimal follower responses at that decision.
The following definitions characterize these sets together with the follower objective $\psi(y)$ and its optimal value $\psi^{\star}(x)$:

\begin{subequations}
\label{eq:general-bilevel-definitions}
\begin{equation}
X:=\left\{x\;\middle|\;B^{\mathsf R}x^{\mathsf R}+B^{\mathsf Z}x^{\mathsf Z}\ge b,\;x^{\mathsf Z}\in X^{\mathsf Z}\right\}.
\label{eq:leader-feasible-set}
\end{equation}
\begin{equation}
\mathcal P(x):=\left\{y\;\middle|\;G^{\mathsf R}y^{\mathsf R}+G^{\mathsf Z}y^{\mathsf Z}\ge g-A^{\mathsf R}x^{\mathsf R}-A^{\mathsf Z}x^{\mathsf Z},\;y^{\mathsf Z}\in Y^{\mathsf Z}\right\}.
\label{eq:follower-feasible-set}
\end{equation}
\begin{equation}
\psi(y):=d^{2\mathsf R\top}y^{\mathsf R}+d^{2\mathsf Z\top}y^{\mathsf Z},
\qquad
\psi^\star(x):=\min_{y\in\mathcal P(x)}\psi(y).
\label{eq:follower-objective-value}
\end{equation}
\begin{equation}
\mathcal R(x):=\arg\min_{y\in\mathcal P(x)}\psi(y)
=\left\{y\in\mathcal P(x)\;\middle|\;\psi(y)=\psi^\star(x)\right\}.
\label{eq:follower-reaction-set}
\end{equation}
\end{subequations}

The matrices $B^{\mathsf{R}}$ and $B^{\mathsf{Z}}$ and the vector $b$ describe the leader's feasibility constraints.
Similarly, $G^{\mathsf{R}}$, $G^{\mathsf{Z}}$, and $g$ describe the follower constraints, with $A^{\mathsf{R}}$ and $A^{\mathsf{Z}}$ specifying how the leader decision affects their right-hand sides.
The vectors $d^{2\mathsf{R}}$ and $d^{2\mathsf{Z}}$ contain the follower objective coefficients. Without loss of generality, the follower objective $\psi(y)$ in \eqref{eq:follower-objective-value} is written independently of the leader decision $x$.
Any additive linear term involving only $x$ is constant for fixed $x$ and can therefore be omitted without affecting the follower's optimal responses.
The optimal value $\psi^\star(x)$ may nevertheless depend on $x$ through the feasible set $\mathcal P(x)$. Its optimal value $\psi^\star(x)$ can vary with $x$ because the feasible set $\mathcal P(x)$ depends on $x$.
While any response in $\mathcal{P}(x)$ satisfies the follower constraints, only responses attaining $\psi^{\star}(x)$ belong to the reaction set $\mathcal{R}(x)$.
The distinction between these two sets allows us to relax the follower-optimality requirement during initialization without removing the follower feasibility constraints.

The optimistic bilevel problem is then formulated as

\begin{equation}
\label{eq:milp-milp-bilevel}
\begin{aligned}
\min_{x,y}\quad
&F(x,y):=c^{\mathsf R\top}x^{\mathsf R}+c^{\mathsf Z\top}x^{\mathsf Z}
+d^{1\mathsf R\top}y^{\mathsf R}+d^{1\mathsf Z\top}y^{\mathsf Z}\\
\text{s.t.}\quad
&x\in X,\qquad y\in\mathcal R(x).
\end{aligned}
\end{equation}

Here, $c^{\mathsf{R}}$ and $c^{\mathsf{Z}}$ are the coefficients associated with the leader's own decisions, while $d^{1\mathsf{R}}$ and $d^{1\mathsf{Z}}$ describe the contribution of the follower decisions to the leader objective.
A pair $(x,y)$ is bilevel-feasible if $x \in X$ and $y \in \mathcal{R}(x)$, and is bilevel-optimal if it also minimizes $F(x,y)$ over all bilevel-feasible pairs.
Under the optimistic convention, if several follower responses are optimal at a given leader decision, the leader may select the one that gives the best upper-level objective value.

All coefficient matrices and vectors are assumed to have rational entries and conformal dimensions, and the sets $X^{\mathsf{Z}}$ and $Y^{\mathsf{Z}}$ are assumed to be finite.
For every $x \in X$ and fixed follower-integer assignment ${\overline{y}}^{\mathsf{Z}} \in Y^{\mathsf{Z}}$, the corresponding continuous follower feasible set may be empty but is bounded whenever nonempty.
These assumptions ensure that the follower attains an optimal solution whenever $\mathcal{P}(x)$ is nonempty.
If $\mathcal{P}(x) = \emptyset$, we set $\psi^{\star}(x) = + \infty$ and $\mathcal{R}(x) = \emptyset$, so no bilevel-feasible pair exists at that leader decision.

\subsubsection{Initial bounds and construction of the seed catalog}
\label{subsubsec:initial-state}

To obtain an initial lower bound, \textsc{Initialize} replaces the requirement $y \in \mathcal{R}(x)$ in \eqref{eq:milp-milp-bilevel} with the weaker requirement $y \in \mathcal{P}(x)$.
The resulting problem, referred to as the high-point relaxation, retains the original objective and all leader and follower feasibility constraints but does not require the follower response to be optimal.
Since every bilevel-feasible pair remains feasible in this relaxation, its minimum objective value cannot exceed the infimum of the original bilevel problem.
When a finite global minimum is attained at $\left( x^{0},y^{0} \right)$, we obtain the initial lower bound $LB^{0}:= F\left( x^{0},y^{0} \right)$.

Although the solution of the high-point relaxation satisfies both the leader and follower feasibility constraints, its follower response $y^{0}$ may not be optimal for the follower.
To check follower optimality and obtain a bilevel-feasible solution, we solve the follower optimization problem defined in \eqref{eq:follower-objective-value} at a fixed leader decision $x$.
We refer to this problem as the follower subproblem, denoted by $\mathrm{SP}(x)$:

\begin{equation}
\label{eq:sp}
\begin{aligned}
\mathrm{SP}(x):\quad\psi^\star(x)=\min_y\quad&\psi(y)\\
\text{s.t.}\quad&y\in\mathcal P(x).
\end{aligned}
\end{equation}

During initialization, we solve $\mathrm{SP}\left( x^{0} \right)$.
Since $y^{0} \in \mathcal{P}\left( x^{0} \right)$, the subproblem is feasible and, under the stated assumptions, admits an optimal response $y^{\star ,0}$.
The pair $\left( x^{0},y^{\star ,0} \right)$ is therefore bilevel-feasible, and its leader objective provides the initial upper bound $UB^{0}:= F\left( x^{0},y^{\star ,0} \right)$.
We store this pair as the incumbent $\left( {\widehat{x}}^{0},{\widehat{y}}^{0} \right):= \left( x^{0},y^{\star ,0} \right)$, representing the best bilevel-feasible solution found so far.

Initialization may establish global optimality using either the incumbent or the high-point solution.
The incumbent is already bilevel-feasible, so it is globally optimal if its objective value attains the lower bound, i.e., $LB^{0} = UB^{0}$.
In contrast, the high-point solution $\left( x^{0},y^{0} \right)$ attains the lower bound by construction but is not necessarily bilevel-feasible.
If $\psi\left( y^{0} \right) = \psi^{\star}\left( x^{0} \right)$, its follower response is also optimal, and hence $\left( x^{0},y^{0} \right)$ is a globally optimal bilevel solution.
This second test is useful because the follower problem may have multiple optimal responses that yield different leader objective values.
Consequently, even when the incumbent obtained from the subproblem does not attain the lower bound, the high-point solution may already be globally optimal.

If neither test establishes global optimality, the response $y^{0}$ admitted by the relaxation is suboptimal for the follower.
The optimal follower response obtained from $\mathrm{SP}\left( x^{0} \right)$ is then used to construct regional comparisons that, when imposed in the master problem, exclude this suboptimal response and may also restrict follower responses at other leader decisions.
We denote the resulting seed catalog by $\mathcal{S}^{1}$.
The mathematical representation of these descriptions and their use in constructing the master problem are developed in Subsection~\ref{subsec:solve-master}, while the procedure for generating them is described in Subsection~\ref{subsec:verification-extraction}.

Once the initial bounds, incumbent, and seed catalog have been obtained, \textsc{Initialize} passes this information to \textsc{SolveMaster} to begin the master iterations.
If initialization has already established global optimality, Algorithm~\ref{alg:ppid} terminates with the corresponding optimal solution without solving a master problem.
The complete initialization procedure, including the handling of cases in which the required starting information cannot be obtained, is provided in \ref{app:initialization-presolve}.

\subsection{\texorpdfstring{Master formulation and solution through \textup{\textsc{SolveMaster}}}{Master formulation and solution through SolveMaster}}
\label{subsec:solve-master}
\label{subsec:master-subproblem-bounds}

The regional descriptions obtained during initialization provide the first opportunity to strengthen the high-point relaxation.
In particular, \textsc{SolveMaster} uses the comparisons associated with the available regional descriptions to exclude follower-suboptimal responses while retaining all bilevel-feasible solutions.
To formulate the master problem, we first establish the mathematical representation of a regional follower description.
We then show that the complete set of regional comparisons is sufficient to enforce follower optimality, and using only the comparisons generated so far leads to a relaxation.

\subsubsection{Regional follower descriptions}
\label{subsubsec:parametric-follower-representation}

Recall from Subsection~\ref{subsec:multiparametric-solution} that a regional follower description represents a follower response over a region of leader decisions.
To use such a description for objective comparisons, we need to determine both the leader decisions at which its reference response is feasible and the corresponding follower objective values.
For this purpose, we fix the follower-integer variables at an assignment ${\overline{y}}^{\mathsf{Z}} \in Y^{\mathsf{Z}}$ and obtain the following continuous follower problem from \eqref{eq:follower-objective-value}:

\begin{equation}
\label{eq:fixed-yZ-parametric-lp}
\begin{aligned}
\phi(x,\overline y^{\mathsf Z}):=\min_{y^{\mathsf R}}\quad&d^{2\mathsf R\top}y^{\mathsf R}\\
\text{s.t.}\quad&G^{\mathsf R}y^{\mathsf R}\ge\theta(x,\overline y^{\mathsf Z}),
\end{aligned}
\end{equation}

where

\begin{equation}
\label{eq:parametric-rhs}
\theta(x,\overline y^{\mathsf Z}):=g-A^{\mathsf R}x^{\mathsf R}-A^{\mathsf Z}x^{\mathsf Z}-G^{\mathsf Z}\overline y^{\mathsf Z}.
\end{equation}

The leader decision $x$ acts as a parameter of this LP through its right-hand side.
Whenever the fixed-integer follower problem is feasible, its full optimal objective value, including the contribution of the fixed integer variables, is

\begin{equation}
\label{eq:fixed-integer-full-value}
\phi(x,\overline y^{\mathsf Z})+d^{2\mathsf Z\top}\overline y^{\mathsf Z}.
\end{equation}

Fixing the follower-integer variables here is only a means of constructing a reference response.
Both the continuous and integer follower variables remain decision variables in the master problem.

Rather than solving the fixed-integer LP separately at every leader decision, we use the basis representation underlying multiparametric linear programming \citep{gal1972multiparametric} to obtain an explicit representation of its optimal response over a region of leader decisions.
Let $p$ denote a set of linearly independent constraint rows, referred to as a row basis, such that $G_{p}^{\mathsf{R}}$ is square and nonsingular.
A subscript $p$ denotes restriction to the selected rows, and $q(p)$ denotes the remaining constraint rows.
Imposing the selected constraints at equality determines a unique continuous response as a function of $x$.
To ensure that this response is optimal for the fixed-integer follower LP whenever it is feasible, we require the basis dual-feasibility condition $\left( G_{p}^{\mathsf{R}} \right)^{- \top}d^{2\mathsf{R}} \geq 0$.
This condition ensures that the dual multipliers associated with the selected rows are nonnegative, with the multipliers associated with the remaining rows set to zero.

A regional description is thus identified by a pair $s = \left( {\overline{y}}^{\mathsf{Z}},p \right)$, specifying both the fixed follower-integer assignment and the selected row basis.
For a pair satisfying the nonsingularity and dual-feasibility conditions, we define the regional continuous response $y_{s}^{\mathsf{R}}(x)$, its full follower objective value $\psi_{s}(x)$, and the corresponding critical region $\mathcal{CR}_{s}$ as

\begin{subequations}
\label{eq:regional-follower-description}
\begin{align}
y_s^{\mathsf R}(x)&=\bigl(G_p^{\mathsf R}\bigr)^{-1}\theta_p(x,\overline y^{\mathsf Z}),
\label{eq:regional-follower-response}\\
\psi_s(x)&=d^{2\mathsf R\top}y_s^{\mathsf R}(x)+d^{2\mathsf Z\top}\overline y^{\mathsf Z},
\label{eq:regional-follower-value}\\
\mathcal{CR}_s&=\left\{x\in X\;\middle|\;G_{q(p)}^{\mathsf R}y_s^{\mathsf R}(x)\ge\theta_{q(p)}(x,\overline y^{\mathsf Z})\right\}.
\label{eq:fixed-integer-critical-region}
\end{align}
\end{subequations}

The affine response in \eqref{eq:regional-follower-response} satisfies the selected basis constraints by construction.
The remaining constraint rows in \eqref{eq:fixed-integer-critical-region} determine the leader decisions at which this response is feasible for the fixed-integer follower LP.
Since the leader decision enters only through the right-hand side, the basis dual-feasibility condition is independent of $x$.
Consequently, the response remains optimal for the fixed-integer follower LP throughout $\mathcal{CR}_{s}$, and $\psi_{s}(x)$ gives its corresponding full follower objective value.
We retain only regional descriptions with nonempty critical regions.
The mathematical justification of this representation is provided in \ref{app:fixed-integer-mplp}.

Although the regional response is optimal for its fixed follower-integer assignment, it is not necessarily optimal for the original follower problem, since other integer assignments may yield better follower objective values.
Nevertheless, wherever the regional response is feasible, its objective value provides a reference against which other follower responses can be compared.
The following subsection explains how these reference values can be used to enforce follower optimality.

\subsubsection{Regional comparisons and full-catalog equivalence}
\label{subsubsec:full-catalog-equivalence}
\label{subsec:full-catalog-reformulation}

Consider a regional description $s$ and a leader decision $x \in X$.
If $x \in \mathcal{CR}_{s}$, the corresponding reference response is feasible for the follower.
Any follower-optimal response must therefore have a follower objective value no greater than that of this reference response.
We express this requirement through the conditional comparison

\[
x\in\mathcal{CR}_s\quad\Longrightarrow\quad\psi(y)\le\psi_s(x).
\]

We refer to a regional pair $s$ as active at $x$ when $x \in \mathcal{CR}_{s}$.
The comparison is imposed only when the pair is active, since outside its critical region the reference response is not necessarily follower-feasible.
Each regional description therefore provides an additional condition that every follower-optimal response must satisfy wherever the description applies.

While an individual regional comparison can exclude some follower-suboptimal responses, it is not necessarily sufficient to enforce follower optimality.
To determine whether the complete collection of regional comparisons is sufficient, we first characterize the set of all admissible regional descriptions.
For a fixed follower-integer assignment ${\overline{y}}^{\mathsf{Z}}$, let $\mathcal{B}\left( {\overline{y}}^{\mathsf{Z}} \right)$ denote the set of all row bases satisfying the nonsingularity and dual-feasibility conditions in Subsection~\ref{subsubsec:parametric-follower-representation} and having nonempty critical regions.
The complete response catalog is defined as

\begin{equation}
\label{eq:response-catalog}
\mathcal S:=\left\{(\overline y^{\mathsf Z},p)\;\middle|\;\overline y^{\mathsf Z}\in Y^{\mathsf Z},\quad p\in\mathcal B(\overline y^{\mathsf Z})\right\}.
\end{equation}

Since there are finitely many follower-integer assignments and finitely many possible row-basis choices, the complete catalog is finite.
Under the assumptions in Subsection~\ref{subsubsec:general-bilevel-formulation}, for every leader decision $x \in X$ and every follower-integer assignment for which the corresponding continuous follower problem is feasible, the catalog contains at least one active regional description attaining the optimal value of that fixed-integer follower problem.
This coverage property is established in \ref{app:fixed-integer-mplp}.
Consequently, minimizing the reference objective values over all active pairs gives the optimal value of the original follower problem:

\begin{equation}
\label{eq:catalog-value-identity}
\psi^\star(x)=\min_{\substack{s\in\mathcal S\\x\in\mathcal{CR}_s}}\psi_s(x),
\qquad\mathcal P(x)\ne\emptyset.
\end{equation}

Equation \eqref{eq:catalog-value-identity} establishes that the complete collection of regional descriptions contains sufficient information to recover the optimal follower value at any feasible leader decision for which a follower response exists.
We can therefore replace the follower-optimality requirement $y \in \mathcal{R}(x)$ in \eqref{eq:milp-milp-bilevel} with follower feasibility together with the conditional comparisons associated with all pairs in $\mathcal{S}$.
This gives the full-catalog, or monolithic, reformulation

\begin{equation}
\label{eq:full-catalog-reformulation}
\begin{aligned}
\min_{x,y}\quad&F(x,y)\\
\text{s.t.}\quad&x\in X,\qquad y\in\mathcal P(x),\\
&x\in\mathcal{CR}_s\ \Longrightarrow\ \psi(y)\le\psi_s(x),\qquad s\in\mathcal S.
\end{aligned}
\end{equation}

The follower feasibility constraint $y \in \mathcal{P}(x)$ ensures that $\psi(y) \geq \psi^{\star}(x)$, while the complete set of conditional comparisons ensures that $\psi(y) \leq \psi^{\star}(x)$ by \eqref{eq:catalog-value-identity}.
Together, these requirements enforce follower optimality.
Unlike the regional substitution approach reviewed in Subsection~\ref{subsec:multiparametric-solution}, this formulation retains $y$ as an optimization variable rather than substituting a particular regional response.
It therefore preserves the optimistic choice among all follower-optimal responses.
The following proposition establishes the equivalence between the full-catalog reformulation and the original bilevel problem; its proof is provided in \ref{app:catalog-bound-proofs}.

\begin{proposition}[Full-catalog equivalence]
\label{prop:full-catalog-equivalence}
Under the assumptions stated in Subsection~\ref{subsubsec:general-bilevel-formulation}, formulation~\eqref{eq:full-catalog-reformulation} and the optimistic bilevel problem~\eqref{eq:milp-milp-bilevel} have the same feasible pairs $(x,y)$ and the same upper-level objective and are therefore equivalent.
\end{proposition}

When the complete catalog is available, the full-catalog reformulation can be constructed by adding all regional comparisons to the original feasibility constraints and solved jointly over $x$ and $y$.
An activity-indicator formulation of \eqref{eq:full-catalog-reformulation} is provided in \ref{app:catalog-bound-proofs}.
However, constructing and solving the full-catalog reformulation is not a step required by PPID.
Its equivalence to the original bilevel problem instead allows us to establish the validity of a relaxation that uses only a subset of the regional comparisons, as described next.

\subsubsection{Partial-catalog master and lower bound}
\label{subsubsec:partial-master}

The full-catalog equivalence allows us to obtain a relaxation of the bilevel problem by enforcing only the regional comparisons available at the current iteration.
Let $t \geq 1$ index the outer iterations, with initialization corresponding to $t = 0$.
The working catalog $\mathcal{S}^{t} \subseteq \mathcal{S}$ contains the regional descriptions generated so far, starting from the seed catalog $\mathcal{S}^{1}$ obtained during initialization.
The corresponding master problem is formulated as

\begin{equation}
\label{eq:partial-catalog-master}
\begin{aligned}
\mathrm{MP}(\mathcal S^t):\quad\min_{x,y}\quad&F(x,y)\\
\text{s.t.}\quad&x\in X,\qquad y\in\mathcal P(x),\\
&x\in\mathcal{CR}_s\ \Longrightarrow\ \psi(y)\le\psi_s(x),\qquad s\in\mathcal S^t.
\end{aligned}
\end{equation}

Since $\mathcal{S}^{t} \subseteq \mathcal{S}$, the master problem retains the original leader and follower feasibility constraints of \eqref{eq:full-catalog-reformulation} but requires only the comparisons associated with the working catalog.
Every bilevel-feasible solution therefore remains feasible in the master problem, although follower-suboptimal responses may also be admitted.
In particular, an empty catalog recovers the high-point relaxation used during initialization.
If the master problem attains a finite global minimum at $\left( x^{t},y^{t} \right)$, its objective value $LB^{t}:= F\left( x^{t},y^{t} \right)$ provides a valid lower bound on the infimum of the original bilevel problem.
The proof of bound validity is provided in \ref{app:catalog-bound-proofs}.

During each call to \textsc{SolveMaster}, the working catalog remains fixed.
Since the master problem is a relaxation of the bilevel problem, any valid lower bound on its objective value also provides a lower bound on the bilevel infimum.
As in initialization, if this lower bound reaches the objective value of the current bilevel-feasible incumbent, the incumbent is globally optimal.
Thus, \textsc{SolveMaster} may establish global bilevel optimality without completing the master optimization.
Otherwise, upon solving the master problem to global optimality, the routine returns the leader decision $x^{t}$, the proposed follower response $y^{t}$, and the lower bound $LB^{t}$.

Although $\left( x^{t},y^{t} \right)$ is optimal for the current master problem, it is not necessarily bilevel-feasible because the available regional comparisons may not be sufficient to enforce follower optimality.
As in initialization, we therefore solve the follower subproblem $\mathrm{SP}\left( x^{t} \right)$ to check whether the proposed response is optimal for the follower and to obtain a potentially better bilevel-feasible solution.
These operations are described in the following subsection.
Section~\ref{sec:master-tree} develops the active/inactive tree and best-bound procedure used to implement \textsc{SolveMaster}, while the complete pseudocode of Algorithm~\ref{alg:ppid}, including the handling of other termination outcomes, is provided in \ref{app:initialization-presolve}.

\subsection{Follower verification and regional extraction}
\label{subsec:verification-extraction}
\label{subsec:ppid-loop}

When \textsc{SolveMaster} returns an optimal solution of the current master problem without establishing global bilevel optimality, we need to determine whether its proposed follower response is optimal for the follower.
We refer to this optimality check as follower verification.
Since the master solution already satisfies the leader and follower feasibility constraints, successful follower verification establishes its bilevel feasibility.
If global optimality cannot yet be established, \textsc{Extract} uses the information obtained from the follower subproblem to construct additional regional comparisons for the master problem.

\subsubsection{Follower subproblem and optimality tests}
\label{subsubsec:follower-verification}

Following the same procedure as in initialization, we solve the follower subproblem \eqref{eq:sp} at the leader decision $x^{t}$ returned by \textsc{SolveMaster}.
Let $y^{\star ,t}$ denote an optimal solution of $\mathrm{SP}\left( x^{t} \right)$.
Comparing the follower objective value $\psi\left( y^{t} \right)$ of the response selected by the master with the optimal follower value $\psi^{\star}\left( x^{t} \right)$ determines whether the master solution is bilevel-feasible.

Solving the follower subproblem also provides a new bilevel-feasible pair $\left( x^{t},y^{\star ,t} \right)$, since $x^{t} \in X$ and $y^{\star ,t} \in \mathcal{R}\left( x^{t} \right)$.
Its leader objective provides an upper-bound candidate $UB_{SP}^{t}:= F\left( x^{t},y^{\star ,t} \right)$.
Because this new solution may not improve the incumbent, we replace the incumbent only if the new solution gives a smaller leader objective value and otherwise retain the previous incumbent.
Denoting the resulting incumbent by $\left( {\widehat{x}}^{t},{\widehat{y}}^{t} \right)$, the updated upper bound is $UB^{t}:= \min\left\{ UB^{t - 1},UB_{SP}^{t} \right\}$.
The proof of upper-bound validity is provided in \ref{app:catalog-bound-proofs}.

The two optimality tests introduced during initialization can now be applied using the updated bounds and the current master solution.
If $LB^{t} = UB^{t}$, the incumbent attains the lower bound and is therefore globally optimal.
Alternatively, if $\psi\left( y^{t} \right) = \psi^{\star}\left( x^{t} \right)$, the master solution $\left( x^{t},y^{t} \right)$ is bilevel-feasible.
Since its leader objective equals the lower bound by construction, this solution is globally optimal even if the incumbent has not attained the lower bound.
Algorithm~\ref{alg:ppid} terminates with the corresponding optimal solution if either test succeeds.

If neither test establishes global optimality, the response selected by the master is suboptimal for the follower, indicating that the regional comparisons currently included in the master are insufficient to enforce follower optimality at $x^{t}$.
As illustrated in Figure~\ref{fig:ppid-flowchart}, the next step is to obtain an additional regional description whose comparison excludes the current follower-suboptimal solution.

\subsubsection{\texorpdfstring{Constructing a missing regional comparison with \textup{\textsc{Extract}}}{Constructing a missing regional comparison with Extract}}
\label{subsubsec:extract}

The purpose of \textsc{Extract} is to recover a previously ungenerated regional description that provides a comparison violated by the current master solution.
Rather than constructing the complete response catalog, we use the optimal follower response $y^{\star ,t}$ already obtained from the subproblem to identify such a description.
In particular, we fix its integer component at ${\overline{y}}^{\mathsf{Z}}:= y^{\star ,t,\mathsf{Z}}$ and consider the fixed-integer follower LP in \eqref{eq:fixed-yZ-parametric-lp}.
Since this integer assignment is obtained from an optimal solution of the original follower subproblem, the full optimal objective value in \eqref{eq:fixed-integer-full-value}, evaluated at $x^{t}$, equals $\psi^{\star}\left( x^{t} \right)$.

To construct a regional description using this assignment, we identify a row basis $p$ satisfying the nonsingularity and dual-feasibility conditions established in Subsection~\ref{subsubsec:parametric-follower-representation}, with the additional requirement that its associated continuous response is feasible at $x^{t}$.
The fixed integer assignment and the selected basis together identify a regional pair $s = \left( {\overline{y}}^{\mathsf{Z}},p \right)$.
Its regional response, full follower objective expression, and critical region are obtained directly from \eqref{eq:regional-follower-response}--\eqref{eq:fixed-integer-critical-region}.

By construction, the resulting critical region contains the current leader decision, i.e., $x^{t} \in \mathcal{CR}_{s}$.
Furthermore, the regional response attains the optimal value of the fixed-integer follower problem at $x^{t}$.
Including the contribution of the fixed integer assignment, we obtain $\psi_{s}\left( x^{t} \right) = \psi^{\star}\left( x^{t} \right) < \psi\left( y^{t} \right)$.
The conditional comparison associated with this pair is therefore violated by the current master solution.
Adding this comparison to the master excludes the current pair $\left( x^{t},y^{t} \right)$ and may also exclude follower-suboptimal responses at other leader decisions within the same critical region, while retaining all bilevel-feasible solutions.

Since the current master solution satisfies every comparison associated with the working catalog $\mathcal{S}^{t}$, a pair whose comparison is violated cannot already belong to $\mathcal{S}^{t}$.
Thus, the recovered regional description provides both a violated comparison and a previously ungenerated pair with which to enlarge the working catalog.

Several optimal row bases may be available at $x^{t}$, particularly in the presence of degeneracy.
It is not necessary for the regional continuous response obtained from the selected basis to coincide with the continuous component of $y^{\star ,t}$.
Provided that the basis satisfies the stated conditions and its response is feasible at $x^{t}$, it attains the same optimal follower objective value and supplies the required violated comparison.
Consequently, it is sufficient to recover one admissible pair rather than enumerate all optimal row bases.

The following proposition establishes that at least one missing pair providing a violated comparison exists whenever the master response is follower-suboptimal.
Its proof and the details of basis recovery and degeneracy handling are provided in \ref{app:extraction}.

\begin{proposition}[Violated-pair existence]
\label{prop:violated-pair-existence}
Under the assumptions stated in Subsection~\ref{subsubsec:general-bilevel-formulation}, let $(x^t,y^t)$ solve $\mathrm{MP}(\mathcal S^t)$.
If $\psi(y^t)>\psi^\star(x^t)$, there exists a pair $s\in\mathcal S\setminus\mathcal S^t$ such that
\begin{equation}
\label{eq:violated-pair-inequality}
x^t\in\mathcal{CR}_s,\qquad\psi_s(x^t)<\psi(y^t).
\end{equation}
\end{proposition}

For a successful call to \textsc{Extract}, let $\Delta\mathcal{S}^{t} \subseteq \mathcal{S} \smallsetminus \mathcal{S}^{t}$ denote the nonempty set of recovered pairs satisfying \eqref{eq:violated-pair-inequality}.
The working catalog is then enlarged to $\mathcal{S}^{t + 1}:= \mathcal{S}^{t} \cup \Delta\mathcal{S}^{t}$, and Algorithm~\ref{alg:ppid} returns to \textsc{SolveMaster} to solve the strengthened master problem.
This completes the iterative procedure illustrated in Figure~\ref{fig:ppid-flowchart}: additional regional descriptions are generated only when the current solution and bounds are insufficient to establish global optimality.

\subsection{Correctness and finite convergence}
\label{subsec:ppid-convergence}

To see why PPID can certify global optimality with a partial catalog, recall that the full-catalog reformulation is equivalent to the bilevel problem (Proposition~\ref{prop:full-catalog-equivalence}).
Omitting some comparisons makes the master a relaxation, so its optimal value is a lower bound.
Solving the follower subproblem at the selected leader decision yields a bilevel-feasible solution and hence an upper bound (Proposition~\ref{prop:bound-validity}).
If the bounds coincide, the incumbent is globally optimal.
A master solution that passes follower verification is itself bilevel-feasible and attains the lower bound.

The key to finite convergence is that the working catalog grows whenever both optimality tests fail.
The master response is then suboptimal for the follower despite satisfying every comparison in $\mathcal S^t$.
It must therefore violate a comparison associated with a new pair (Proposition~\ref{prop:violated-pair-existence}).
Proposition~\ref{prop:finite-exact-extraction} shows how to recover such a pair by a finite search over candidate bases.
Since $\mathcal S$ is finite (Proposition~\ref{prop:finite-response-representation}), this process cannot continue indefinitely.

The following theorem formalizes these arguments for the exact algorithm. \ref{app:initialization-presolve} gives the proof, and Subsection~\ref{subsec:extract-numerical-realization} discusses numerical extraction.

\begin{theorem}[Correctness and finite convergence of PPID]
\label{thm:finite-convergence}
Under the assumptions in Subsection~\ref{subsubsec:general-bilevel-formulation}, suppose \textnormal{\textsc{Initialize}} provides valid initial bounds, a corresponding bilevel-feasible incumbent, and a seed catalog $\mathcal S^1\subseteq\mathcal S$.
In subsequent iterations, let \textnormal{\textsc{Extract}} use the exact all-row procedure of Proposition~\ref{prop:finite-exact-extraction} without truncation.
Assume that returned master solutions are globally optimal for their corresponding master problems, that the lower bounds used in bound-closure tests are valid, and that completed follower solves are exact.
Then the following statements hold.
\begin{enumerate}
\item[(a)] \textit{Correctness of optimality certificates.} If Algorithm~\ref{alg:ppid} terminates by bound closure or by follower-optimality verification of a globally optimal master solution, the returned solution is globally optimal for \eqref{eq:milp-milp-bilevel}.

\item[(b)] \textit{Finite catalog enrichment.} Algorithm~\ref{alg:ppid} performs at most $|\mathcal S\setminus\mathcal S^1|$ catalog enrichments.

\item[(c)] \textit{Finite global termination.} If, in addition, the bilevel problem and every encountered partial-catalog master attain finite minima, and all required master and follower solves terminate exactly in finite time, then Algorithm~\ref{alg:ppid} terminates after finitely many outer iterations with a globally optimal solution.
\end{enumerate}
\end{theorem}

\section{Solving the partial-catalog master problem}
\label{sec:master-tree}
\label{subsec:master-tree-realization}

This section develops \textsc{SolveMaster}, the routine used by the outer PPID procedure to solve the partial-catalog master problem \eqref{eq:partial-catalog-master}.
Unlike the outer PPID procedure, which progressively expands the regional catalog, \textsc{SolveMaster} operates on a fixed working catalog $\mathcal{S}^{t}$.
The master problem still contains conditional regional comparisons, which are handled through an active/inactive tree and a best-bound search.
Subsection~\ref{subsec:active-inactive-tree} introduces the tree and its node problems, while Subsection~\ref{subsec:best-bound-master} presents the best-bound search procedure and its flowchart illustration.

\subsection{Active/inactive tree and node formulation}
\label{subsec:active-inactive-tree}

Figure~\ref{fig:zeta-tree} illustrates the tree obtained by branching on whether each regional comparison applies.
For a pair $s \in \mathcal{S}^{t}$, the comparison $\psi(y) \leq \psi_{s}(x)$ must hold when $x \in \mathcal{CR}_{s}$ and imposes no restriction outside that region.
We introduce a binary activity indicator $\zeta_{s} \in \left\{ 0,1 \right\}$ to represent these alternatives:

\begin{equation}
\label{eq:master-activity-indicators}
\begin{aligned}
\zeta_s=1
\quad&\Longrightarrow\quad
\begin{cases}
x\in\mathcal{CR}_s,\\
\psi(y)\le\psi_s(x),
\end{cases}
\\[1mm]
\zeta_s=0
\quad&\Longrightarrow\quad
x\notin\mathcal{CR}_s,
\qquad s\in\mathcal S^t.
\end{aligned}
\end{equation}

Setting $\zeta_{s} = 1$ enforces critical-region membership and the associated dominance constraint.
Setting $\zeta_{s} = 0$ requires the leader decision to lie outside that region.
Consequently, an applicable comparison cannot be omitted simply by setting its indicator to zero.
The indicator specifies whether the comparison applies, not whether the follower selects the associated regional response.

We denote these active and inactive constraint blocks by $\mathcal{C}_{s}^{1}(x,y)$ and $\mathcal{C}_{s}^{0}(x)$, respectively.
For $s = \left( {\overline{y}}^{\mathsf{Z}},p \right)$, the response $y_{s}^{\mathsf{R}}(x)$ satisfies the basis rows by construction.
Within $X$, the blocks therefore have the algebraic form:

\begin{subequations}
\label{eq:active-inactive-blocks}
\begin{align}
\mathcal C_s^1(x,y):\quad
&\begin{cases}
G^{\mathsf R}_{q(p)}y_s^{\mathsf R}(x)
\ge\theta_{q(p)}(x,\overline y^{\mathsf Z}),\\
\psi(y)\le\psi_s(x),
\end{cases}
\label{eq:active-pair-block}
\\[1mm]
\mathcal C_s^0(x):\quad
&\bigvee_{i\in q(p)}
\left\{
G_i^{\mathsf R}y_s^{\mathsf R}(x)
<\theta_i(x,\overline y^{\mathsf Z})
\right\}.
\label{eq:inactive-region-disjunction}
\end{align}
\end{subequations}

By \eqref{eq:fixed-integer-critical-region}, $x$ belongs to $\mathcal{CR}_s$ whenever all remaining rows are satisfied, including those that hold at equality.
The objective comparison in \eqref{eq:active-pair-block} therefore applies even when one or more of these rows are binding.
The strict inequality in \eqref{eq:inactive-region-disjunction} ensures that the master can set $\zeta_s=0$ only if at least one row is violated.

\begin{figure}[tbp]
\centering
\includegraphics[width=\linewidth]{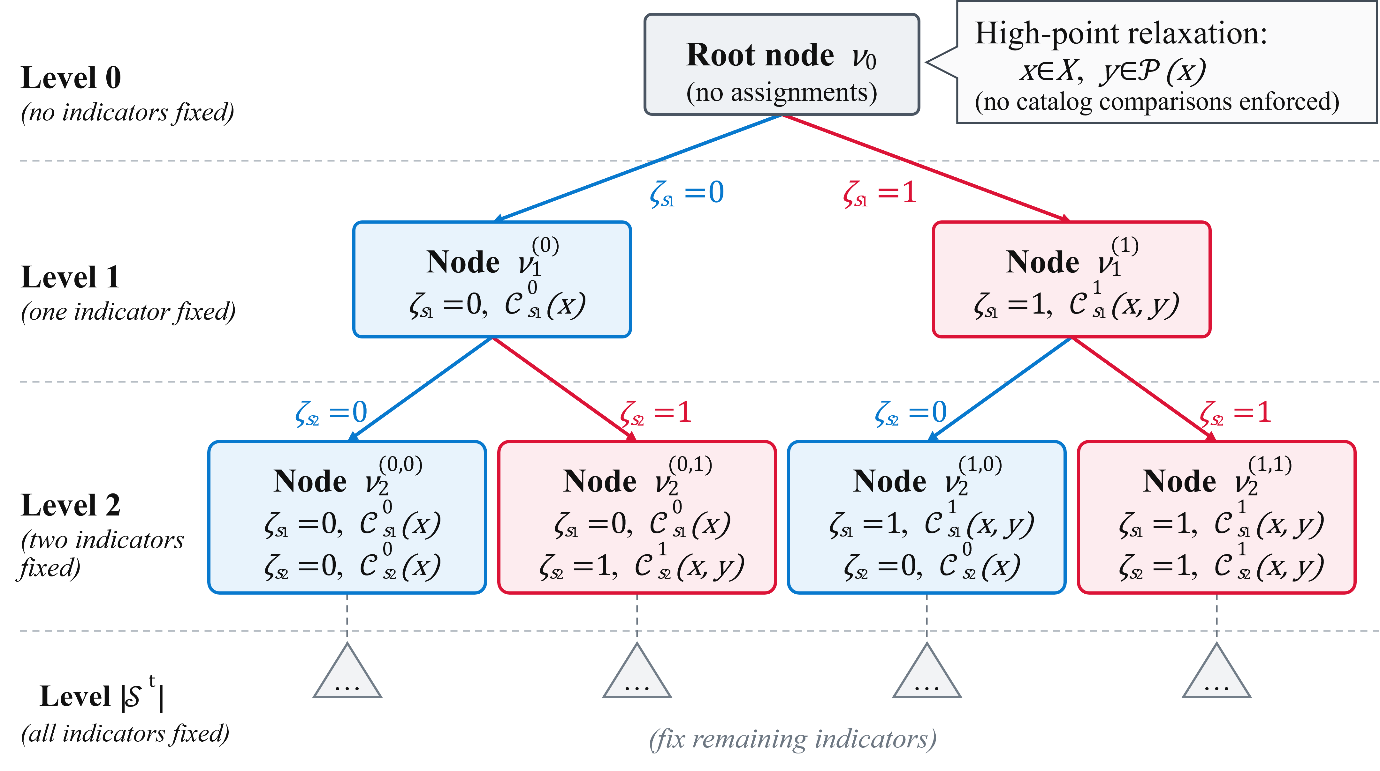}
\caption{Active/inactive tree for a fixed working catalog $\mathcal S^t$. Each branch fixes one activity indicator, and node boxes show the accumulated constraint blocks. Dashed continuations indicate further assignments. The figure does not specify node-processing order.}
\label{fig:zeta-tree}
\end{figure}

Each branch in Figure~\ref{fig:zeta-tree} fixes one previously unassigned activity indicator and adds the corresponding constraint block.
Following a path from the root therefore accumulates the blocks associated with the assignments along that path.
A node $\nu$ records the pairs fixed active in $\mathcal{S}^{1}(\nu)$ and those fixed inactive in $\mathcal{S}^{0}(\nu)$.
It retains the original leader and follower feasibility constraints and imposes these assigned blocks, while comparisons for unassigned pairs are temporarily relaxed.
The node problem is

\begin{equation}
\label{eq:node-problem-compact}
\begin{aligned}
\mathrm{NP}(\nu):\quad \min_{x,y}\quad
&F(x,y)\\
\text{s.t.}\quad
&x\in X,\qquad y\in\mathcal P(x),\\
&\mathcal C_s^1(x,y),\qquad s\in\mathcal S^1(\nu),\\
&\mathcal C_s^0(x),\qquad s\in\mathcal S^0(\nu).
\end{aligned}
\end{equation}

The root has no fixed indicators and corresponds to the high-point relaxation.
A leaf fixes every indicator in the current catalog.
With the exact blocks, the union of the leaf feasible sets equals the feasible set of the partial-catalog master.
An internal-node solution may violate an unassigned comparison, whereas a feasible leaf solution satisfies the current master but does not need to be follower-optimal for the original bilevel problem.

In the numerical implementation, the strict exclusion in \eqref{eq:inactive-region-disjunction} is replaced by the separated inactive block:

\begin{equation}
\label{eq:inactive-separated-block}
\mathcal C_{s,\varepsilon}^{0}(x):\quad
\bigvee_{i\in q(p)}
\left\{
G_i^{\mathsf R}y_s^{\mathsf R}(x)
\le\theta_i(x,\overline y^{\mathsf Z})-\varepsilon_{\mathrm{CR}}
\right\},
\qquad \varepsilon_{\mathrm{CR}}>0.
\end{equation}

The separation parameter $\varepsilon_{\mathrm{CR}}$ in \eqref{eq:inactive-separated-block} sets the minimum violation required in at least one row to declare a pair inactive.
This parameter plays a different role from the solver tolerances used to assess feasibility and optimality.
It enters the constraints directly and can change the feasible set even in exact arithmetic.
Setting $\varepsilon_{\mathrm{CR}}=0$ would relax \eqref{eq:inactive-region-disjunction} by allowing the master to omit an applicable comparison whenever a remaining row is binding.
Positive separation prevents this omission but can exclude leader decisions just outside $\mathcal{CR}_s$.

For a fixed finite working catalog $\mathcal S^t$, the infimum of the separated master approaches that of the exact master \eqref{eq:partial-catalog-master} as $\varepsilon_{\mathrm{CR}}$ approaches zero from above.
If the exact master attains a finite minimum, consider one of its minimizers.
For each pair that is inactive at this minimizer, at least one row satisfies the strict inequality in \eqref{eq:inactive-region-disjunction}.
Since the catalog is finite, all sufficiently small positive margins preserve the feasibility of this minimizer.

The separated master restricts the feasible set of the exact master.
Consequently, if the chosen margin preserves at least one exact master minimizer, the two minima coincide.
By Proposition~\ref{prop:bound-validity}, any valid lower bound on the separated master is then also a lower bound on the bilevel infimum.
A bilevel-feasible incumbent whose objective equals this bound is therefore globally optimal.
The threshold for preserving a minimizer is generally unknown and may depend on the instance and row scaling.
Subsections~\ref{subsec:supply-chain-ppid} and~\ref{subsec:nonattainment-separation} illustrate attainment and nonattainment, respectively.
Subsection~\ref{subsec:app-computational-reporting} reports the separation parameter and solver tolerances used in the experiments.

For a fixed choice of activity blocks, each node stores a lower bound $LB_{\mathrm N}(\nu)$ on the infimum of the corresponding node problem.
A child retains its parent's constraints and adds one activity block, so the parent's lower bound remains valid for the child.
This allows newly created nodes to inherit bounds before their own problems are solved.

The node labels in Figure~\ref{fig:zeta-tree} identify the assignments along each path.
The subscript gives the number of fixed indicators, while the parenthesized superscript lists their values in branching order.
For example, node $\nu_{2}^{(1,0)}$ fixes $\zeta_{s_{1}} = 1$ and $\zeta_{s_{2}} = 0$, so its problem includes $\mathcal{C}_{s_{1}}^{1}$ and $\mathcal{C}_{s_{2}}^{0}$.
Branching on the next pair $s_{3}$ creates nodes $\nu_{3}^{(1,0,0)}$ and $\nu_{3}^{(1,0,1)}$, which add $\mathcal{C}_{s_{3}}^{0}$ and $\mathcal{C}_{s_{3}}^{1}$, respectively, to the inherited constraints.

The illustrated tree represents the possible activity assignments, but the search does not need to generate or solve every node.
During the search, solving an individual node does not necessarily complete the work associated with that node.
An internal node may still require branching on an unassigned pair.
A solved leaf may need to be retained while another open node has a lower bound below its objective value.
The search must therefore distinguish nodes awaiting consideration, nodes whose remaining search has passed to their children, nodes that can be discarded, and nodes recorded at a certified return.

These roles are recorded in a node registry $\mathcal{V}$, together with each node's activity assignments, lower bound $LB_{\mathrm N}(\nu)$, and available solution information.
Each node has one of four registry states:

\begin{enumerate}
\def\labelenumi{\arabic{enumi}.}
\item
  \textsc{Open}: The node remains eligible for selection. This includes unresolved nodes and solved leaves retained for comparison with the remaining search.
\item
  \textsc{Expanded}: The node has been branched on an unassigned indicator. Its children represent the subsequent search, and the parent is no longer selected during the current master call.
\item
  \textsc{Pruned}: The node has been removed from further consideration because infeasibility has been certified or its lower bound satisfies the pruning test.
\item
  \textsc{Closed}: The node is recorded when \textsc{SolveMaster} makes a certified return and is no longer selected during that call.
\end{enumerate}

The registry state therefore describes a node's role in the search, not whether its optimization problem has been solved.
In particular, an \textsc{expanded} node is represented by its children, whereas a \textsc{closed} node is recorded at termination of the current master call.
If the outer algorithm enlarges the catalog, a previously complete assignment may require further branching.
Registry updates between calls are detailed in \ref{app:master-tree-oracle}, while Subsection~\ref{subsec:best-bound-master} specifies the cases governing node selection and state transitions.

\subsection{Best-bound master algorithm}
\label{subsec:best-bound-master}

Algorithm~\ref{alg:solve-master} implements \textsc{SolveMaster} through a best-bound search over the active/inactive tree, as illustrated in Figure~\ref{fig:solvemaster-flowchart}.
Its complete pseudocode is provided in \ref{app:master-tree-oracle}.
At each iteration, it selects an open node with the smallest stored lower bound $LB_{\mathrm N}(\nu)$, using a fixed rule to resolve ties.
The information obtained from processing that node determines whether it is pruned, retained, expanded, or used to certify a return.
Retained nodes and newly created children enter the same open list for subsequent selection.
The search procedure and node-processing interface are described in Subsection~\ref{subsubsec:master-search-procedure}, while Subsection~\ref{subsubsec:master-search-cases} explains the search cases and termination conditions.

\subsubsection{Search procedure and node processing}
\label{subsubsec:master-search-procedure}

We describe the search for the fixed working catalog $\mathcal S^t$ using the exact activity blocks in \eqref{eq:active-inactive-blocks}.
Algorithm~\ref{alg:ppid} supplies the incumbent upper bound $UB$, which remains fixed throughout the call and equals $+\infty$ if no incumbent is available.
The search uses the node bounds to update $LB$, a lower bound on the infimum of the current master \eqref{eq:partial-catalog-master}.
Since this master is a relaxation of the bilevel problem, the search can certify global optimality as soon as $LB$ reaches the objective value of a bilevel-feasible incumbent.

Each node problem \eqref{eq:node-problem-compact} corresponds to one assignment of the activity indicators.
Solving a node problem to optimality establishes its node minimum but does not necessarily solve the master problem \eqref{eq:partial-catalog-master}.
An internal node still leaves some comparisons unenforced, while a solved leaf covers only one complete assignment.
Further branching or comparison with the remaining open nodes may therefore be needed to establish the master optimum.

The selected node is removed from $\mathcal V^{\mathrm{open}}$ and passed to \textsc{ProcessNode}.
This oracle updates the node's lower bound and available solution information.
It does not need to complete the node optimization at every call, but may instead return partial progress that supports further search decisions.
The processing outcome is reported through one of three flags:

\begin{enumerate}
\def\labelenumi{\arabic{enumi}.}
\item
  \textsc{infeasible}: The node problem has been certified infeasible.
\item
  \textsc{solved}: A finite node minimum has been certified, and an attaining solution is stored.
\item
  \textsc{cutoff}: The node minimum has not yet been certified, but a valid lower bound is available. The updated bound allows the search to reassess the node's priority, while its processing information is retained for continuation.
\end{enumerate}

In the numerical implementation, \textsc{ProcessNode} uses an indicator-based MILP formulation solved with Gurobi \citep{gurobi2026manual}.
The current numerical implementation does not use the optional \textsc{cutoff} return described above.
The formulation and implementation details are provided in \ref{app:node-oracle-appendix}.
Algorithm~\ref{alg:solve-master} uses the returned flag and available bounds to decide whether to prune the node, defer unfinished processing, or proceed with branching and optimality checks.
These decisions determine the node's registry state.
In particular, a \textsc{cutoff} return allows the search to use the updated lower bound without completing the node solve.
After reinsertion into the open list, another node may take priority.
Empty minima in Algorithm~\ref{alg:solve-master} are interpreted as $+ \infty$.

\begin{figure}[p]
\centering
\includegraphics[width=0.98\linewidth,height=0.44\textheight,keepaspectratio]{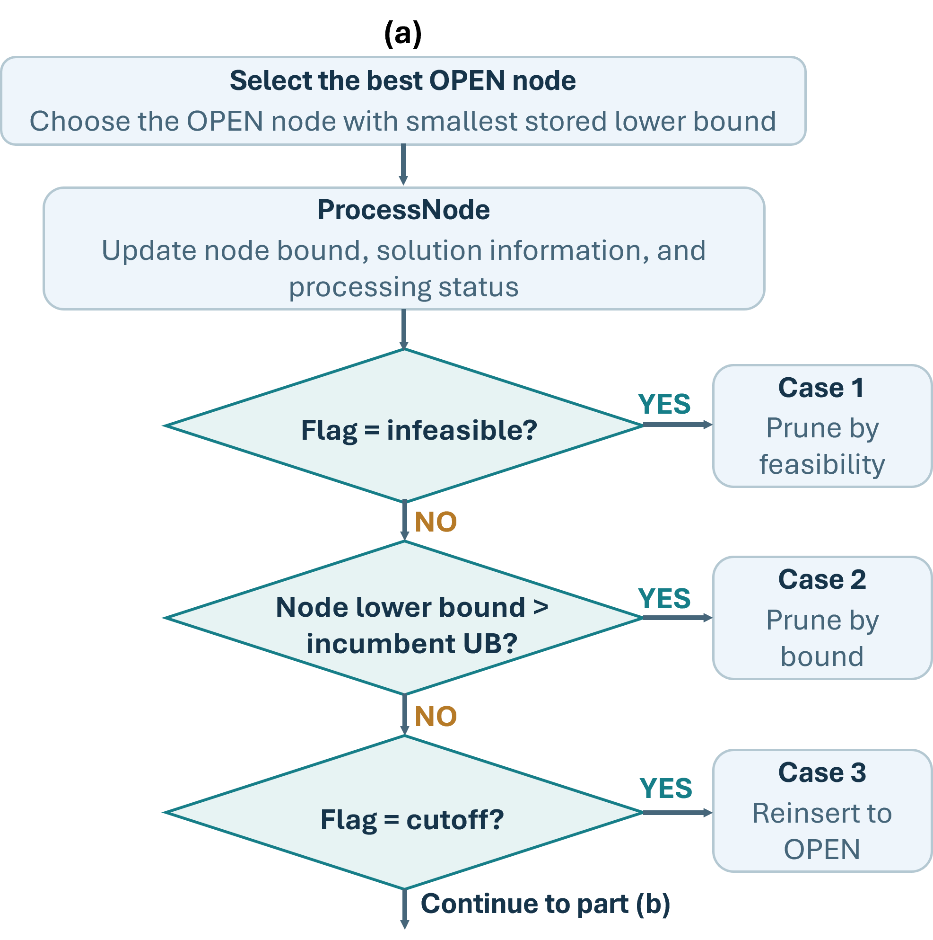}
\par\medskip
{\sffamily\bfseries\scriptsize (b)}
\par\smallskip
\includegraphics[width=0.98\linewidth,height=0.38\textheight,keepaspectratio]{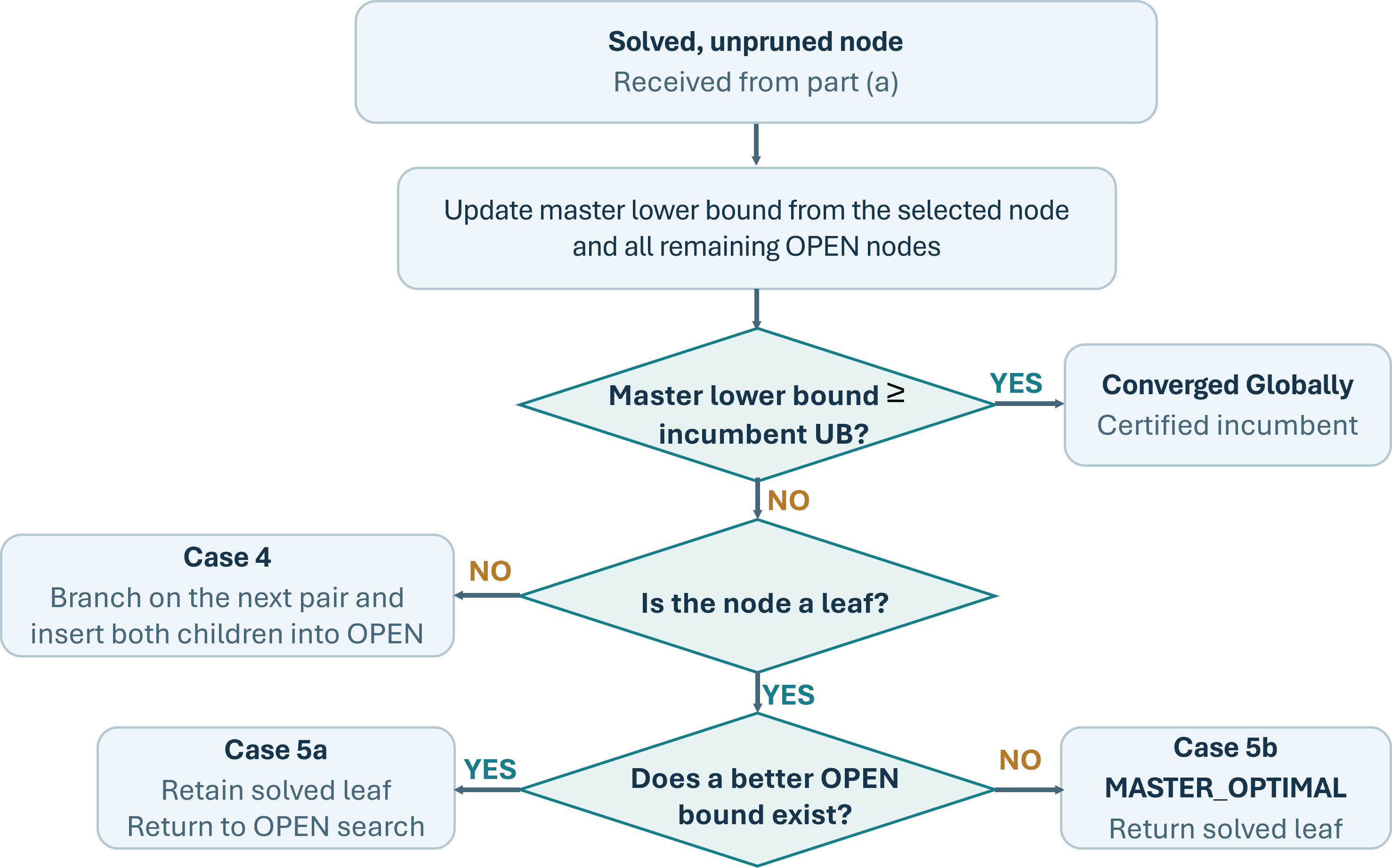}
\caption{Flowchart of Algorithm~\ref{alg:solve-master} (\textsc{SolveMaster}), the best-bound search. (a) Node selection, pruning, and deferred processing (Cases~1--3). (b) Solved-node processing, including bound-closure certification, branching, and master-optimality checks (Cases~4--5).}
\label{fig:solvemaster-flowchart}
\end{figure}

\subsubsection{Search cases and termination}
\label{subsubsec:master-search-cases}

As illustrated in Figure~\ref{fig:solvemaster-flowchart}(a), the master procedure first checks whether the processed node should be pruned or deferred, then uses a solved node to test for termination or continue the search.
Cases~1 and~2 prune a node if it is certified infeasible or its lower bound exceeds $\mathrm{UB}$.
Case~3 allows the search to make use of an updated node lower bound without requiring the node optimization to be completed.
If neither pruning test applies, a \textsc{cutoff} node is reinserted with its updated bound and saved processing information.
Its priority is reassessed against the other open nodes, and processing can resume when it is selected again.

Figure~\ref{fig:solvemaster-flowchart}(b) summarizes the decisions following a solved node.
The routine first determines the smallest lower bound among the selected node and all remaining open nodes.
The master lower bound is then updated by taking the larger of this value and the previously established master lower bound.
Since the exact master is a relaxation of the bilevel problem, its lower bound also provides a lower bound on the bilevel infimum.
If a bilevel-feasible incumbent is available and the updated lower bound reaches its objective value $UB$, no bilevel-feasible solution can improve upon the incumbent.
The search therefore terminates with a certificate of global optimality.
Otherwise, an internal node is expanded in Case~4 by fixing the next unassigned activity indicator.
Its two children inherit the parent's lower bound and enter the open list, while the parent becomes \textsc{expanded}.
Selection then resumes over the entire open list according to the best-bound rule.

A solved leaf has no remaining activity indicators to assign in the current catalog, and its node minimum is already known.
In Case 5, the competing bound $\ell_{\mathrm{comp}}$ is computed as the smallest stored lower bound among the other open nodes and compared with the solved leaf value.
If that competing bound is smaller, Case 5a retains the solved leaf while the search elsewhere continues.
Otherwise, Case 5b returns the leaf solution and its value with status \textsc{master\_optimal}, and Algorithm~\ref{alg:ppid} then performs follower verification.
Thus, Case 3 retains unfinished node processing, whereas Case 5a retains a completed node solution whose optimality over the entire master has not yet been certified.

For the exact activity blocks, Theorem~\ref{thm:app-solve-master-correctness} establishes finite termination of \textsc{SolveMaster} when the master is feasible and attains a finite minimum, its initial bound and registry are valid, any finite supplied upper bound is realized by a bilevel-feasible incumbent, and node processing satisfies its validity and finite-completion contract.
The return is either a global optimizer of the current master or a bound-closure certificate for the incumbent.
The theorem and its line-by-line proof accompany the pseudocode in \ref{app:master-tree-oracle}; the node-processing contract is stated in \ref{app:node-oracle-appendix}.
As illustrated in Subsection~\ref{subsec:nonattainment-separation}, the positive separation margin used in the numerical implementation can restrict the master feasible set and invalidate the lower-bound guarantee for the original bilevel problem.
\section{Illustrative examples and computational experiments}
\label{sec:illustrative-examples}

The following examples illustrate different aspects of the PPID approach.
The motivating example shows the interaction between the outer PPID workflow in Figure~\ref{fig:ppid-flowchart} and the master-search cases in Figure~\ref{fig:solvemaster-flowchart}.
The second example distinguishes an unattained bilevel infimum from the solution obtained using numerical region separation.
The third example illustrates repeated catalog enrichment and the progression of the reported master bound and incumbent.
Finally, Subsection~\ref{subsec:computational-experiments} outlines the computational study of PPID performance and scalability.

All three numerical examples use the separated inactive block in \eqref{eq:inactive-separated-block} with $\varepsilon_{\mathrm{CR}}=10^{-4}$.
We denote the reported separated-master bound by $LB_{\varepsilon}^{t}$ to distinguish it from a lower bound certified for the original problem under exact region exclusion.
The effect of this numerical separation is examined in Subsection~\ref{subsec:nonattainment-separation}.

\subsection{Motivating example}
\label{subsec:supply-chain-ppid}

We return to the motivating example in \eqref{eq:app-supply-bilevel} to illustrate the steps of the PPID workflow in Figure~\ref{fig:ppid-flowchart}.
Initialization generates the seed regional pair; the first master solution fails follower verification and triggers catalog enrichment; and the second master solution passes follower verification and closes the bound gap.
Table~\ref{tab:supply-outer-trace} summarizes the outer iterations and bound updates.
The two master calls are illustrated by their active/inactive trees in Figure~\ref{fig:supply-ppid-tree}, with the corresponding node-processing events reported in Table~\ref{tab:supply-ppid-trace} following the search cases in Algorithm~\ref{alg:solve-master} illustrated in Figure~\ref{fig:solvemaster-flowchart}.

\begin{table}[H]
\centering
\caption{Outer PPID trace for the motivating example. Initialization is denoted by $t=0$.}
\label{tab:supply-outer-trace}
\small
\setlength{\tabcolsep}{5pt}
\renewcommand{\arraystretch}{1.15}
\begin{tabular}{@{}ccrrrrc@{}}
\toprule
$t$
& $|\mathcal S^t|$
& $LB_{\varepsilon}^t$
& $UB^t$
& $\psi(y^t)$
& $\psi^\star(x^t)$
& \shortstack{Pairs\\added}\\
\midrule
0 & --- & $-7.8$ & $-3.8$ & --- & $-22$ & 1\\
1 & 1 & $-5$ & $-3.8$ & $-6$ & $-13$ & 1\\
2 & 2 & $-5$ & $-5$ & $-22$ & $-22$ & 0\\
\bottomrule
\end{tabular}
\end{table}

Initialization replaces the follower-optimality requirement in \eqref{eq:supply-reaction-membership} by follower feasibility and solves the resulting high-point relaxation.
It returns $x^{0,\mathsf{R}} = (0,6)$ and $x^{0,\mathsf{Z}} = (0,1)$ with lower bound $LB^{0} = - 7.8$.
Solving the original follower subproblem \eqref{eq:sp} at this leader's decision gives $y^{\star ,0,\mathsf{R}} = (0,0,0,5)$ and $y^{\star ,0,\mathsf{Z}} = (0,1)$, with follower value $- 22$.
Evaluating the leader objective \eqref{eq:supply-leader-objective} at this verified pair gives the initial incumbent $UB^{0} = - 3.8$.
The initial gap therefore reflects the difference between the response admitted by the relaxation and the response preferred by the follower.

\textsc{Extract} returns the seed pair $s_{1} = \left( {\overline{y}}^{\mathsf{Z}},p_{1} \right)$ with fixed follower-integer assignment ${\overline{y}}^{\mathsf{Z}} = (0,1)$.
The recovered basis $p_{1}$ selects the constraint rows in \eqref{eq:supply-retail1-limit} and \eqref{eq:supply-retail2-limit}, together with the nonnegativity rows for $y_{2}^{\mathsf{R}}$ and $y_{3}^{\mathsf{R}}$ in \eqref{eq:supply-follower-domain}.
Applying \eqref{eq:regional-follower-response}--\eqref{eq:fixed-integer-critical-region} gives the regional response, full follower objective value, and critical region:

\begin{equation}
\label{eq:supply-seed-response}
\begin{aligned}
y_{s_1}^{\mathsf R}(x)&=(0,0,0,5),\\
\psi_{s_1}(x)&=-22,\\
\mathcal{CR}_{s_1}&=\left\{x\in X\;\middle|\;x_2^{\mathsf R}\ge5\right\}.
\end{aligned}
\end{equation}

The initial working catalog is $\mathcal{S}^{1} = \left\{ s_{1} \right\}$.
Details of admissible-basis recovery are provided in \ref{app:extraction}.

\subsubsection{First PPID iteration}
\label{subsubsec:supply-first-iteration}

The first iteration uses the working catalog $\mathcal{S}^{1} = \left\{ s_{1} \right\}$ obtained during initialization.
Applying the active-block definition \eqref{eq:active-pair-block} and the numerical exclusion rule \eqref{eq:inactive-separated-block} to the seed description in \eqref{eq:supply-seed-response} gives

\begin{equation}
\label{eq:supply-s1-blocks}
\begin{aligned}
\mathcal C_{s_1}^{1}:\quad
&x_2^{\mathsf R}\ge5,\qquad \psi(y)\le-22,\\
\mathcal C_{s_1,\varepsilon}^{0}:\quad
&x_2^{\mathsf R}\le5-\varepsilon_{\mathrm{CR}},
\end{aligned}
\end{equation}

where $\varepsilon_{\mathrm{CR}} = 10^{- 4}$. These are alternative blocks for the same pair: a complete activity assignment imposes one of them, not both.

\textsc{SolveMaster} constructs the numerical implementation of the partial-catalog master \eqref{eq:partial-catalog-master} using $\mathcal{S}^{1}$.
Its two leaf problems are instances of \eqref{eq:node-problem-compact}: root-1 adds $\mathcal{C}_{s_{1}}^{1}$, and root-0 adds $\mathcal{C}_{s_{1},\varepsilon}^{0}$, while both retain the original objective and feasibility constraints.
Figure~\ref{fig:supply-ppid-tree}(a) shows these assignments, and Table~\ref{tab:supply-ppid-trace} records their processing sequence.
Markers such as t1-1 identify new node solves, while $\ell_{\mathrm{comp}}$ records the smallest stored lower bound among the other open nodes.

At t1-1, \textsc{ProcessNode} certifies the value $- 5$ for root-1.
The other node still has its inherited lower bound $- 7.8$, so Case 5a of Algorithm~\ref{alg:solve-master} retains the solved leaf in \textsc{open}.
At t1-2, root-0 also has value $- 5$, equal to the competing bound.
Case 5b therefore returns this leaf with status \textsc{master\_optimal}.
The recorded master result is

\begin{equation}
\label{eq:supply-first-master-result}
\begin{aligned}
x^{1,\mathsf R}&=(5,0),
&x^{1,\mathsf Z}&=(1,0),\\
LB_{\varepsilon}^{1}&=-5,
&\psi(y^1)&=-6.
\end{aligned}
\end{equation}

The first master also attains $- 5$ under exact region exclusion.

Algorithm~\ref{alg:ppid} next solves the original follower subproblem \eqref{eq:sp} at the returned leader decision.
The verified response and its objective values are

\begin{equation}
\label{eq:supply-first-follower-result}
\begin{aligned}
y^{\star,1,\mathsf R}&=(4,0,0,0),
&y^{\star,1,\mathsf Z}&=(1,0),\\
\psi^\star(x^1)&=-13,
&F(x^1,y^{\star,1})&=-1.
\end{aligned}
\end{equation}

The master response in \eqref{eq:supply-first-master-result} is therefore follower-suboptimal.
The verified leader value does not improve the incumbent, so $UB^{1} = UB^{0} = - 3.8$.
Neither outer termination test succeeds.

\textsc{Extract} then returns $s_{2} = \left( (1,0),p_{1} \right)$, using the same row basis as the seed pair with the new follower-integer assignment.
Applying \eqref{eq:regional-follower-response}--\eqref{eq:fixed-integer-critical-region} gives

\begin{equation}
\label{eq:supply-second-response}
\begin{aligned}
y_{s_2}^{\mathsf R}(x)&=(4,0,0,0),\\
\psi_{s_2}(x)&=-13,\\
\mathcal{CR}_{s_2}&=\left\{x\in X\;\middle|\;x_1^{\mathsf R}\ge4\right\}.
\end{aligned}
\end{equation}

The pair is active at $x^{1}$ and supplies a comparison violated by $y^{1}$, satisfying \eqref{eq:violated-pair-inequality}.
The catalog is enlarged to $\mathcal{S}^{2} = \left\{ s_{1},s_{2} \right\}$ for the next master call.

\begin{figure}[H]
\centering
\begin{minipage}{0.60\linewidth}
\centering
\includegraphics[width=\linewidth]{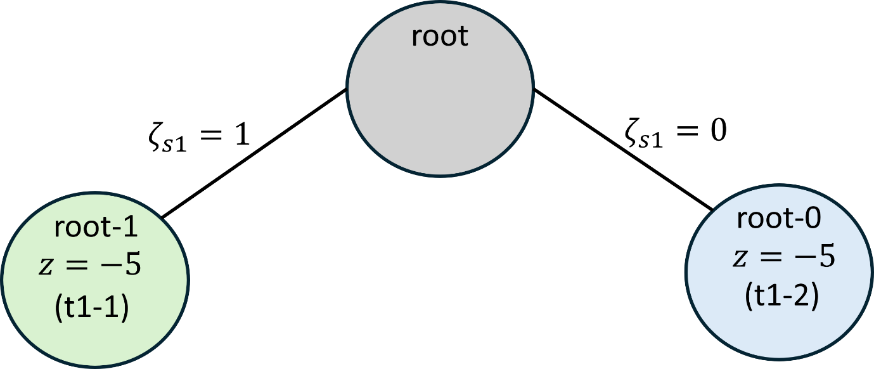}
\par\smallskip
{\small (a) First master call: $\mathcal S^1=\{s_1\}$.\par}
\end{minipage}

\par\medskip

\begin{minipage}{0.94\linewidth}
\centering
\includegraphics[width=\linewidth]{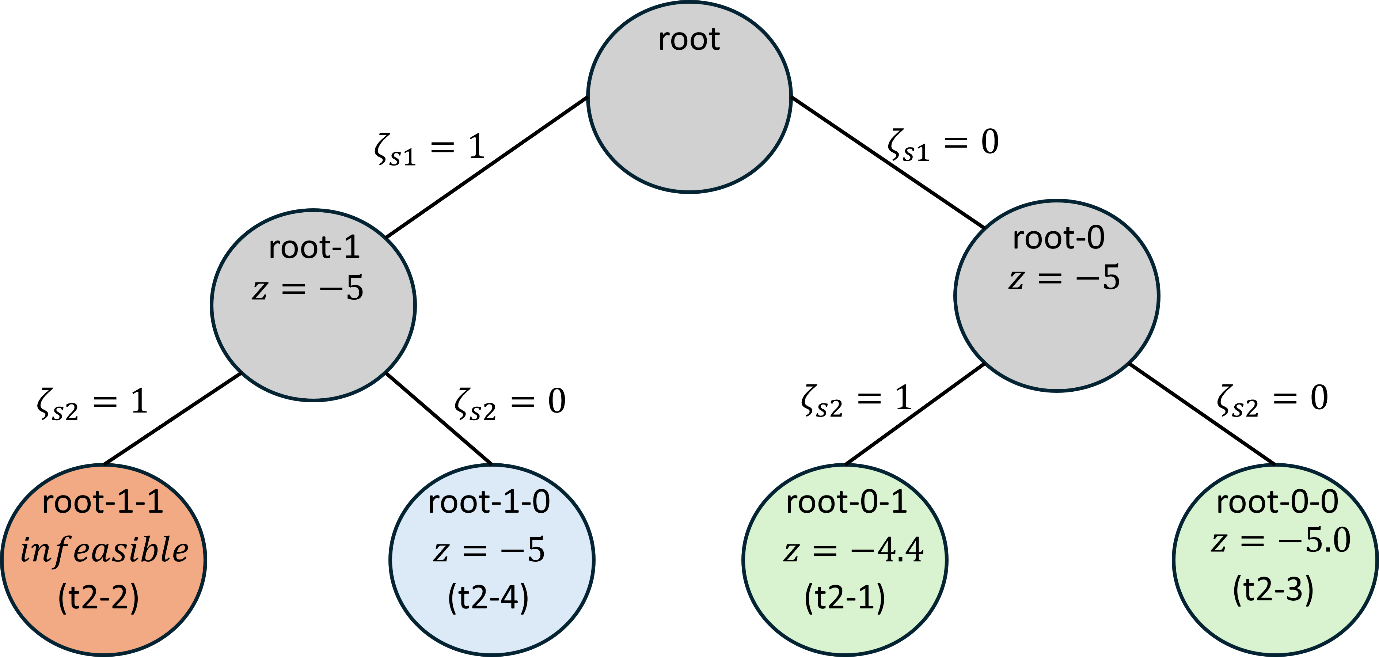}
\par\smallskip
{\small (b) Second master call: $\mathcal S^2=\{s_1,s_2\}$.\par}
\end{minipage}
\caption{Master trees for the motivating example. Parenthesized markers identify new node solves in Table~\ref{tab:supply-ppid-trace}. Edges show activity assignments, not processing order. Node values are rounded in the figure; Table~\ref{tab:supply-ppid-trace} reports the numerical values used in the trace.}
\label{fig:supply-ppid-tree}
\end{figure}

\begin{table}[tbp]
\centering
\caption{Chronological master-node trace for the motivating example. Case numbers refer to Algorithm~\ref{alg:solve-master}.}
\label{tab:supply-ppid-trace}
\footnotesize
\setlength{\tabcolsep}{3.5pt}
\renewcommand{\arraystretch}{1.15}
\begin{tabular}{@{}cllrrcl@{}}
\toprule
\shortstack{Node\\marker}
& Node
& \shortstack{Processing\\flag}
& \shortstack{New node\\value}
& \shortstack{Competing lower\\bound $\ell_{\mathrm{comp}}$}
& Case
& \shortstack{Resulting\\registry state}\\
\midrule
\texttt{t1-1}
& \texttt{root-1}
& \textsc{solved}
& $-5$
& $-7.8$
& 5a
& \textsc{open}\\

\texttt{t1-2}
& \texttt{root-0}
& \textsc{solved}
& $-5$
& $-5$
& 5b
& \textsc{closed}\\

---
& \texttt{root-1}
& \textsc{solved}\textsuperscript{*}
& ---
& $-5$
& 4
& \textsc{expanded}\\

\texttt{t2-1}
& \texttt{root-0-1}
& \textsc{solved}
& $-4.4$
& $-5$
& 5a
& \textsc{open}\\

\texttt{t2-2}
& \texttt{root-1-1}
& \textsc{infeasible}
& $+\infty$
& $-5$
& 1
& \textsc{pruned}\\

\texttt{t2-3}
& \texttt{root-0-0}
& \textsc{solved}
& $-4.99972$
& $-5$
& 5a
& \textsc{open}\\

\texttt{t2-4}
& \texttt{root-1-0}
& \textsc{solved}
& $-5$
& $-4.99972$
& 5b
& \textsc{closed}\\
\bottomrule
\end{tabular}

\par\smallskip
\begin{minipage}{\linewidth}
\footnotesize
New node values represent certified node minima, with $+\infty$ indicating infeasibility. \textsuperscript{*}The certified value $-5$ is reused; no new node solve is performed.
\end{minipage}
\end{table}

\subsubsection{Second PPID iteration and termination}
\label{subsubsec:supply-second-iteration}

The second iteration retains the blocks for $s_{1}$ in \eqref{eq:supply-s1-blocks} and incorporates the newly generated pair $s_{2}$.
Applying \eqref{eq:active-pair-block} and \eqref{eq:inactive-separated-block} to \eqref{eq:supply-second-response} gives its two alternative blocks:

\begin{equation}
\label{eq:supply-s2-blocks}
\begin{aligned}
\mathcal C_{s_2}^{1}:\quad
&x_1^{\mathsf R}\ge4,\qquad \psi(y)\le-13,\\
\mathcal C_{s_2,\varepsilon}^{0}:\quad
&x_1^{\mathsf R}\le4-\varepsilon_{\mathrm{CR}}.
\end{aligned}
\end{equation}

The numerical master is now constructed from \eqref{eq:partial-catalog-master} with $\mathcal{S}^{2} = \left\{ s_{1},s_{2} \right\}$.
Each complete activity assignment selects one block for each pair, giving four possible combinations rather than imposing all four blocks simultaneously.
The corresponding leaf problems use \eqref{eq:node-problem-compact} with the following additional blocks:

\begin{equation}
\label{eq:supply-second-node-blocks}
\begin{aligned}
\texttt{root-0-0}:\quad
&\mathcal C_{s_1,\varepsilon}^{0},\qquad
 \mathcal C_{s_2,\varepsilon}^{0},\\
\texttt{root-0-1}:\quad
&\mathcal C_{s_1,\varepsilon}^{0},\qquad
 \mathcal C_{s_2}^{1},\\
\texttt{root-1-0}:\quad
&\mathcal C_{s_1}^{1},\qquad
 \mathcal C_{s_2,\varepsilon}^{0},\\
\texttt{root-1-1}:\quad
&\mathcal C_{s_1}^{1},\qquad
 \mathcal C_{s_2}^{1}.
\end{aligned}
\end{equation}

These assignments are shown in Figure~\ref{fig:supply-ppid-tree}(b); the trace name root-1-0, for example, corresponds to $\nu_{2}^{(1,0)}$.
The combinations in \eqref{eq:supply-second-node-blocks} need not all be feasible, and their processing order is determined by Algorithm~\ref{alg:solve-master}, not by their order in the display.

At the start of this master call, the retained node root-1 is no longer a leaf because $s_{2}$ remains unassigned.
Its certified value $- 5$ is reused, and Case 4 expands it into two children with inherited lower bound $- 5$.
The unmarked row in Table~\ref{tab:supply-ppid-trace} records this reuse and expansion, which does not require a new node solve.

The four marked leaf solves in Table~\ref{tab:supply-ppid-trace} complete the recorded search.
Node root-0-1 has value $- 4.4$ and is retained under Case 5a because its value exceeds the competing bound $- 5$.
Node root-1-1 is infeasible because its two active blocks are incompatible with the total-capacity constraint \eqref{eq:supply-total-capacity}; Case 1 therefore prunes it.
Node root-0-0 has value $- 4.99972$ and is also retained under Case 5a.
Finally, root-1-0 has value $- 5$, below the remaining competing bound $- 4.99972$.
Case 5b returns it with status \textsc{master\_optimal}, giving

\begin{equation}
\label{eq:supply-second-master-result}
\begin{aligned}
x^{2,\mathsf R}&=(0,5),
&x^{2,\mathsf Z}&=(0,1),\\
y^{2,\mathsf R}&=(0,0,0,5),
&y^{2,\mathsf Z}&=(0,1),\\
LB_{\varepsilon}^{2}&=-5.
\end{aligned}
\end{equation}

The outer algorithm then solves the follower subproblem \eqref{eq:sp} at $x^{2}$.
Verification and the incumbent update give

\begin{equation}
\label{eq:supply-second-verification}
\begin{aligned}
\psi(y^2)&=\psi^\star(x^2)=-22,\\
UB^2&=F(x^2,y^{\star,2})=-5.
\end{aligned}
\end{equation}

The reported bounds coincide, so Algorithm~\ref{alg:ppid} terminates by its outer bound-closure test.
The master response also passes follower verification.
Since the first master also attains $-5$ under exact region exclusion, the final bilevel-feasible solution attains a valid lower bound for the original problem and is therefore globally optimal.

Both master calls return \textsc{master\_optimal}, but PPID terminates only after the second follower solve.
The final solution agrees with the result obtained in Subsection~\ref{subsec:multiparametric-solution}, using one seed pair and one subsequent catalog addition.
The master value remains $- 5$ between iterations; the additional comparison changes the admitted responses and enables the verified incumbent to attain that value.
The retained leaves in the trace are solved candidates under Case 5a, not unfinished node solves under Case 3.
No \textsc{cutoff} return occurs in this run.

\FloatBarrier

\subsection{Nonattainment and numerical region separation}
\label{subsec:nonattainment-separation}

The motivating example has an attained optimum.
The second example illustrates the attainment qualification in Theorem~\ref{thm:finite-convergence}: the follower has an optimal response at every feasible leader decision, but no bilevel-feasible solution attains the upper-level infimum.
Consider

\begin{subequations}
\label{eq:illus-ex1-bilevel}

\begin{align}
\min_{x^{\mathsf R},y^{\mathsf R},y^{\mathsf Z}}\quad
&x_1^{\mathsf R}+x_2^{\mathsf R}+30y^{\mathsf Z}
\label{eq:illus-ex1-upper}\\
\text{s.t.}\quad
&0\le x_1^{\mathsf R}\le10,\qquad
0\le x_2^{\mathsf R}\le10,\nonumber\\
&x_1^{\mathsf R}+x_2^{\mathsf R}\le10,\nonumber\\
&(y^{\mathsf R},y^{\mathsf Z})\in\mathcal R_{\mathrm{NA}}(x).
\nonumber
\end{align}

\begin{align}
\mathcal R_{\mathrm{NA}}(x):=
\arg\min_{\tilde y^{\mathsf R},\tilde y^{\mathsf Z}}\quad
&-2\tilde y^{\mathsf R}-4\tilde y^{\mathsf Z}
\label{eq:illus-ex1-follower}\\
\text{s.t.}\quad
&2\tilde y^{\mathsf R}+2\tilde y^{\mathsf Z}
+x_1^{\mathsf R}+x_2^{\mathsf R}\le10,\nonumber\\
&0\le\tilde y^{\mathsf R}\le6,\qquad
\tilde y^{\mathsf Z}\in\{0,1\}.
\nonumber
\end{align}

\end{subequations}

Both problems in \eqref{eq:illus-ex1-bilevel} depend on the leader decision through $\tau:= x_{1}^{\mathsf{R}} + x_{2}^{\mathsf{R}} \in \lbrack 0,10\rbrack$.
The follower in \eqref{eq:illus-ex1-bilevel} optimally selects $y^{\mathsf{Z}} = 1$ for $\tau \leq 8$.
For $\tau > 8$, this assignment becomes infeasible and the follower selects $y^{\mathsf{Z}} = 0$.
The induced upper-level value is

\begin{equation}
\label{eq:illus-ex1-value}
v(\tau)=
\begin{cases}
30+\tau, & 0\le\tau\le8,\\
\tau, & 8<\tau\le10.
\end{cases}
\end{equation}

Figure~\ref{fig:illus-ex1-value} shows the resulting boundary behavior.
Values on the second branch approach $8$ as $\tau$ decreases to $8$, but the follower's preferred integer assignment at $\tau = 8$ gives $v(8) = 38$.
Thus, the bilevel infimum is $8$, although no bilevel-feasible pair attains it.
The follower optimum remains attained throughout the parameter domain.

\begin{figure}[H]
\centering
\includegraphics[width=0.76\linewidth]
{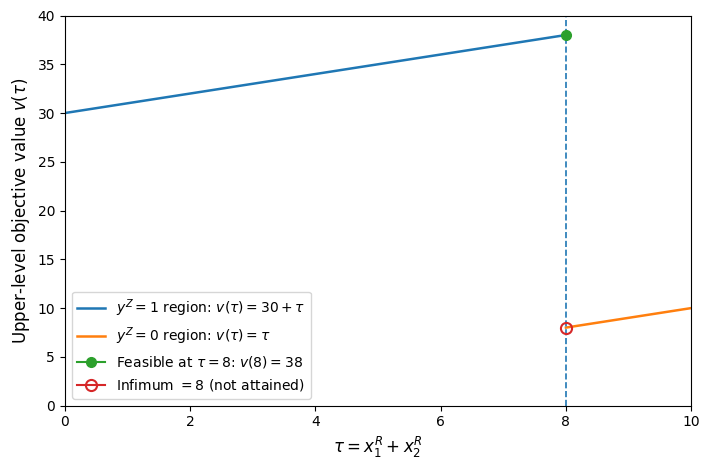}
\caption{Induced upper-level value for the nonattainment example. The filled point is attained; the open point marks the unattained infimum.}
\label{fig:illus-ex1-value}
\end{figure}

The discontinuity in Figure~\ref{fig:illus-ex1-value} reflects the trade-off faced by the leader.
Increasing $\tau$ incurs a direct cost but restricts the feasible set of the follower.
In particular, the leader is willing to incur a cost slightly greater than $8$ to eliminate the follower assignment $y^{\mathsf Z}=1$ and thereby avoid the additional cost of $30$ in \eqref{eq:illus-ex1-upper}.
However, reducing this expenditure to exactly $8$ restores the feasibility of that assignment.
The follower then strictly prefers $(0,1)$ over $(1,0)$, with respective follower objective values of $-4$ and $-2$.
Consequently, an arbitrarily small reduction in the leader's direct expenditure can increase its total cost from a value arbitrarily close to $8$ to $38$.

Initialization in Algorithm~\ref{alg:ppid} gives the high-point lower bound $LB^{0} = 0$ at $x^{0,\mathsf{R}} = (0,0)$.
Solving the follower subproblem \eqref{eq:sp} at this decision returns $\left( y^{\mathsf{R}},y^{\mathsf{Z}} \right) = (4,1)$ and the incumbent $UB^{0} = 30$.
The seed pair $s_{1}$ fixes ${\overline{y}}^{\mathsf{Z}} = 1$ and uses the linking inequality in \eqref{eq:illus-ex1-bilevel} as its basis row.
Applying \eqref{eq:regional-follower-response}--\eqref{eq:fixed-integer-critical-region} gives

\begin{equation}
\label{eq:illus-ex1-seed}
\begin{aligned}
y_{s_1}^{\mathsf R}(x)&=4-\frac{\tau}{2},
&\overline y^{\mathsf Z}&=1,\\
\psi_{s_1}(x)&=\tau-12,
&\mathcal{CR}_{s_1}&=\{x\in X:\tau\le8\}.
\end{aligned}
\end{equation}

For this pair, the nonnegativity row of the regional response determines the relevant exclusion boundary.
The exact inactive block \eqref{eq:inactive-region-disjunction} and its numerical replacement \eqref{eq:inactive-separated-block} give, within $X$,

\begin{equation}
\label{eq:illus-ex1-exclusion}
\begin{aligned}
\mathcal C_{s_1}^{0}(x):\quad
&\tau>8,\\
\mathcal C_{s_1,\varepsilon}^{0}(x):\quad
&\tau\ge8+2\varepsilon_{\mathrm{CR}}.
\end{aligned}
\end{equation}

The strict inequality in \eqref{eq:illus-ex1-exclusion} captures precisely the requirement that the leader must spend more than $8$ to eliminate the unfavorable follower assignment.
With exact exclusion, the partial-catalog master \eqref{eq:partial-catalog-master} containing only $s_1$ already has an unattained infimum of $8$.
This illustrates the attainment condition in Theorem~\ref{thm:finite-convergence}(c), since a finite catalog alone does not ensure the existence of a master optimizer.

To illustrate the role of $\varepsilon_{\mathrm{CR}}$, consider setting it to zero in \eqref{eq:illus-ex1-exclusion}.
The resulting inactive block permits $\tau=8$, even though the regional response in \eqref{eq:illus-ex1-seed} remains feasible at this boundary.
The master can consequently declare $s_1$ inactive and select $y^{\mathsf Z}=0$, obtaining a leader objective of $8$.
This corresponds to the open point in Figure~\ref{fig:illus-ex1-value}.
Solving the original follower problem at the same leader decision restores $y^{\mathsf Z}=1$ and raises the leader objective to $38$, corresponding to the filled point in the figure.
Moreover, the regional comparison needed to reject the proposed response is already present in the working catalog.
The guarantee of a missing violated pair in Proposition~\ref{prop:violated-pair-existence} therefore no longer applies to this modified master.

A strictly positive $\varepsilon_{\mathrm{CR}}$ prevents this incorrect exclusion at the boundary.
For $0<\varepsilon_{\mathrm{CR}}\le1$, the smallest leader expenditure that permits exclusion is $8+2\varepsilon_{\mathrm{CR}}$, at which the unfavorable follower assignment is indeed infeasible.
The resulting leader objective approaches $8$ as $\varepsilon_{\mathrm{CR}}$ approaches zero from above, whereas setting $\varepsilon_{\mathrm{CR}}=0$ yields a verified leader objective of $38$.
This distinction arises even in exact arithmetic.
With $\varepsilon_{\mathrm{CR}}=10^{-4}$, the recorded numerical master returns $x^{1,\mathsf R}=(8.0002,0)$ with value $LB_{\varepsilon}^{1}=8.0002$.
Table~\ref{tab:illus-ex1-trace} reports the resulting numerical trace.

\begin{table}[tbp]
\centering
\caption{Numerical PPID trace for the nonattainment example with
$\varepsilon_{\mathrm{CR}}=10^{-4}$.}
\label{tab:illus-ex1-trace}

\small
\renewcommand{\arraystretch}{1.15}
\setlength{\tabcolsep}{4pt}

\begin{tabular}{@{}c l r r p{0.48\linewidth}@{}}
\toprule
$t$ & Operation & $LB_{\varepsilon}$ & $UB$ & Result \\
\midrule
0
& \textsc{Initialize}
& $0$
& $30$
& Initialization supplies the initial bounds and seed $s_1$. \\

1
& \textsc{SolveMaster}
& $8.0002$
& $30$
& Return \texttt{root-0} with \textsc{master\_optimal};
  the master response has $\psi(y^1)=0$. \\

1
& Subproblem
& $8.0002$
& $8.0002$
& $\psi^\star(x^1)=-1.9998$; update the incumbent
  and terminate the separated run by bound closure. \\
\bottomrule
\end{tabular}
\end{table}

Follower verification through \eqref{eq:sp} replaces the master response $(0,0)$ by $(y^{\star,1,\mathsf R},y^{\star,1,\mathsf Z})=(0.9999,0)$.
Only the continuous follower decision changes, so the leader objective in \eqref{eq:illus-ex1-upper} remains $8.0002$.
The separated run therefore closes its reported numerical gap without generating another pair.

Although the verified solution is bilevel-feasible, a better solution can be obtained by choosing, for example, $\tau=8.0001$.
Equation~\eqref{eq:illus-ex1-value} gives $v(8.0001)=8.0001$, but this decision lies in the interval $8<\tau<8.0002$ excluded by the prescribed separation parameter.
Proposition~\ref{prop:bound-validity} establishes the lower-bound property for the exact partial-catalog master \eqref{eq:partial-catalog-master}.
In the numerical implementation, the accuracy attained at bound closure depends in part on the choice of $\varepsilon_{\mathrm{CR}}$.
In this example, the verified objective exceeds the original bilevel infimum by exactly $2\varepsilon_{\mathrm{CR}}=0.0002$.
In exact arithmetic, this discrepancy can be made arbitrarily small by choosing a sufficiently small positive separation parameter.

In practice, however, the choice of $\varepsilon_{\mathrm{CR}}$ must also account for the numerical tolerances of the solver.
At $\tau=8$, the separated nonnegativity condition in \eqref{eq:illus-ex1-exclusion} becomes $0\le-\varepsilon_{\mathrm{CR}}$, so the magnitude of its violation is precisely $\varepsilon_{\mathrm{CR}}$.
If this margin is too small relative to the solver's feasibility tolerance, the intended exclusion may no longer be reliably enforced.
The choice of $\varepsilon_{\mathrm{CR}}$ therefore involves a trade-off between the accuracy of the separated formulation and the reliable enforcement of region exclusion.
Further discussion of this trade-off is provided in Subsection~\ref{subsec:region-separation-tolerances}, and Subsection~\ref{subsec:app-computational-reporting} reports the numerical settings used in the computational study.

\FloatBarrier

\subsection{Literature example and bound progression}
\label{subsec:literature-bound-progression}

The third example considers the LP-MILP instance in Section~3.3, Equation~(10), of \citet{tsai2026prs}, originally used to illustrate the Parametric Region Search (PRS) primal heuristic.
In the notation of this work, the instance contains two continuous leader variables, one continuous and one binary follower variable, four leader constraints, and five follower constraint rows.
The complete numerical formulation is provided in \ref{app:prs-example}.
The two follower-integer assignments and three admissible row-basis choices give six candidate regional pairs.

This example focuses on the outer PPID iterations rather than the node-level master search examined in Subsection~\ref{subsec:supply-chain-ppid}.
It illustrates selective catalog generation and the progression of the master bound and bilevel-feasible incumbent before convergence.
Table~\ref{tab:prs-outer-trace} summarizes the outer iterations, while Figure~\ref{fig:prs-bound-progression} shows the corresponding bound progression.

Initialization gives $LB^{0} = - 398.2850$, $UB^{0} = 45.0279$, and the first regional pair.
The first three master responses fail follower verification, causing the working catalog to grow by one pair at each iteration.
The fourth master passes follower verification with four regional pairs in the catalog.

\begin{table}[tbp]
\centering
\caption{Outer PPID trace for the literature example.}
\label{tab:prs-outer-trace}
\small
\setlength{\tabcolsep}{4pt}
\renewcommand{\arraystretch}{1.15}
\begin{tabular}{@{}ccrrrrc@{}}
\toprule
$t$
& $|\mathcal S^t|$
& $LB_{\varepsilon}^t$
& $UB^t$
& $\psi(y^t)$
& $\psi^\star(x^t)$
& \shortstack{Pairs\\added}\\
\midrule
0 & --- & $-398.2850$ & $45.0279$ & --- & $-24.9132$ & 1\\
1 & 1 & $-398.2850$ & $45.0273$ & $36.0000$ & $-24.9131$ & 1\\
2 & 2 & $-377.5869$ & $-153.0643$ & $37.0000$ & $5.1496$ & 1\\
3 & 3 & $-303.0794$ & $-283.4922$ & $37.0000$ & $34.3086$ & 1\\
4 & 4 & $-291.7591$ & $-291.7591$ & $36.0934$ & $36.0934$ & 0\\
\bottomrule
\end{tabular}
\end{table}

The catalog size in Table~\ref{tab:prs-outer-trace} increases from one to four pairs over the four PPID iterations.
The final solution is therefore reached using four of the six available regional descriptions, without constructing the complete catalog.

\begin{figure}[tbp]
\centering
\includegraphics[width=0.78\linewidth]
{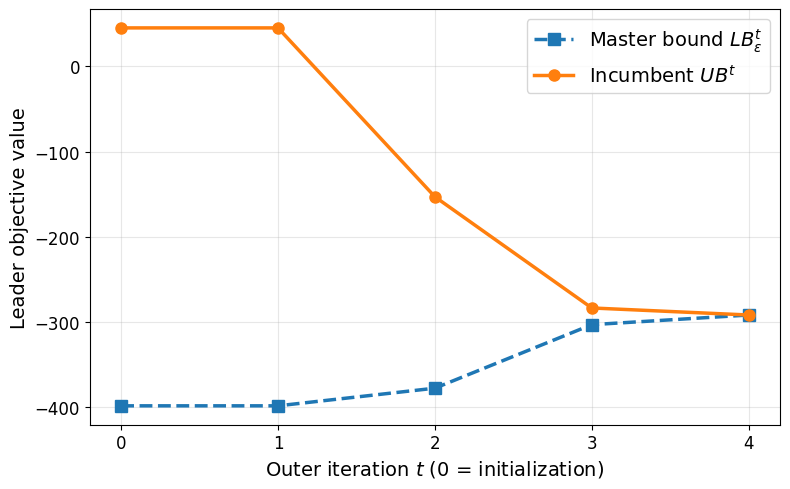}
\caption{Reported separated-master bound and incumbent for the literature example. Iteration~0 denotes initialization.}
\label{fig:prs-bound-progression}
\end{figure}

Figure~\ref{fig:prs-bound-progression} shows that useful progress is available well before final convergence.
The initial bound gap is $443.3129$, decreases to $224.5226$ after iteration 2 and $19.5872$ after iteration 3, and closes in iteration 4.
By the third iteration, the remaining gap is less than five percent of its initial value.
Thus, the reported separated-master bound and bilevel-feasible incumbent provide an anytime measure of numerical progress while the catalog is enriched selectively.
As illustrated in Subsection~\ref{subsec:nonattainment-separation}, however, the positive separation margin can prevent the reported master bound from being a valid lower bound on the original bilevel infimum.

At iteration 4, follower verification gives

\begin{equation}
\label{eq:prs-final-verification}
\psi(y^4)=\psi^\star(x^4)=36.0934,
\end{equation}

and the reported master bound and incumbent objective coincide. The returned solution is

\begin{equation}
\label{eq:prs-returned-solution}
\begin{aligned}
x^{\mathsf R}&=(4.8500,-1.2938),\\
y^{\mathsf R}&=-9.7482,\qquad y^{\mathsf Z}=1,\\
F(x,y)&=-291.7591.
\end{aligned}
\end{equation}

The trajectory reported by \citet{tsai2026prs} stops upon revisiting a previously explored critical region, with leader objective $12.0479$, whereas the PPID run reaches $- 291.7591$ on the same instance.
This comparison concerns the reported trajectories for this example rather than a general performance claim.
The example primarily demonstrates that PPID can approach and reach the final solution through progressive bound improvement while generating only a subset of the available regional descriptions.

\FloatBarrier
\subsection{Computational experiments}
\label{subsec:computational-experiments}

We evaluate PPID on two families of generated instances involving decentralized supply chains (SC) and budgeted asset protection (AP).
The supply-chain family extends the motivating example in Subsection~\ref{subsec:problem-and-example}.
These families are motivated by bilevel formulations for supply-chain design and operations \citep{yue2017stackelberg} and defensive resource allocation \citep{scaparra2008bilevel,zhuang2007balancing}, respectively.
In the supply-chain problems, the leader determines supplier openings and installed capacities, while the follower selects market activations and shipment quantities.
In the asset-protection problems, the leader allocates protection resources to minimize damage, while the follower allocates attack resources to maximize the same damage.
Both families contain continuous and binary variables at both decision levels.
Their formulations and instance-generation procedures are given in Section~\ref{app:computational-details}.

The study comprises 65 instances in three suites.
Suite A compares PPID with explicit multiparametric construction followed by regional optimization on 15 small instances.
These comprise supply chains of sizes $2\times2$ and $3\times3$ and asset-protection problems with 2, 3, and 4 assets, with three instances per size.
Suites B and C examine scalability using square supply chains from $4\times4$ to $8\times8$ and asset-protection problems with 8, 10, 12, 14, and 16 assets, respectively, with five instances per size.
Hereafter, SC$n$ denotes an $n\times n$ supply chain and AP$n$ denotes an asset-protection problem with $n$ assets.

On all 65 instances, we also examine whether the tree-based procedure in Section~\ref{sec:master-tree} reduces total PPID runtime and allows more instances to reach numerical convergence within the time limit.
To solve the partial-catalog master \eqref{eq:partial-catalog-master}, this procedure branches on the activity indicators $\zeta_s$ introduced in \eqref{eq:master-activity-indicators}, solves node problems of the form \eqref{eq:node-problem-compact}, and reuses node information as the working catalog grows.

As a benchmark, we use a full-indicator formulation of the master.
At each iteration $t$, a single MILP determines the activity indicators jointly for all pairs $s\in\mathcal S^t$ in the current working catalog.
Both implementations use the active block \eqref{eq:active-pair-block} for $\zeta_s=1$.
For $\zeta_s=0$, both replace the strict exclusion in \eqref{eq:inactive-region-disjunction} with the separated inactive block \eqref{eq:inactive-separated-block}.
Subsection~\ref{subsec:app-indicator-node} of the Supplementary Information gives the corresponding indicator constraints.

We ran the experiments on a Windows workstation with an Intel Xeon E-2174G processor and 32 GB of RAM, using Gurobi 12.0.3 \citep{gurobi2026manual} with one solver thread and a time limit of 3600 seconds per instance.
Table~\ref{tab:ppid-S1} reports the instance dimensions, and Subsection~\ref{subsec:app-computational-reporting} describes the computational settings and comparison procedure.
Both PPID implementations use the same positive separation parameter in the inactive block, as discussed in Subsection~\ref{subsec:nonattainment-separation}.
Throughout this subsection, convergence refers to satisfaction of the numerical termination criterion.

To characterize the relationship between the leader and follower objectives, we introduce objective alignment.
Using the objective coefficients defined in Subsection~\ref{subsubsec:general-bilevel-formulation}, let $d_y^j:=((d^{j\mathsf R})^\top,(d^{j\mathsf Z})^\top)^\top$ for $j\in\{1,2\}$.
The alignment is measured by the cosine similarity of these two vectors,
\[
\alpha:=\frac{(d_y^1)^\top d_y^2}{\|d_y^1\|_2\|d_y^2\|_2},
\]
where both coefficient vectors are nonzero in the generated instances. This measure compares the two minimization objectives with respect to the follower variables only. Positive values indicate some agreement between the objective coefficient vectors, while negative values indicate opposing preferences. The supply-chain instances have varying degrees of alignment, whereas the asset-protection instances have $\alpha=-1$ by construction. This distinction is relevant to PPID because each regional comparison restricts the follower objective, while the master minimizes the leader objective. In the asset-protection problems, $F(x,y)=-\psi(y)$, so an applicable comparison $\psi(y)\le\psi_s(x)$ directly imposes $F(x,y)\ge-\psi_s(x)$. The two problem families allow us to examine the computational behavior of PPID under different degrees of objective alignment. However, their problem dimensions and constraint structures also differ. The observed performance differences therefore cannot be attributed to alignment alone.

For Suite A, we implement the multiparametric solution principle of \citet{avraamidou2019multiparametric} using PPOPT \citep{kenefake2022ppopt} to construct the fixed-integer regional descriptions, followed by regional upper-level optimization accounting for their overlap.
Both stages share a time limit of 3600 seconds per instance.
The multiparametric implementation uses Gurobi for regional optimization and verification, so both approaches use the same MILP solver.
Subsection~\ref{subsec:app-computational-reporting} details the differences in solver settings.

Table~\ref{tab:ppid-1} reports the median computation times for the two procedures on the same instances, separating regional construction from subsequent processing for the multiparametric approach.
PPID reaches numerical convergence on all 15 instances, with median computation times between 0.05 and 0.18 seconds across the five groups and at most seven regional pairs generated per instance.
Regional construction is completed for all 15 instances, and subsequent regional processing is completed for 14.
All 14 completed comparisons meet the objective agreement criterion in Subsection~\ref{subsec:app-computational-reporting}.
The remaining instance, SC3-401, reaches the time limit during regional processing.

\begin{table}[H]
\centering\small
\caption{PPID and explicit multiparametric construction with regional optimization.}
\label{tab:ppid-1}
\setlength{\tabcolsep}{4pt}
\begin{tabular*}{\linewidth}{@{\extracolsep{\fill}}lrrrrr@{}}
\toprule
& \multicolumn{3}{c}{Multiparametric approach} & PPID & \\
\cmidrule(lr){2-4}
Size & Map (s) & Post (s) & Total (s) & Time (s) & Agreement \\
\midrule
SC2 & 0.77 & 0.19 & 0.95 & 0.09 & 3/3 \\
SC3 & 55.16 & 1,760.30 & 1,827.31 & 0.18 & 2/3 \\
AP2 & 0.25 & 0.05 & 0.30 & 0.05 & 3/3 \\
AP3 & 0.49 & 0.14 & 0.62 & 0.09 & 3/3 \\
AP4 & 1.20 & 120.17 & 121.45 & 0.10 & 3/3 \\
\bottomrule
\end{tabular*}\par\smallskip
\begin{minipage}{\linewidth}\footnotesize
Times are medians over three instances per size.
Map and Post denote regional construction and subsequent processing, which share a 3,600~s budget.
Total is the median of the per-instance sums.
The one time-limited SC3 run exceeded both completed times, so the median is observed.
Agreement gives the number of instances meeting the objective comparison criterion in Subsection~\ref{subsec:app-computational-reporting} out of the three tested.
\end{minipage}
\end{table}

PPID has a shorter median runtime in each of the five groups.
For the AP4 instances, the median regional construction time is 1.20 seconds, whereas the median total computation time is 121.45 seconds.
For SC3, the corresponding medians are 55.16 and 1,827.31 seconds.
In both groups, processing combinations of regional descriptions accounts for most of the computation time in the tested multiparametric implementation.
PPID avoids constructing the complete representation in advance by generating selected regional descriptions as needed during optimization.
Individual computation times and enumeration counts are provided in Subsection~\ref{subsec:app-computational-results}.

\FloatBarrier

Table~\ref{tab:ppid-2} summarizes the PPID results for Suites B and C.
The final working-catalog size gives the number of regional pairs available at termination.
To measure the extent of tree exploration, we count each call to \textsc{ProcessNode} (Subsection~\ref{subsubsec:master-search-procedure}) as one node visit.

\begin{table}[H]
\centering\small
\caption{Scalability of PPID for the supply-chain and asset-protection families.}
\label{tab:ppid-2}
\setlength{\tabcolsep}{4pt}
\begin{tabular*}{\linewidth}{@{\extracolsep{\fill}}lrrrrr@{}}
\toprule
Size & \shortstack{Median\\$\alpha$} & Converged & \shortstack{Median\\time (s)} & \shortstack{Median\\catalog size} & \shortstack{Median\\node visits} \\
\midrule
SC4 & $0.35$ & 5/5 & 0.45 & 6 & 31 \\
SC5 & $0.17$ & 5/5 & 7.04 & 42 & 342 \\
SC6 & $0.29$ & 4/5 & 127.57 & 92 & 1,168 \\
SC7 & $0.27$ & 0/5 & --- & 174 & 368 \\
SC8 & $0.33$ & 0/5 & --- & 138 & 348 \\
\addlinespace
AP8 & $-1.00$ & 5/5 & 1.60 & 22 & 253 \\
AP10 & $-1.00$ & 5/5 & 5.25 & 38 & 501 \\
AP12 & $-1.00$ & 5/5 & 44.67 & 96 & 5,246 \\
AP14 & $-1.00$ & 5/5 & 362.10 & 205 & 37,319 \\
AP16 & $-1.00$ & 3/5 & 1,317.26 & 354 & 151,740 \\
\bottomrule
\end{tabular*}\par\smallskip
\begin{minipage}{\linewidth}\footnotesize
Converged gives the fraction of instances that meet the numerical termination criterion within 3,600~s.
Median time is computed over converged runs only.
A dash indicates that none converged.
All other medians include all five instances of each size.
\end{minipage}
\end{table}

All SC4 and SC5 instances converge, with median computation times of 0.45 and 7.04 seconds, respectively.
Four of the five SC6 instances converge, whereas the remaining SC6 instance and all SC7 and SC8 instances reach the time limit.
In the asset-protection family, all instances with up to 14 assets converge, and three of the five AP16 instances converge.
The computational effort increases considerably with size in both families, but the number of generated regional pairs alone does not explain this increase.
For example, the AP16 instances have a substantially larger median number of node visits than the SC8 instances, even though the latter do not converge within the available time.
For the time-limited cases, the reported catalog sizes and node visits describe only the work completed before termination.

\FloatBarrier

Figure~\ref{fig:computational-runtime} shows that the computational bottlenecks differ between the two families.
For supply chains of sizes SC5--SC8, optimization within node processing accounts for approximately 92--98\% of the pooled computation time.
For the larger asset-protection instances, many more nodes are processed, and the cost of constructing node formulations becomes increasingly important.
At AP16, node construction accounts for approximately 47\% of the computation time, compared with 34\% for node optimization.
These observations show that the computational cost of solving the partial-catalog master depends on both the difficulty of the individual node problems and the extent of tree exploration.
The two families differ substantially in their model dimensions.
For example, SC8 has 64 continuous follower variables, whereas AP16 has 16.
Further details of the input dimensions, individual results, node-processing counts, and time distributions are provided in Subsection~\ref{subsec:app-computational-results}.

\begin{figure}[H]
\centering
\includegraphics[width=\linewidth,height=0.68\textheight,keepaspectratio]{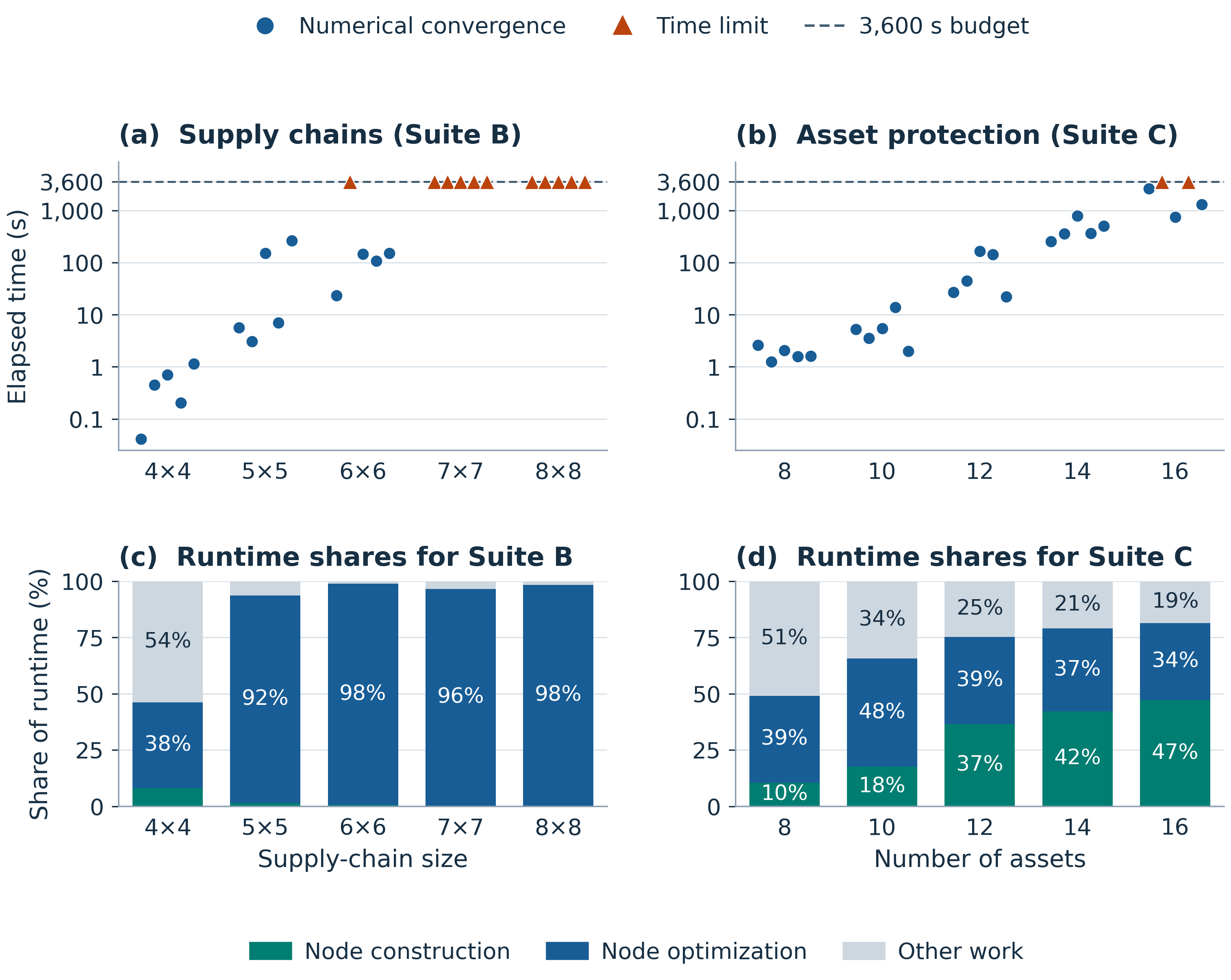}
\caption{PPID runtime for supply chains (Suite B, left) and asset protection (Suite C, right). Panels (a) and (b) show the elapsed time for each instance on a logarithmic scale. Each bar in panels (c) and (d) pools the runtime of all five instances at one size, including time-limited runs. Its segments show the shares of that total spent building or copying node formulations, solving node problems, and performing other work.}
\label{fig:computational-runtime}
\end{figure}

\FloatBarrier

PPID reaches the time limit on 13 of the 50 instances in Suites B and C.
Table~\ref{tab:ppid-3} reports the final separated-master bound $LB_{\varepsilon}$ and the leader objective recorded by the algorithm, denoted by $U_{\mathrm{run}}$, for these instances.
The absolute reported gap is $\max\{0,U_{\mathrm{run}}-LB_{\varepsilon}\}$, and the relative reported gap is this value divided by $|U_{\mathrm{run}}|$, expressed as a percentage.
The relative gap is undefined when $U_{\mathrm{run}}=0$ and can be large when the recorded objective is close to zero.
These gaps are subject to the numerical region-separation qualification discussed in Subsection~\ref{subsec:nonattainment-separation}.

\begin{table}[H]
\centering\small
\caption{Reported master bounds and recorded leader objectives for PPID runs reaching the time limit.}
\label{tab:ppid-3}
\setlength{\tabcolsep}{4pt}
\begin{tabular*}{\linewidth}{@{\extracolsep{\fill}}lrrrr@{}}
\toprule
Instance & \shortstack{Master\\bound} & \shortstack{Recorded\\objective} & Abs.\ gap & Rel.\ gap (\%) \\
\midrule
SC6-502 & $-140.00$ & $-87.00$ & $53.00$ & $60.92$ \\
SC7-501 & $-138.00$ & $-25.00$ & $113.00$ & $452.00$ \\
SC7-502 & $-156.00$ & $19.00$ & $175.00$ & $921.05$ \\
SC7-503 & $-84.00$ & $-83.00$ & $1.00$ & $1.20$ \\
SC7-504 & $-79.00$ & $85.00$ & $164.00$ & $192.94$ \\
SC7-505 & $-114.00$ & $-52.00$ & $62.00$ & $119.23$ \\
SC8-501$^{*}$ & $-114.00$ & $-72.00$ & $42.00$ & $58.33$ \\
SC8-502 & $-162.00$ & $17.00$ & $179.00$ & $1{,}052.93$ \\
SC8-503 & $-135.00$ & $60.00$ & $195.00$ & $325.00$ \\
SC8-504 & $-87.00$ & $53.00$ & $140.00$ & $264.15$ \\
SC8-505 & $-118.00$ & $52.00$ & $170.00$ & $326.92$ \\
AP16-502 & $227.42$ & $242.79$ & $15.37$ & $6.33$ \\
AP16-504 & $184.93$ & $203.45$ & $18.52$ & $9.10$ \\
\bottomrule
\end{tabular*}\par\smallskip
\begin{minipage}{\linewidth}\footnotesize
The suffix identifies the replicate.
Gaps use the unrounded values of the separated-master bound $LB_{\varepsilon}$ and the recorded leader objective $U_{\mathrm{run}}$.
\par\smallskip
$^{*}$For SC8-501, an independent follower check at the saved leader decision yields a different leader objective and gap. The table reports the values recorded during the run. Subsection~\ref{subsec:app-numerical-checks} explains the discrepancy.
\end{minipage}
\end{table}

\FloatBarrier

Figure~\ref{fig:computational-bound-progression} shows the evolution of the master bound and recorded leader objective for four instances.
The time-limited runs differ in how closely the two values approach one another.
For SC7-503, the recorded leader objective reaches its final value after 6.03 seconds.
The master bound continues to improve, leaving a relative gap of 1.20\% at termination.
For SC8-503, the master bound and recorded leader objective remain far apart at the time limit, with values of $-135.00$ and $60.00$, respectively.
Figure~\ref{fig:app-all-time-limit-gaps} shows the gap trajectories for all 13 time-limited instances.

\begin{figure}[H]
\centering
\includegraphics[width=\linewidth,height=0.68\textheight,keepaspectratio]{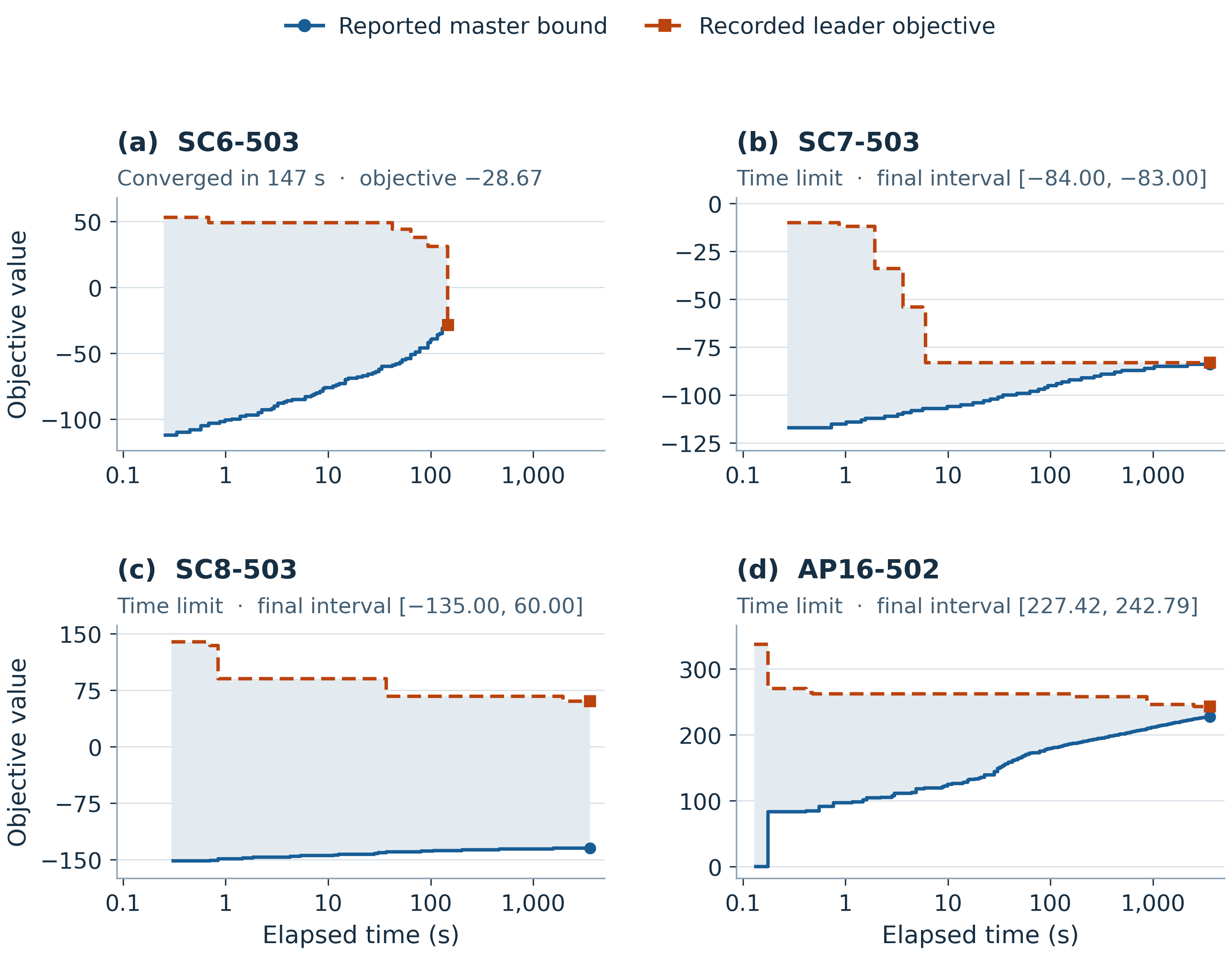}
\caption{Progression of the reported separated-master bound and recorded leader objective for four selected PPID runs. The shaded area represents the interval between the reported endpoints. The suffix identifies the replicate index. The panels use separate objective scales and logarithmic time axes.}
\label{fig:computational-bound-progression}
\end{figure}

\FloatBarrier

Finally, Table~\ref{tab:ppid-master-comparison} compares the two master solution strategies.
Both implementations use the same initialization, follower verification, regional extraction, and stopping rules.
Since different master solutions can lead to different working catalogs, we compare complete PPID runs on the same instances.

\begin{table}[H]
\centering\small
\caption{Numerical convergence and paired runtime comparisons for the two PPID master solution strategies.}
\label{tab:ppid-master-comparison}
\setlength{\tabcolsep}{3pt}
\begin{tabular*}{\linewidth}{@{\extracolsep{\fill}}lrrrrrr@{}}
\toprule
& & \multicolumn{3}{c}{Converged} & \multicolumn{2}{c}{Faster when both converged} \\
\cmidrule(lr){3-5}\cmidrule(lr){6-7}
Suite & Instances & Tree-based & Full-indicator & Both & Tree-based & Full-indicator \\
\midrule
A & 15 & 15 & 15 & 15 & 7 & 8 \\
B & 25 & 14 & 9 & 9 & 8 & 1 \\
C & 25 & 23 & 17 & 17 & 16 & 1 \\
\midrule
All & 65 & 52 & 41 & 41 & 31 & 10 \\
\bottomrule
\end{tabular*}\par\smallskip
\begin{minipage}{\linewidth}\footnotesize
Counts refer to the same 65 generated instances under a 3,600~s limit per run.
The last two columns compare total PPID runtimes on instances where both methods met the numerical termination criterion.
\end{minipage}
\end{table}

With the tree-based procedure, PPID converges on 52 of 65 instances, including all 41 on which it converges with the full-indicator formulation.
The tree-based procedure is faster on 31 of these 41 instances.
Both implementations converge on all 15 instances in Suite A, with seven faster runs for the tree-based procedure and eight for the full-indicator formulation.

The advantage of the tree-based procedure is clearest in Suites B and C.
Within the same time limit, PPID converges on 37 of the 50 larger instances with the tree-based procedure and on 26 with the full-indicator formulation.
The tree-based procedure is faster on 24 of the 26 instances for which both implementations converge.
Across all 26, the median reduction in total PPID runtime is 35.19\% relative to the full-indicator formulation.

\FloatBarrier

\section{Conclusion}
\label{sec:conclusion}

We developed PPID to solve optimistic mixed-integer linear bilevel programs.
The method exploits the fact that, after fixing the follower integer variables, the remaining follower problem is a parametric linear program in the leader decision.
A finite collection of fixed-integer assignments and admissible bases therefore provides a regional representation of the follower response.
PPID starts with a partial catalog and generates additional regional descriptions when follower verification shows that they are needed.

The resulting formulation provides both an exact full-catalog interpretation and an iterative decomposition procedure.
The exact partial-catalog master supplies a lower bound, while solution of the original follower problem at the returned leader decision provides follower verification and a bilevel-feasible incumbent.
Under the stated extraction, exact-solution, and attainment conditions, the algorithm performs only finitely many catalog enrichments and terminates with a globally optimal solution.
The active/inactive-tree procedure allows previously obtained node information to be reused as the catalog grows.

The illustrative examples show how PPID generates regional comparisons and improves the reported bounds and incumbents.
They also illustrate why finite catalog generation alone does not imply attainment of a bilevel optimum.
PPID converges numerically on all 15 small instances.
The multiparametric approach completes 14 runs, all of which meet the objective agreement criterion in Subsection~\ref{subsec:app-computational-reporting}.
For SC3 and AP4, processing combinations of regional descriptions accounts for most of the runtime of the multiparametric implementation.

Across the 65 instances, PPID converges on 52 with the tree-based procedure and 41 with the full-indicator formulation.
All 11 additional cases are in Suites B and C, where the tree-based procedure is also faster in 24 of the 26 paired comparisons.
Node optimization accounts for most of the runtime on larger supply chains, while node construction becomes increasingly costly in asset protection.
Even with the tree-based procedure, PPID reaches the time limit on 13 instances, including all ten supply-chain instances of sizes $7\times7$ and $8\times8$.
As shown in Table~\ref{tab:ppid-3}, substantial gaps between the reported master bound and the recorded leader objective remain for several of these instances.

The present framework is restricted to right-hand-side parameterization of the follower problem and upper-level feasibility constraints that depend only on the leader variables.
Subsections~\ref{subsec:nonattainment-separation} and~\ref{subsec:app-numerical-checks} discuss how region separation and solver tolerances affect the interpretation of the computational results.
One direction for future work is to investigate whether extracting multiple violated pairs in a single iteration can reduce the number of master solves sufficiently to offset the additional cost of generating and processing a larger working catalog.
Alternative node solution strategies, including different formulations of the inactive-region disjunction, may also reduce the computational effort required to solve individual node problems.
Other directions include studying the effects of objective alignment and problem structure on computational performance, extending the framework to more general parametric dependence and linking constraints, and comparing PPID with other bilevel solution methods.

\section*{Acknowledgements}

This material is based upon work supported by the U.S. National Science Foundation under award No.~2134471.
Any opinions, findings and conclusions or recommendations expressed in this material are those of the authors and do not necessarily reflect the views of the U.S. National Science Foundation.
The authors thank Professor Efstratios N. Pistikopoulos and members of his research group for helpful discussions on multiparametric programming during Zhifei Yuliu's visit to the Texas A\&M Energy Institute at Texas A\&M University.

\section*{CRediT authorship contribution statement}

\textbf{Zhifei Yuliu:} Writing -- original draft, Software, Methodology, Formal analysis, Conceptualization. \textbf{Dustin Kenefake:} Conceptualization. \textbf{Marianthi Ierapetritou:} Writing -- review \& editing, Supervision, Conceptualization.

\section*{Data availability}
Section~\ref{app:computational-details} of the Supplementary Information describes how the 65 benchmark instances were generated and reports the solver settings, computational results, and independent numerical checks.
The PPID source code, instance-generation scripts, benchmark inputs, and computational results are publicly available at \url{https://github.com/ZhifeiYL/PPID}.

\section*{Declaration of generative AI use}
During the preparation of this work, Zhifei Yuliu used ChatGPT (OpenAI) to assist with drafting and revising portions of the manuscript and checking the consistency of the mathematical arguments, computational results, and source files.
The authors take full responsibility for the content of the manuscript.
\clearpage
\endgroup

\appendix
\renewcommand{\thesection}{SI-\arabic{section}}
\renewcommand{\thesubsection}{\thesection.\arabic{subsection}}
\renewcommand{\theHsection}{si.\arabic{section}}
\providecommand{\theHalgorithm}{\arabic{algorithm}}
\renewcommand{\theHalgorithm}{si.\arabic{section}.\arabic{algorithm}}
\numberwithin{equation}{section}
\counterwithin{table}{section}
\counterwithin{figure}{section}
\counterwithin{proposition}{section}
\counterwithin{lemma}{section}
\counterwithin{theorem}{section}
\section*{Supplementary information (technical appendices)}
\noindent The following sections provide the mathematical constructions, algorithms, proofs, and computational details referred to in the main manuscript.
The exact algorithm and the separated numerical implementation are distinguished throughout.
The notation follows the main manuscript; LP and MILP denote linear program and mixed-integer linear program, respectively.

\section{Reported multiparametric regions for the motivating example}
\label{app:supply-chain-regions}

This appendix records the regional output used by the multiparametric calculation in Subsection~\ref{subsec:multiparametric-solution} and the regional pairs generated during the PPID trace in Subsection~\ref{subsec:supply-chain-ppid}.
For compactness, let $\vartheta=(\vartheta_1,\vartheta_2)=(x_1^{\mathsf R},x_2^{\mathsf R})$ denote the installed capacities.
Their feasible parameter domain, obtained by projecting the supply-opening and capacity constraints in \eqref{eq:app-supply-bilevel}, is
\begin{equation}
\label{eq:app-capacity-domain}
\Theta_R=\left\{\vartheta\in\mathbb R^2\;\middle|\;0\le\vartheta_1\le5,\quad0\le\vartheta_2\le6,\quad\vartheta_1+\vartheta_2\le8\right\}.
\end{equation}
The symbol $\vartheta$ is local to this numerical example; the general follower right-hand side remains $\theta(x,\overline y^{\mathsf Z})$ as defined in \eqref{eq:parametric-rhs}.

The calculation was performed using the Python Parametric OPtimization Toolbox (PPOPT) \citep{kenefake2022ppopt} following the multiparametric workflow of \citet{avraamidou2019multiparametric}.
The reported fixed-integer critical regions (CRs) and their regional responses are listed below.
They are not individually certificates of mixed-integer follower optimality; that check is performed separately in the main text.

\begin{longtable}{|>{\centering\arraybackslash}p{0.06\textwidth}|
                  p{0.418\textwidth}|
                  p{0.418\textwidth}|}
\caption{Reported lower-level parametric regions for the motivating example.}
\label{tab:ppopt_crs_supply_chain}\\
\hline
\textbf{CR} & \textbf{Definition} & \textbf{Regional response} \\
\hline
\endfirsthead
\hline
\textbf{CR} & \textbf{Definition} & \textbf{Regional response} \\
\hline
\endhead

1
&
$\vartheta\in\Theta_R$
&
$y^{\mathsf Z}=(0,0)$,

$y^{\mathsf R}=(0,0,0,0)$,

$\psi_1(\vartheta)=0$
\\
\hline

2
&
$\vartheta\in\Theta_R,\;
0\le\vartheta_2\le5,\;
\vartheta_1+\vartheta_2\ge5$
&
$y^{\mathsf Z}=(0,1)$,

$y^{\mathsf R}=(0,5-\vartheta_2,0,\vartheta_2)$,

$\psi_2(\vartheta)=-12-2\vartheta_2$
\\
\hline

3
&
$\vartheta\in\Theta_R,\;
\vartheta_2\ge5$
&
$y^{\mathsf Z}=(0,1)$,

$y^{\mathsf R}=(0,0,0,5)$,

$\psi_3(\vartheta)=-22$
\\
\hline

4
&
$\vartheta\in\Theta_R,\;
\vartheta_1+\vartheta_2\le5$
&
$y^{\mathsf Z}=(0,1)$,

$y^{\mathsf R}=(0,\vartheta_1,0,\vartheta_2)$,

$\psi_4(\vartheta)=8-4\vartheta_1-6\vartheta_2$
\\
\hline

5
&
$\vartheta\in\Theta_R,\;
\vartheta_1\le4,\;
\vartheta_1+\vartheta_2\ge4$
&
$y^{\mathsf Z}=(1,0)$,

$y^{\mathsf R}=(\vartheta_1,0,4-\vartheta_1,0)$,

$\psi_5(\vartheta)=-9-\vartheta_1$
\\
\hline

6
&
$\vartheta\in\Theta_R,\;
\vartheta_1\ge4$
&
$y^{\mathsf Z}=(1,0)$,

$y^{\mathsf R}=(4,0,0,0)$,

$\psi_6(\vartheta)=-13$
\\
\hline

7
&
$\vartheta\in\Theta_R,\;
\vartheta_1+\vartheta_2\le4$
&
$y^{\mathsf Z}=(1,0)$,

$y^{\mathsf R}=(\vartheta_1,0,\vartheta_2,0)$,

$\psi_7(\vartheta)=7-5\vartheta_1-4\vartheta_2$
\\
\hline

8
&
$\vartheta\in\Theta_R,\;
\vartheta_1\ge4$
&
$y^{\mathsf Z}=(1,1)$,

$y^{\mathsf R}=(4,\vartheta_1-4,0,\vartheta_2)$,

$\psi_8(\vartheta)=11-4\vartheta_1-6\vartheta_2$
\\
\hline

9
&
$\vartheta\in\Theta_R,\;
\vartheta_2\ge5$
&
$y^{\mathsf Z}=(1,1)$,

$y^{\mathsf R}=(\vartheta_1,0,\vartheta_2-5,5)$,

$\psi_9(\vartheta)=5-5\vartheta_1-4\vartheta_2$
\\
\hline

10
&
$\vartheta\in\Theta_R,\;
\vartheta_1\le4,\;
\vartheta_2\le5$
&
$y^{\mathsf Z}=(1,1)$,

$y^{\mathsf R}=(\vartheta_1,0,0,\vartheta_2)$,

$\psi_{10}(\vartheta)=15-5\vartheta_1-6\vartheta_2$
\\
\hline

\end{longtable}

Several reported regions overlap, particularly at degenerate boundaries.
The regional response is optimal for its fixed follower-integer assignment, but may still be suboptimal for the original mixed-integer follower problem.
This is why the candidates generated by regional substitution are checked against the original follower MILP in Subsection~\ref{subsec:multiparametric-solution}.

The row groups for the four follower-integer assignments cover the entire domain $\Theta_R$.
For $(0,0)$, row~1 covers all of $\Theta_R$.
For $(0,1)$, capacities satisfying $\vartheta_1+\vartheta_2\le5$ belong to row~4; otherwise, row~2 applies when $\vartheta_2\le5$ and row~3 applies when $\vartheta_2\ge5$.
For $(1,0)$, capacities satisfying $\vartheta_1+\vartheta_2\le4$ belong to row~7; otherwise, row~5 applies when $\vartheta_1\le4$ and row~6 applies when $\vartheta_1\ge4$.
For $(1,1)$, row~8 applies when $\vartheta_1\ge4$ and row~9 applies when $\vartheta_2\ge5$; if neither condition holds, row~10 applies.
Because each listed response is optimal for its fixed assignment, at least one active row represents each fixed-integer follower optimum at every feasible capacity decision.
Thus, the minimum of the active objective expressions equals $\psi^\star(x)$, and the corresponding conditional comparisons enforce follower optimality without enumerating every admissible basis in $\mathcal S$.

For the PPID trace in Subsection~\ref{subsec:supply-chain-ppid}, only two regional pairs are needed.
The seed pair has follower-integer assignment $(0,1)$ and gives
\[
y_{s_1}^{\mathsf R}=(0,0,0,5),
\qquad
\psi_{s_1}=-22,
\qquad
\mathcal{CR}_{s_1}
=
\{x\in X:x_2^{\mathsf R}\ge5\}.
\]
The second generated pair has follower-integer assignment $(1,0)$ and gives
\[
y_{s_2}^{\mathsf R}=(4,0,0,0),
\qquad
\psi_{s_2}=-13,
\qquad
\mathcal{CR}_{s_2}
=
\{x\in X:x_1^{\mathsf R}\ge4\}.
\]

\clearpage
\section{Detailed fixed-integer parametric LP construction}
\label{app:fixed-integer-mplp}

This appendix gives the basis-level construction underlying the regional follower descriptions defined in Subsection~\ref{subsubsec:parametric-follower-representation}, using the basis representation of multiparametric linear programming \citep{gal1972multiparametric}.
All continuous-variable bounds are included among the rows of $G^{\mathsf R}$, as in \eqref{eq:follower-feasible-set}.
Fix a follower-integer assignment $\overline y^{\mathsf Z}\in Y^{\mathsf Z}$.
The remaining continuous follower problem is
\begin{equation}
\label{eq:app-fixed-integer-lp}
\begin{aligned}
\phi(x,\overline y^{\mathsf Z})
:=
\min_{y^{\mathsf R}}\quad
&
d^{2\mathsf R\top}y^{\mathsf R}
\\
\text{s.t.}\quad
&
G^{\mathsf R}y^{\mathsf R}
\ge
\theta(x,\overline y^{\mathsf Z}),
\end{aligned}
\end{equation}
where
\begin{equation}
\label{eq:app-parametric-rhs}
\theta(x,\overline y^{\mathsf Z})
=
g
-
A^{\mathsf R}x^{\mathsf R}
-
A^{\mathsf Z}x^{\mathsf Z}
-
G^{\mathsf Z}\overline y^{\mathsf Z}.
\end{equation}

Let $m$ denote the number of rows of $G^{\mathsf R}$ and let $n_R=\dim(y^{\mathsf R})$.
A row basis is a set $p\subseteq\{1,\ldots,m\}$ with $|p|=n_R$ such that $G_p^{\mathsf R}$ is nonsingular.
Let $q(p)$ denote the complementary row set.
Setting the basis rows to equality gives
\begin{equation}
\label{eq:app-basic-response}
y_p^{\mathsf R}(x,\overline y^{\mathsf Z})
=
\bigl(G_p^{\mathsf R}\bigr)^{-1}
\theta_p(x,\overline y^{\mathsf Z}),
\end{equation}
with continuous follower value
\begin{equation}
\label{eq:app-basic-value}
\phi_p(x,\overline y^{\mathsf Z})
=
d^{2\mathsf R\top}
y_p^{\mathsf R}(x,\overline y^{\mathsf Z}).
\end{equation}

The dual of \eqref{eq:app-fixed-integer-lp} is
\begin{equation}
\label{eq:app-fixed-integer-dual}
\begin{aligned}
\max_{\lambda}\quad
&
\theta(x,\overline y^{\mathsf Z})^\top\lambda
\\
\text{s.t.}\quad
&
G^{\mathsf R\top}\lambda
=
d^{2\mathsf R},
\\
&
\lambda\ge0.
\end{aligned}
\end{equation}

For basis $p$, define the basic dual vector through
\[
\lambda_{q(p)}=0,
\qquad
G_p^{\mathsf R\top}\lambda_p=d^{2\mathsf R}.
\]
Because the leader decision enters only the right-hand side of the follower LP, dual feasibility of a basis is independent of $x$.

We call $p$ admissible for $\overline y^{\mathsf Z}$ if $G_p^{\mathsf R}$ is nonsingular, the corresponding basic dual vector is feasible, and the basis response is primal feasible for at least one leader decision.
We denote the set of these admissible bases by $\mathcal B(\overline y^{\mathsf Z})$.
The associated critical region is
\begin{equation}
\label{eq:app-critical-region}
\mathcal{CR}_p(\overline y^{\mathsf Z})
=
\left\{
x\in X
\;\middle|\;
G_{q(p)}^{\mathsf R}
y_p^{\mathsf R}(x,\overline y^{\mathsf Z})
\ge
\theta_{q(p)}(x,\overline y^{\mathsf Z})
\right\}.
\end{equation}

\begin{proposition}[Basis optimality on a critical region]
\label{prop:app-basis-optimality}
Fix $\overline y^{\mathsf Z}\in Y^{\mathsf Z}$ and an admissible basis $p$.
For every $x\in\mathcal{CR}_p(\overline y^{\mathsf Z})$, the response $y_p^{\mathsf R}(x,\overline y^{\mathsf Z})$ is optimal for the fixed-integer follower LP \eqref{eq:app-fixed-integer-lp}.
\end{proposition}

\begin{proof}
Fix $x\in\mathcal{CR}_p(\overline y^{\mathsf Z})$ and write $z=y_p^{\mathsf R}(x,\overline y^{\mathsf Z})$ and $\theta=\theta(x,\overline y^{\mathsf Z})$ for this proof.
By the basis equations and critical-region membership,
\[
G_p^{\mathsf R}z=\theta_p,
\qquad
G_{q(p)}^{\mathsf R}z\ge\theta_{q(p)},
\]
so $G^{\mathsf R}z\ge\theta$. Admissibility of $p$ gives a basic dual vector $\lambda$ satisfying
\[
G_p^{\mathsf R\top}\lambda_p=d^{2\mathsf R},
\qquad
\lambda_p\ge0,
\qquad
\lambda_{q(p)}=0.
\]
Thus $G^{\mathsf R\top}\lambda=d^{2\mathsf R}$ and $\lambda\ge0$.
The primal and dual objective values coincide:
\[
\begin{aligned}
d^{2\mathsf R\top}z
&=\lambda^\top G^{\mathsf R}z\\
&=\lambda_p^\top G_p^{\mathsf R}z\\
&=\lambda_p^\top\theta_p
=\lambda^\top\theta.
\end{aligned}
\]
By weak duality, the primal-feasible response $z$ and the dual-feasible vector $\lambda$ are optimal for their respective LPs.
Hence $\phi_p(x,\overline y^{\mathsf Z})=\phi(x,\overline y^{\mathsf Z})$.
\end{proof}

The full follower value represented by the pair $s=(\overline y^{\mathsf Z},p)$ is
\begin{equation}
\label{eq:app-catalog-value}
\psi_s(x)
=
d^{2\mathsf Z\top}\overline y^{\mathsf Z}
+
\phi_p(x,\overline y^{\mathsf Z}).
\end{equation}

For the pair $s=(\overline y^{\mathsf Z},p)$, the notation in the main text is $y_s^{\mathsf R}(x)=y_p^{\mathsf R}(x,\overline y^{\mathsf Z})$ and $\mathcal{CR}_s=\mathcal{CR}_p(\overline y^{\mathsf Z})$.
Thus, \eqref{eq:app-basic-response}, \eqref{eq:app-catalog-value}, and \eqref{eq:app-critical-region} are the same regional response, full follower value, and region used in \eqref{eq:regional-follower-description}.

Proposition~\ref{prop:app-basis-optimality} establishes that an admissible basis provides an optimal response to the fixed-integer follower LP throughout its critical region.
To recover the follower optimal value through \eqref{eq:catalog-value-identity}, we must also establish that these critical regions provide sufficient coverage.
In particular, for any leader decision and any follower-integer assignment for which the corresponding LP is feasible, there must exist at least one admissible basis whose critical region contains that leader decision.
The following proposition establishes this coverage property and the finiteness of the resulting response catalog.

\begin{proposition}[Finite response representation]
\label{prop:finite-response-representation}
Under the assumptions stated in Subsection~\ref{subsubsec:general-bilevel-formulation}, the response catalog
\begin{equation}
\label{eq:app-full-catalog}
\mathcal S
=
\left\{
(\overline y^{\mathsf Z},p)
\;\middle|\;
\overline y^{\mathsf Z}\in Y^{\mathsf Z},
\;
p\in\mathcal B(\overline y^{\mathsf Z})
\right\}
\end{equation}
is finite. Moreover, for every $x\in X$ and every $\overline y^{\mathsf Z}\in Y^{\mathsf Z}$ for which the fixed-integer follower LP \eqref{eq:app-fixed-integer-lp} is feasible, there exists at least one admissible basis $p\in\mathcal B(\overline y^{\mathsf Z})$ satisfying
\[
\begin{aligned}
x&\in\mathcal{CR}_p(\overline y^{\mathsf Z}),\\
\phi_p(x,\overline y^{\mathsf Z})&=\phi(x,\overline y^{\mathsf Z}).
\end{aligned}
\]
\end{proposition}

\begin{proof}
\emph{Finiteness.} Since $Y^{\mathsf Z}$ is finite and every row basis consists of $n_R$ rows selected from $m$ rows, we have
\[
\begin{aligned}
|\mathcal S|
&=\sum_{\overline y^{\mathsf Z}\in Y^{\mathsf Z}}
|\mathcal B(\overline y^{\mathsf Z})|\\
&\le |Y^{\mathsf Z}|\binom{m}{n_R}<\infty.
\end{aligned}
\]

\emph{Coverage.} Fix any $x\in X$ and $\overline y^{\mathsf Z}\in Y^{\mathsf Z}$ for which \eqref{eq:app-fixed-integer-lp} is feasible, and abbreviate $\theta=\theta(x,\overline y^{\mathsf Z})$.
Let $\tilde y^{\mathsf R}$ be an arbitrary optimal solution of this LP.
When multiple optimal solutions exist, $\tilde y^{\mathsf R}$ need not be an extreme point.
However, since the feasible set is a nonempty bounded polyhedron, its optimal face contains at least one extreme point $\bar y^{\mathsf R}$ of the feasible set satisfying
\[
d^{2\mathsf R\top}\bar y^{\mathsf R}
=
d^{2\mathsf R\top}\tilde y^{\mathsf R}
=
\phi(x,\overline y^{\mathsf Z}).
\]
Consequently, it suffices to establish the existence of an admissible basis representing $\bar y^{\mathsf R}$ at $x$.

An additional consideration arises when $\bar y^{\mathsf R}$ is degenerate.
In this case, more than $n_R$ constraints may be active, and an arbitrary selection of $n_R$ linearly independent active rows need not yield a dual-feasible basis.
We therefore construct a basis that simultaneously satisfies primal and dual feasibility.

By strong duality, the dual problem \eqref{eq:app-fixed-integer-dual} has a finite attained optimum.
Since its feasible set is in nonnegative standard form, an optimal dual basic feasible solution $\bar\lambda$ can be selected.
Define the active-row index set of the primal solution and the positive support of the dual solution as
\[
\begin{aligned}
\mathcal A&=\{i:G_i^{\mathsf R}\bar y^{\mathsf R}=\theta_i\},\\
J&=\{i:\bar\lambda_i>0\}.
\end{aligned}
\]
Complementary slackness yields
\[
\bar\lambda_i(G_i^{\mathsf R}\bar y^{\mathsf R}-\theta_i)=0
\quad\forall i=1,\ldots,m,
\]
and hence $J\subseteq\mathcal A$.

Since $\bar y^{\mathsf R}$ is an extreme point, its active constraint rows span $\mathbb R^{n_R}$.
Furthermore, since $\bar\lambda$ is a dual basic feasible solution, the columns of $G^{\mathsf R\top}$ corresponding to its strictly positive components are linearly independent.
Therefore,
\[
\operatorname{rank}(G_{\mathcal A}^{\mathsf R})=n_R,
\qquad
\operatorname{rank}(G_J^{\mathsf R})=|J|.
\]
The independent rows indexed by $J$ can thus be extended to a basis using additional rows from $\mathcal A$.
In particular, there exists a row index set $p$ satisfying
\[
J\subseteq p\subseteq\mathcal A,
\qquad |p|=n_R,
\qquad \det(G_p^{\mathsf R})\ne0.
\]

Since $p\subseteq\mathcal A$, all basis rows are active at $\bar y^{\mathsf R}$.
Moreover, $J\subseteq p$ implies that $\bar\lambda_{q(p)}=0$.
Consequently, primal and dual feasibility give
\[
\begin{aligned}
G_p^{\mathsf R}\bar y^{\mathsf R}&=\theta_p,\\
G_p^{\mathsf R\top}\bar\lambda_p&=d^{2\mathsf R},
\qquad \bar\lambda_p\ge0.
\end{aligned}
\]
By nonsingularity of $G_p^{\mathsf R}$ and feasibility of the remaining primal constraints, the definitions in \eqref{eq:app-basic-response} and \eqref{eq:app-critical-region} yield
\[
\begin{aligned}
p&\in\mathcal B(\overline y^{\mathsf Z}),\\
x&\in\mathcal{CR}_p(\overline y^{\mathsf Z}),\\
y_p^{\mathsf R}(x,\overline y^{\mathsf Z})&=\bar y^{\mathsf R}.
\end{aligned}
\]
By Proposition~\ref{prop:app-basis-optimality}, the resulting regional description represents the fixed-integer optimal value, with
\[
\begin{aligned}
\phi_p(x,\overline y^{\mathsf Z})
&=\phi(x,\overline y^{\mathsf Z}),\\
\psi_{(\overline y^{\mathsf Z},p)}(x)
&=d^{2\mathsf Z\top}\overline y^{\mathsf Z}
+\phi(x,\overline y^{\mathsf Z}).
\end{aligned}
\]
Since $x$ and $\overline y^{\mathsf Z}$ were chosen arbitrarily, the coverage property holds for every feasible fixed-integer follower LP, including those with multiple optimal solutions or degenerate optimal extreme points.
\end{proof}

An important consequence of Proposition~\ref{prop:finite-response-representation} is that the response catalog need only represent the optimal follower objective value associated with each feasible fixed-integer assignment.
Multiple optimal responses may attain this value, and some of them may be nonbasic.
Furthermore, under degeneracy, multiple admissible bases may represent the same optimal response.
These possibilities do not affect the validity of the regional objective comparisons.

To see why this property is sufficient for the original mixed-integer follower problem, consider any $x\in X$ for which $\mathcal P(x)\ne\emptyset$.
Applying Proposition~\ref{prop:finite-response-representation} to the integer assignment of an optimal follower response guarantees the existence of at least one active pair $s\in\mathcal S$ satisfying $\psi_s(x)=\psi^\star(x)$.
Every other active pair provides a follower-feasible response and therefore satisfies $\psi_s(x)\ge\psi^\star(x)$.
Together, these observations establish the value identity in \eqref{eq:catalog-value-identity}.

Since the full-catalog reformulation \eqref{eq:full-catalog-reformulation} retains the follower variables as decision variables, the regional comparisons enforce the optimal follower objective value while preserving all follower-optimal responses.
This allows the leader to select the most favorable response under the optimistic convention, even when that response is nonbasic.
The following section establishes the resulting full-catalog equivalence and bound validity.
The constructive recovery of an admissible basis during the execution of PPID, including the treatment of degeneracy, is addressed in \ref{app:extraction}.

\clearpage
\section{Catalog equivalence and bound validity}
\label{app:catalog-bound-proofs}

This appendix gives the proof details for the full-catalog equivalence and the lower- and upper-bound arguments used by PPID.

\subsection{Full-catalog equivalence}

\begin{proof}[Proof of Proposition~\ref{prop:full-catalog-equivalence}]
Define the feasible sets of \eqref{eq:milp-milp-bilevel} and \eqref{eq:full-catalog-reformulation}, respectively, as
\[
\begin{aligned}
\mathcal F_{\mathrm{BL}}&=\{(x,y):x\in X,\ y\in\mathcal R(x)\},\\
\mathcal F_{\mathcal S}&=\bigl\{(x,y):x\in X,\ y\in\mathcal P(x),\\[-1mm]
&\qquad x\in\mathcal{CR}_s\Longrightarrow\psi(y)\le\psi_s(x),\quad\forall s\in\mathcal S\bigr\}.
\end{aligned}
\]

\emph{Inclusion $\mathcal F_{\mathrm{BL}}\subseteq\mathcal F_{\mathcal S}$.}
Let $(x,y)\in\mathcal F_{\mathrm{BL}}$.
Then $x\in X$ and $y\in\mathcal R(x)\subseteq\mathcal P(x)$.
By Proposition~\ref{prop:finite-response-representation}, $x$ belongs to at least one critical region associated with a pair in $\mathcal S$.
For every pair $s\in\mathcal S$ such that $x\in\mathcal{CR}_s$, the corresponding regional response is follower-feasible by the construction in Appendix~\ref{app:fixed-integer-mplp}.
Since $y$ is globally optimal for the follower problem at $x$, it follows that
\[
x\in\mathcal{CR}_s\quad\Longrightarrow\quad
\psi(y)=\psi^\star(x)\le\psi_s(x).
\]
Thus, all conditional comparisons are satisfied, and hence $(x,y)\in\mathcal F_{\mathcal S}$.

\emph{Inclusion $\mathcal F_{\mathcal S}\subseteq\mathcal F_{\mathrm{BL}}$.} Let $(x,y)\in\mathcal F_{\mathcal S}$.
Follower feasibility gives
\[
y\in\mathcal P(x)\quad\Longrightarrow\quad\psi(y)\ge\psi^\star(x).
\]
Under the standing assumptions, $\mathcal P(x)\ne\emptyset$ implies that a follower optimum $y^\star\in\mathcal R(x)$ exists.
Fix its integer assignment $\overline y^{\mathsf Z}=y^{\star,\mathsf Z}$.
The fixed-integer optimal value satisfies
\[
d^{2\mathsf Z\top}\overline y^{\mathsf Z}+\phi(x,\overline y^{\mathsf Z})=\psi^\star(x).
\]
By Proposition~\ref{prop:finite-response-representation}, there exists a pair $s^\star=(\overline y^{\mathsf Z},p)\in\mathcal S$ such that
\[
x\in\mathcal{CR}_{s^\star},
\qquad
\psi_{s^\star}(x)=\psi^\star(x).
\]
The corresponding conditional comparison then yields
\[
\psi^\star(x)\le\psi(y)\le\psi_{s^\star}(x)=\psi^\star(x).
\]
Thus $\psi(y)=\psi^\star(x)$, so $y\in\mathcal R(x)$ and $(x,y)\in\mathcal F_{\mathrm{BL}}$.

Both inclusions give $\mathcal F_{\mathrm{BL}}=\mathcal F_{\mathcal S}$.
Since the two formulations minimize the same objective $F(x,y)$, they are equivalent.
\end{proof}

Using the exact active and inactive constraint blocks in \eqref{eq:active-inactive-blocks}, the full-catalog reformulation \eqref{eq:full-catalog-reformulation} can be written with binary activity indicators as
\begin{equation}
\label{eq:app-full-catalog-indicator-model}
\begin{aligned}
\min_{x,y,\zeta}\quad &F(x,y)\\
\text{s.t.}\quad &x\in X,\qquad y\in\mathcal P(x),\\
&\zeta_s\in\{0,1\},\qquad s\in\mathcal S,\\
&\zeta_s=1\ \Longrightarrow\ \mathcal C_s^1(x,y),\qquad s\in\mathcal S,\\
&\zeta_s=0\ \Longrightarrow\ \mathcal C_s^0(x),\qquad s\in\mathcal S.
\end{aligned}
\end{equation}
For any feasible $(x,y,\zeta)$, the two activity alternatives enforce $\zeta_s=1$ if and only if $x\in\mathcal{CR}_s$, with the objective comparison imposed in the active case.
Conversely, a feasible pair of \eqref{eq:full-catalog-reformulation} can be extended by choosing $\zeta_s=1$ for active pairs and $\zeta_s=0$ otherwise.
Projection onto $(x,y)$ therefore recovers the full-catalog feasible set, which equals the original bilevel-feasible set by Proposition~\ref{prop:full-catalog-equivalence}.

The exact inactive blocks contain strict inequalities.
For numerical optimization, replacing them by \eqref{eq:inactive-separated-block} permits the indicator encoding described in \ref{app:node-oracle-appendix}, with all activity indicators retained as decision variables.
This separated formulation is subject to the qualification in Subsection~\ref{subsec:nonattainment-separation}; it is not automatically equivalent to the exact bilevel problem.

\subsection{Bound validity}

\begin{proposition}[Bound validity]
\label{prop:bound-validity}
For every working catalog $\mathcal S^t\subseteq\mathcal S$, an attained finite optimum of the partial-catalog master~\eqref{eq:partial-catalog-master} is a valid lower bound on the bilevel infimum.
Moreover, if $y^{\star,t}$ solves the original follower problem at the returned leader decision $x^t$, then $(x^t,y^{\star,t})$ is bilevel-feasible and $F(x^t,y^{\star,t})$ is a valid incumbent upper-bound candidate.
\end{proposition}

\begin{proof}
\emph{Lower bound.} Let $\mathcal F_{\mathcal S^t}$ be the feasible set of the partial-catalog master \eqref{eq:partial-catalog-master}.
Since $\mathcal S^t\subseteq\mathcal S$, the master retains only a subset of the full-catalog comparisons.
Proposition~\ref{prop:full-catalog-equivalence} and this relaxation give
\[
\mathcal F_{\mathrm{BL}}=\mathcal F_{\mathcal S}\subseteq\mathcal F_{\mathcal S^t}.
\]
All three formulations minimize the same objective. Thus an attained finite master minimum satisfies
\[
\begin{aligned}
LB^t&=\inf_{(x,y)\in\mathcal F_{\mathcal S^t}}F(x,y)\\
&\le\inf_{(x,y)\in\mathcal F_{\mathcal S}}F(x,y)\\
&=\inf_{(x,y)\in\mathcal F_{\mathrm{BL}}}F(x,y).
\end{aligned}
\]

\emph{Upper bound.} Let $(x^t,y^t)$ attain the master minimum, and let $y^{\star,t}$ solve the follower subproblem \eqref{eq:sp} at $x^t$.
Master feasibility and exact follower optimality give
\[
x^t\in X,
\qquad y^{\star,t}\in\mathcal R(x^t).
\]
Since the upper-level feasibility constraints involve only $x$, these conditions imply $(x^t,y^{\star,t})\in\mathcal F_{\mathrm{BL}}$.
Therefore
\[
\inf_{(x,y)\in\mathcal F_{\mathrm{BL}}}F(x,y)
\le F(x^t,y^{\star,t})=:UB_{\mathrm{SP}}^t,
\]
which establishes the upper-bound candidate.
\end{proof}

\subsection{Connection to correctness and finite convergence}

The full-catalog equivalence and bound validity established in this section provide the basis for the optimality certificates in Theorem~\ref{thm:finite-convergence}.
When these certificates cannot be established, Proposition~\ref{prop:violated-pair-existence} guarantees the existence of a previously ungenerated pair whose regional comparison is violated by the current master solution.
Proposition~\ref{prop:finite-exact-extraction} establishes that such a pair can be recovered in finite time.
Together with the finiteness of the response catalog established in Proposition~\ref{prop:finite-response-representation}, these results establish finite catalog enrichment.
The proof of Theorem~\ref{thm:finite-convergence} in \ref{app:initialization-presolve} combines these results to establish finite global termination under the additional attainment and exact-solution assumptions.

\clearpage
\section{Initialization, PPID pseudocode, and correctness proof}
\label{app:initialization-presolve}

\subsection{High-point relaxation and initialization}
\label{subsec:app-ppid-initialization}

\emph{Feasibility.}
As described in Subsection~\ref{subsubsec:initial-state}, \textsc{Initialize} drops the follower-optimality requirement from \eqref{eq:milp-milp-bilevel} and solves the high-point relaxation (HPR)
\begin{equation}
\label{eq:app-hpr}
\begin{aligned}
\mathrm{HPR}:\quad z_{\mathrm{HPR}}:=\inf_{x,y}\quad &F(x,y)\\
\text{s.t.}\quad &x\in X,\qquad y\in\mathcal P(x).
\end{aligned}
\end{equation}

Under the assumptions in Subsection~\ref{subsubsec:general-bilevel-formulation}, HPR and the original bilevel problem admit the same feasible leader decisions.
Indeed, every bilevel-feasible pair is HPR-feasible because $\mathcal R(x)\subseteq\mathcal P(x)$.
Conversely, let $(\bar x,\bar y)$ be HPR-feasible.
Since $\bar y\in\mathcal P(\bar x)$, the follower problem at $\bar x$ is feasible and attains its minimum.
Since the upper-level constraints depend only on $x$, any $y^\star\in\mathcal R(\bar x)$ gives a bilevel-feasible pair $(\bar x,y^\star)$.
Consequently,
\[
\mathrm{HPR}\text{ is feasible}
\quad\Longleftrightarrow\quad
\text{the original bilevel problem is feasible}.
\]
If HPR is certified infeasible, \textsc{Initialize} returns an infeasibility certificate to Algorithm~\ref{alg:ppid}.

\emph{Initial bounds.}
Suppose that $(x^0,y^0)$ is a certified global minimizer of HPR with finite objective value.
The routine sets
\[
LB^0:=z_{\mathrm{HPR}}=F(x^0,y^0)
\]
and solves the follower subproblem \eqref{eq:sp} at $x^0$ to obtain $y^{\star,0}\in\mathcal R(x^0)$.
The initial incumbent and upper bound are
\[
(\hat x^0,\hat y^0):=(x^0,y^{\star,0}),
\qquad
UB^0:=F(x^0,y^{\star,0}).
\]

Let $\mathcal F_{\mathrm{HPR}}$ denote the feasible set of HPR and $\beta$ the infimum of the original bilevel problem.
HPR is the partial-catalog master \eqref{eq:partial-catalog-master} with an empty catalog.
By Proposition~\ref{prop:full-catalog-equivalence}, for every working catalog $\mathcal S^t\subseteq\mathcal S$,
\[
\mathcal F_{\mathrm{BL}}
=\mathcal F_{\mathcal S}
\subseteq\mathcal F_{\mathcal S^t}
\subseteq\mathcal F_{\mathrm{HPR}}.
\]
The incumbent $(\hat x^0,\hat y^0)$ is feasible for every such master.
Each exact master has a finite, possibly unattained infimum satisfying
\[
LB^0
\le\inf_{(x,y)\in\mathcal F_{\mathcal S^t}}F(x,y)
\le\beta
\le UB^0.
\]

\emph{Optimality tests and seed catalog.}
If $LB^0=UB^0$, \textsc{Initialize} returns the incumbent $(\hat x^0,\hat y^0)$ as a globally optimal solution.
Otherwise, if $\psi(y^0)=\psi^\star(x^0)$, the routine returns the HPR optimizer $(x^0,y^0)$, which is bilevel-feasible and attains $LB^0$.

If neither test succeeds, follower feasibility of $y^0$ implies $\psi(y^0)>\psi^\star(x^0)$.
The HPR optimizer and the verified follower optimum therefore satisfy the conditions for extraction in Section~\ref{app:extraction} with an empty working catalog.
The routine constructs the seed catalog as
\[
\mathcal S^1\gets\textsc{Extract}(x^0,y^0,y^{\star,0},\emptyset).
\]
Each returned pair is active at $x^0$ and provides a comparison violated by $y^0$.
If extraction yields a nonempty seed catalog $\mathcal S^1\subseteq\mathcal S$, \textsc{Initialize} returns
\[
\bigl(\textsc{ready},\mathcal S^1,LB^0,UB^0,\hat x^0,\hat y^0\bigr).
\]

\emph{Other outcomes.}
If the routine cannot certify infeasibility or a finite global minimum of HPR, it returns the corresponding status.
In particular, an unbounded HPR does not imply that the original bilevel problem is unbounded.
An unresolved follower solve or failure to obtain a required seed catalog also results in a status return.
In these cases, \textsc{Initialize} makes no claim of bilevel optimality or infeasibility and does not supply the complete initial information required by Theorem~\ref{thm:finite-convergence}.

\clearpage
\subsection{PPID pseudocode and proof of Theorem~\ref{thm:finite-convergence}}
\label{subsec:app-ppid-algorithm-proof}

When \textsc{Initialize} returns \textsc{ready}, Algorithm~\ref{alg:ppid} retains the incumbent and passes the seed catalog and initial bounds to \textsc{SolveMaster}.
Otherwise, the algorithm terminates with the certificate or status returned by \textsc{Initialize}.

\begin{algorithm}[H]
\footnotesize
\caption{Parametric-programming-inspired decomposition (PPID)}
\label{alg:ppid}
\begin{algorithmic}[1]
\setlength{\baselineskip}{10pt}
\Require A problem of the form \eqref{eq:milp-milp-bilevel}; routines satisfying their stated contracts.
\Ensure A certified globally optimal pair, or a returned certificate or status.

\Statex \textit{Initialization}
\State $(\textsc{status},\mathcal S^1,LB^0,UB^0,\hat x^0,\hat y^0)\gets\textsc{Initialize}$ \label{line:ppid-initialize}
\If{$\textsc{status}\ne\textsc{ready}$}
    \State \Return the certificate or status from \textsc{Initialize} \label{line:ppid-initial-return}
\EndIf
\State $t\gets1$

\While{true}
    \Statex \textit{Master solution}
    \State $(\textsc{term},x^t,y^t,LB^t)\gets\textsc{SolveMaster}(\mathcal S^t;LB^{t-1},UB^{t-1})$ \label{line:ppid-master}
    \If{$\textsc{term}=\textsc{converged}$}
        \State \Return $(\hat x^{t-1},\hat y^{t-1})$ \label{line:ppid-master-certificate}
        \Comment{incumbent certified by the master bound}
    \EndIf
    \If{$\textsc{term}\ne\textsc{master\_optimal}$}
        \State \Return the master status \label{line:ppid-master-status}
    \EndIf

    \Statex \textit{Follower verification and incumbent update}
    \State Solve $\mathrm{SP}(x^t)$ to obtain $y^{\star,t}$ and $\psi^\star(x^t)$ \label{line:ppid-follower}
    \If{the follower solve is unresolved} \State \Return its status. \EndIf
    \State $UB_{\mathrm{SP}}^t\gets F(x^t,y^{\star,t})$ \label{line:ppid-upper-candidate}
    \If{$UB_{\mathrm{SP}}^t<UB^{t-1}$}
        \State $UB^t\gets UB_{\mathrm{SP}}^t$; $(\hat x^t,\hat y^t)\gets(x^t,y^{\star,t})$ \label{line:ppid-incumbent-update}
    \Else
        \State $UB^t\gets UB^{t-1}$; $(\hat x^t,\hat y^t)\gets(\hat x^{t-1},\hat y^{t-1})$ \label{line:ppid-incumbent-retain}
    \EndIf

    \Statex \textit{Optimality tests and catalog enrichment}
    \If{$UB^t=LB^t$}
        \State \Return $(\hat x^t,\hat y^t)$ \label{line:ppid-bound-certificate}
        \Comment{incumbent attains the lower bound}
    \EndIf
    \If{$\psi(y^t)=\psi^\star(x^t)$}
        \State \Return $(x^t,y^t)$ \label{line:ppid-response-certificate}
        \Comment{master response is follower-optimal}
    \EndIf
    \State $\Delta\mathcal S^t\gets\textsc{Extract}(x^t,y^t,y^{\star,t},\mathcal S^t)$ \label{line:ppid-extract}
    \If{no certified new pair is returned} \State \Return an unresolved status. \EndIf
    \State $\mathcal S^{t+1}\gets\mathcal S^t\cup\Delta\mathcal S^t$ \label{line:ppid-enrich}
    \State $t\gets t+1$ \label{line:ppid-next}
\EndWhile
\end{algorithmic}
\end{algorithm}

\clearpage
\begin{proof}[Proof of Theorem~\ref{thm:finite-convergence}]
Let $\beta$ denote the infimum of \eqref{eq:milp-milp-bilevel}.
By hypothesis, line~\ref{line:ppid-initialize} of Algorithm~\ref{alg:ppid} supplies a valid \textsc{ready} state satisfying
\[
\mathcal S^1\subseteq\mathcal S,\qquad
(\hat x^0,\hat y^0)\in\mathcal F_{\mathrm{BL}},
\qquad
LB^0\le\beta\le UB^0.
\]

Whenever \textsc{SolveMaster} returns a globally optimal master solution, Proposition~\ref{prop:bound-validity} gives
\[
LB^t=F(x^t,y^t)\le\beta.
\]
The exact follower solve in line~\ref{line:ppid-follower} gives
\[
y^{\star,t}\in\mathcal R(x^t)
\quad\Longrightarrow\quad
(x^t,y^{\star,t})\in\mathcal F_{\mathrm{BL}}.
\]
Consequently, $UB_{\mathrm{SP}}^t\ge\beta$.
The incumbent update in lines~\ref{line:ppid-incumbent-update}--\ref{line:ppid-incumbent-retain} preserves a bilevel-feasible incumbent with objective
\[
UB^t=\min\{UB^{t-1},UB_{\mathrm{SP}}^t\}\ge\beta.
\]
Hence the lower-bound and incumbent properties are maintained throughout every completed iteration.

\textit{(a) Correctness of optimality certificates.}
If \textsc{SolveMaster} returns \textsc{converged}, its valid bound-closure certificate gives
\[
UB^{t-1}\le LB^t\le\beta\le UB^{t-1}.
\]
Thus, the incumbent returned at line~\ref{line:ppid-master-certificate} attains $\beta$.

Similarly, at line~\ref{line:ppid-bound-certificate},
\[
LB^t\le\beta\le UB^t=LB^t,
\]
so the updated incumbent is globally optimal.

For the remaining certificate, the test preceding line~\ref{line:ppid-response-certificate} gives
\[
\psi(y^t)=\psi^\star(x^t)
\quad\Longrightarrow\quad
(x^t,y^t)\in\mathcal F_{\mathrm{BL}}.
\]
Since $(x^t,y^t)$ is also a global optimizer of the current master,
\[
\beta\le F(x^t,y^t)=LB^t\le\beta.
\]
Therefore, the returned master solution is globally optimal.
All three optimality certificates are valid, whereas unresolved status returns make no optimality claim.

\textit{(b) Finite catalog enrichment.}
If an iteration reaches line~\ref{line:ppid-extract}, master feasibility and failure of the follower-optimality test imply
\[
\psi(y^t)>\psi^\star(x^t).
\]
By Proposition~\ref{prop:violated-pair-existence}, there exists a previously ungenerated pair whose regional comparison is violated by the current master solution.
Since $(x^t,y^t)$ is feasible for the exact partial-catalog master, the follower subproblem has been solved exactly to obtain $y^{\star,t}\in\mathcal R(x^t)$, and the strict inequality above satisfies \eqref{eq:extract-input-gap}, all conditions of Proposition~\ref{prop:finite-exact-extraction} are satisfied.
Consequently, the exact all-row procedure recovers a previously ungenerated pair satisfying \eqref{eq:violated-pair-inequality} after at most $\binom{m}{n_R}$ candidate examinations.
Thus, \textsc{Extract} returns in finite time a set satisfying
\[
\emptyset\ne\Delta\mathcal S^t
\subseteq\mathcal S\setminus\mathcal S^t.
\]
The catalog update at line~\ref{line:ppid-enrich} therefore satisfies
\[
\mathcal S^{t+1}
=
\mathcal S^t\cup\Delta\mathcal S^t
\supsetneq
\mathcal S^t.
\]
In particular,
\[
|\mathcal S^{t+1}|
=
|\mathcal S^t|+|\Delta\mathcal S^t|
\ge
|\mathcal S^t|+1.
\]
By Proposition~\ref{prop:finite-response-representation}, $\mathcal S$ is finite.
Hence the number of catalog enrichments cannot exceed $|\mathcal S\setminus\mathcal S^1|$, independently of whether all required optimization calls finish.

\textit{(c) Finite global termination.}
Under the additional attainment and exact-solution assumptions, every required master and follower solve completes with its stipulated exact outcome in finite time.
As established in part~(b), whenever extraction is required, a previously ungenerated pair providing a violated comparison is recovered in finite time.
Consequently, every iteration that does not return an optimality certificate performs a strict catalog enrichment.

Part~(b) permits only finitely many such iterations.
If the complete catalog is reached, $\mathcal S^t=\mathcal S$, Proposition~\ref{prop:full-catalog-equivalence} gives
\[
\mathcal F_{\mathcal S^t}=\mathcal F_{\mathrm{BL}}.
\]
Any global optimizer returned by the master is then bilevel-feasible and necessarily passes follower verification.
No further catalog enrichment is required.
Consequently, Algorithm~\ref{alg:ppid} terminates after finitely many outer iterations, and part~(a) establishes global optimality of the returned solution.
\end{proof}

\clearpage
\section{Violated-pair extraction and its auxiliary LP}
\label{app:extraction}

This appendix describes the mathematical conditions and basis-recovery procedure used by \textsc{Extract}.
Let $(x^t,y^t)$ be feasible for the current exact partial-catalog master, let $y^{\star,t}\in\mathcal R(x^t)$ be a verified follower optimum, and let $\mathcal S^t$ be the working catalog.
Extraction is required when
\begin{equation}
\label{eq:extract-input-gap}
\delta^t:=\psi(y^t)-\psi^\star(x^t)>0.
\end{equation}
The objective is to recover a previously ungenerated admissible regional pair whose comparison is violated at $(x^t,y^t)$.
Master feasibility, rather than master optimality, is sufficient for the extraction arguments below.

\subsection{The fixed-integer auxiliary LP}
\label{subsec:extract-auxiliary-lp}

Fix the follower-integer assignment $k:=y^{\star,t,\mathsf Z}\in Y^{\mathsf Z}$, and let $n_R=\dim(y^{\mathsf R})$ and $m$ denote the number of rows of $G^{\mathsf R}$.
With $\theta(x,k)$ defined in \eqref{eq:parametric-rhs}, the auxiliary LP is
\begin{equation}
\label{eq:extract-aux}
\begin{aligned}
v_{\mathrm{AUX}}(x^t,k):=\min_{z\in\mathbb R^{n_R}}\quad
&d^{2\mathsf R\top}z+d^{2\mathsf Z\top}k\\
\text{s.t.}\quad
&G^{\mathsf R}z\ge\theta(x^t,k).
\end{aligned}
\end{equation}
The integer contribution is constant but is retained to allow direct comparison with the original follower optimal value $\psi^\star(x^t)$.

\begin{lemma}[Value of the verified fixed-integer auxiliary LP]
\label{lem:extract-aux-value}
Under the assumptions in Subsection~\ref{subsubsec:general-bilevel-formulation}, \eqref{eq:extract-aux} is feasible and bounded and attains
\begin{equation}
\label{eq:extract-aux-value}
v_{\mathrm{AUX}}(x^t,k)=\psi^\star(x^t).
\end{equation}
In particular, $y^{\star,t,\mathsf R}$ is an AUX optimizer, although it need not be a vertex of the fixed-integer feasible polyhedron.
\end{lemma}

\begin{proof}
Since $y^{\star,t}=(y^{\star,t,\mathsf R},k)\in\mathcal R(x^t)$, its continuous component is feasible for AUX.
Therefore,
\[
\begin{aligned}
v_{\mathrm{AUX}}(x^t,k)
&\le d^{2\mathsf R\top}y^{\star,t,\mathsf R}
+d^{2\mathsf Z\top}k\\
&=\psi^\star(x^t).
\end{aligned}
\]
Conversely, every AUX-feasible $z$ satisfies
\[
(z,k)\in\mathcal P(x^t)
\ \Longrightarrow\
d^{2\mathsf R\top}z+d^{2\mathsf Z\top}k
\ge\psi^\star(x^t).
\]
Consequently,
\[
v_{\mathrm{AUX}}(x^t,k)
\ge\psi^\star(x^t).
\]
Combining the two inequalities gives \eqref{eq:extract-aux-value} and establishes optimality of $y^{\star,t,\mathsf R}$ for AUX.
The AUX feasible polyhedron is nonempty, closed, and bounded under the standing assumptions, so its finite minimum is attained.
\end{proof}

The purpose of solving AUX is not to determine a new follower optimal value, but to obtain continuous primal and dual information for basis recovery.
A simplex solution provides an optimal basic feasible solution of the LP, together with row residuals and dual multipliers.
Recovering an admissible row basis of the original follower constraints nevertheless requires the checks described below.
Rows with no continuous-variable coefficients remain parameter-only feasibility conditions and must be included in the mathematical feasibility and critical-region checks.

\subsection{Basis proposals and degeneracy}
\label{subsec:extract-dual-certificate}

Let $\bar z$ be an exact AUX optimizer and define its active-row set as
\begin{equation}
\label{eq:extract-active-rows}
\mathcal A(\bar z):=
\left\{
i\in\{1,\ldots,m\}
\;\middle|\;
G_i^{\mathsf R}\bar z=\theta_i(x^t,k)
\right\}.
\end{equation}
If $\bar z$ is a vertex, then
\[
\operatorname{rank}
\bigl(G_{\mathcal A(\bar z)}^{\mathsf R}\bigr)=n_R.
\]
Hence the active rows contain at least one nonsingular row basis.
Under degeneracy, however, there may be more than $n_R$ active rows, and an arbitrary nonsingular selection need not satisfy dual feasibility.

The dual multipliers returned by AUX guide the selection of candidate rows.
In particular, complementary slackness implies
\[
\lambda_i>0
\ \Longrightarrow\
i\in\mathcal A(\bar z).
\]
When alternative multiplier information is useful, the following auxiliary certificate LP can be solved:
\begin{equation}
\label{eq:extract-dual-certificate-lp}
\min_{\mu\ge0}
\left\{
w^\top\mu
\;\middle|\;
G_{\mathcal A(\bar z)}^{\mathsf R\top}\mu
=d^{2\mathsf R}
\right\},
\qquad w_i>0.
\end{equation}
Feasibility follows from LP duality and complementary slackness, and the positive weights ensure bounded objective sublevel sets.
An optimal basic feasible solution of this LP supplies a linearly independent positive-multiplier support.
If necessary, additional active rows can be used to complete this support to a full row basis.
The weights guide candidate selection but do not determine basis admissibility.

Neither AUX nor the certificate LP is required to evaluate the admissibility of a proposed row basis: its basic primal response and basic dual multipliers can be computed directly as in \ref{app:fixed-integer-mplp}.
The purpose of these auxiliary solves is to guide the search toward promising candidate bases.

An AUX optimizer need not be a vertex, in which case its active rows may have rank less than $n_R$.
Furthermore, different optimal bases may represent the same degenerate vertex.
These difficulties do not affect the existence of an admissible optimal basis established by Proposition~\ref{prop:finite-response-representation}.
They affect only how candidate bases are obtained.
Regardless of the proposal mechanism, the recovered basis must satisfy the following acceptance conditions.

\subsection{The exact acceptance contract}
\label{subsec:extract-validation-fallback}

For a candidate pair $s=(k,p)$, require
\[
k\in Y^{\mathsf Z},
\qquad
|p|=n_R,
\qquad
\det(G_p^{\mathsf R})\ne0.
\]
The corresponding basic dual vector, basic primal response, and full follower value at $x^t$ are
\begin{equation}
\label{eq:extract-candidate-checks}
\begin{aligned}
\lambda_p&:=(G_p^{\mathsf R})^{-\top}d^{2\mathsf R},\\
z_p&:=(G_p^{\mathsf R})^{-1}\theta_p(x^t,k),\\
v_p&:=d^{2\mathsf R\top}z_p+d^{2\mathsf Z\top}k.
\end{aligned}
\end{equation}
Primal and dual feasibility require
\[
G^{\mathsf R}z_p\ge\theta(x^t,k),
\qquad
\lambda_p\ge0.
\]
These conditions establish that $z_p$ is an optimal basic feasible solution of the fixed-integer follower LP, including when the associated vertex is degenerate.
The additional acceptance conditions are
\begin{equation}
\label{eq:extract-value-separation-checks}
v_p=\psi^\star(x^t),
\qquad
\psi(y^t)-v_p>0,
\qquad
(k,p)\notin\mathcal S^t.
\end{equation}

For the verified integer assignment in Lemma~\ref{lem:extract-aux-value}, primal and dual feasibility already imply the value equality in \eqref{eq:extract-value-separation-checks}.
The explicit check is also useful when considering alternative integer assignments.
Primal feasibility at $x^t$ establishes that the critical region is nonempty.
The regional response, value, and critical region are then obtained from \eqref{eq:regional-follower-response}--\eqref{eq:fixed-integer-critical-region}.

A catalog pair is identified by its integer assignment and row-index set.
Different orderings of the same row set do not constitute different pairs, whereas distinct admissible bases may define different critical regions even if their responses coincide at the generating point.

\begin{proof}[Proof of Proposition~\ref{prop:violated-pair-existence}]
Fix $k=y^{\star,t,\mathsf Z}$.
By Lemma~\ref{lem:extract-aux-value} and Proposition~\ref{prop:finite-response-representation}, there exists an admissible basis $p$ such that the pair $s=(k,p)\in\mathcal S$ satisfies
\[
x^t\in\mathcal{CR}_s,
\qquad
\psi_s(x^t)=\psi^\star(x^t).
\]
By \eqref{eq:extract-input-gap},
\[
\psi_s(x^t)=\psi^\star(x^t)<\psi(y^t).
\]
Thus, the comparison associated with $s$ is violated by the current master solution.

Suppose, for contradiction, that $s\in\mathcal S^t$.
Since $x^t\in\mathcal{CR}_s$, feasibility of the partial-catalog master would imply
\[
\psi(y^t)\le\psi_s(x^t)=\psi^\star(x^t),
\]
contradicting \eqref{eq:extract-input-gap}. Therefore,
\[
s\in\mathcal S\setminus\mathcal S^t.
\]
Hence there exists a previously ungenerated active regional pair whose comparison is violated at $(x^t,y^t)$.
\end{proof}

\subsection{Conditional completeness of extraction}
\label{subsec:extract-conditional-completeness}

A finite reference construction fixes the verified integer assignment $k$ and enumerates all row sets $p\subseteq\{1,\ldots,m\}$ with $|p|=n_R$.
Each candidate is evaluated using the exact acceptance conditions above, and the procedure returns the first accepted pair.
Candidate ordering may use active-row and dual information, but no potentially admissible candidate may be excluded without a valid justification.

\begin{proposition}[Conditional completeness of all-row extraction]
\label{prop:finite-exact-extraction}
Under the assumptions in Subsection~\ref{subsubsec:general-bilevel-formulation}, suppose $(x^t,y^t)$ is feasible for the exact partial-catalog master, $y^{\star,t}\in\mathcal R(x^t)$ is verified exactly, and \eqref{eq:extract-input-gap} holds.
If all row sets are enumerated with the exact acceptance checks, without truncation or unsound rejections, the reference construction returns a pair $s\in\mathcal S\setminus\mathcal S^t$ satisfying
\begin{equation}
\label{eq:extract-output-contract}
x^t\in\mathcal{CR}_s,
\qquad
\psi_s(x^t)=\psi^\star(x^t)<\psi(y^t)
\end{equation}
after at most $\binom{m}{n_R}$ candidate examinations. This conclusion remains valid when the AUX optimizer itself is not a vertex or supplies no usable basis.
\end{proposition}

\begin{proof}
By Lemma~\ref{lem:extract-aux-value} and Proposition~\ref{prop:finite-response-representation}, there exists a basis $p_\star$ for the verified assignment $k$ satisfying
\[
p_\star\in\mathcal B(k),
\qquad
x^t\in\mathcal{CR}_{p_\star}(k),
\qquad
\psi_{(k,p_\star)}(x^t)=\psi^\star(x^t).
\]
By the novelty argument in the proof of Proposition~\ref{prop:violated-pair-existence},
\[
(k,p_\star)\in\mathcal S\setminus\mathcal S^t.
\]
Thus $p_\star$ satisfies all exact acceptance conditions and belongs to the enumerated set
\[
\mathcal E:=
\left\{
p\subseteq\{1,\ldots,m\}
\;\middle|\;
|p|=n_R
\right\},
\qquad
|\mathcal E|=\binom{m}{n_R}.
\]
Each candidate requires finitely many exact rank, linear-system, and inequality checks.
Since $p_\star$ cannot be eliminated by a valid rejection, complete enumeration must encounter an acceptable pair after at most $|\mathcal E|$ candidate examinations.
The acceptance conditions ensure that any returned pair satisfies \eqref{eq:extract-output-contract}.
\end{proof}

When $n_R=0$, the same mathematical construction uses the empty row basis, with all follower constraints checked as parameter-only conditions.

The reference construction in Proposition~\ref{prop:finite-exact-extraction} provides a constructive procedure for recovering a previously ungenerated violated pair in finite time, as required in the proof of Theorem~\ref{thm:finite-convergence}.
The same construction applies during initialization by taking the working catalog to be empty.
It does not require the particular optimizer returned by AUX to be basic, nor does it require enumeration of alternative follower-integer assignments.

Although Theorem~\ref{thm:finite-convergence} explicitly invokes the exact all-row procedure, its proof only requires that each call to \textsc{Extract} return, in finite time, a nonempty set of previously ungenerated pairs satisfying \eqref{eq:violated-pair-inequality}.
Any alternative extraction procedure satisfying this requirement preserves the conclusions of Theorem~\ref{thm:finite-convergence}.

\subsection{Numerical extraction and degeneracy handling}
\label{subsec:extract-numerical-realization}

The numerical implementation uses AUX to guide candidate generation rather than enumerating all row sets directly.
It considers a small collection of distinct integer assignments obtained from available follower responses whose objective values have been checked against the subproblem optimum.
For each assignment, AUX is solved, and candidate bases are constructed from near-active rows using the associated dual multipliers.
When local recovery is unsuccessful, the implementation enables alternative basis proposals using the certificate LP in \eqref{eq:extract-dual-certificate-lp} and, when reached, enumeration over all continuous follower constraint rows.

Each proposed pair is screened using the basic primal and dual quantities in \eqref{eq:extract-candidate-checks}, with numerical feasibility tolerances and a catalog-novelty check.
When the verified subproblem value is supplied, the reconstructed full follower value is also required to satisfy
\[
v_p\le\psi^\star(x^t)+\tau_\psi,
\]
where $\tau_\psi$ is the follower comparison tolerance reported in \ref{subsec:app-computational-reporting}. This numerical value check does not establish exact equality or independently certify strict violation of the master follower response.

The reported implementation ranks screened candidates using their potential to exclude previous follower-suboptimal responses, together with basis and dual information, and returns one selected regional pair per successful extraction.
If no usable pair is recovered, extraction remains unresolved.
The numerical search need not reach or complete the all-row enumeration, so its successful execution is not guaranteed by Proposition~\ref{prop:finite-exact-extraction}.

\clearpage
\section{Master-tree registry, SolveMaster pseudocode, and correctness proof}
\label{app:master-tree-oracle}

Fix a finite working catalog $\mathcal S^t$.
For a node $\nu$, let $\mathcal S^1(\nu)$ and $\mathcal S^0(\nu)$ denote the pairs fixed active and inactive along the path to $\nu$, respectively, with
\[
\mathcal S^1(\nu),\mathcal S^0(\nu)\subseteq\mathcal S^t,
\qquad
\mathcal S^1(\nu)\cap\mathcal S^0(\nu)=\emptyset.
\]
The exact node feasible set is
\[
\mathcal F_{\mathrm N}(\nu)
=
\left\{(x,y):\begin{aligned}
&x\in X,\quad y\in\mathcal P(x),\\
&\mathcal C_s^1(x,y)\quad\forall s\in\mathcal S^1(\nu),\\
&\mathcal C_s^0(x)\quad\forall s\in\mathcal S^0(\nu)
\end{aligned}\right\}.
\]
A node is a leaf when every pair in $\mathcal S^t$ has been assigned active or inactive, that is,
\[
\mathcal S^1(\nu)\cup\mathcal S^0(\nu)=\mathcal S^t.
\]
Here $\operatorname{val}$ denotes an infimum, with $\inf\emptyset=+\infty$.
The following set and value identities do not require every node minimum to be attained.

\begin{proposition}[Leaf representation]
\label{prop:app-leaf-representation}
With the exact active and inactive blocks,
\[
\mathcal F_{\mathcal S^t}
=
\bigcup_{\nu\in\operatorname{Leaves}(\mathcal S^t)}
\mathcal F_{\mathrm N}(\nu),
\]
where $\mathcal F_{\mathcal S^t}$ is the feasible set of the partial-catalog master. Consequently,
\[
\operatorname{val}
\bigl(
\mathrm{MP}(\mathcal S^t)
\bigr)
=
\min_{\nu\in\operatorname{Leaves}(\mathcal S^t)}
\operatorname{val}
\bigl(
\mathrm{NP}(\nu)
\bigr).
\]
\end{proposition}

\begin{proof}
Let $(x,y)\in\mathcal F_{\mathcal S^t}$.
For every pair $s\in\mathcal S^t$, the leader decision satisfies either $x\in\mathcal{CR}_s$ or $x\notin\mathcal{CR}_s$.
In the first case, master feasibility enforces $\mathcal C_s^1(x,y)$; in the second case, $\mathcal C_s^0(x)$ holds.
Assigning every pair accordingly defines a leaf $\nu$ satisfying $(x,y)\in\mathcal F_{\mathrm N}(\nu)$.
Hence,
\[
\mathcal F_{\mathcal S^t}
\subseteq
\bigcup_{\nu\in\operatorname{Leaves}(\mathcal S^t)}
\mathcal F_{\mathrm N}(\nu).
\]

Conversely, let $(x,y)\in\mathcal F_{\mathrm N}(\nu)$ for some leaf $\nu$.
Since every pair in $\mathcal S^t$ has been assigned, each corresponding conditional comparison is either enforced through its active block or rendered inapplicable through its inactive block.
Thus $(x,y)\in\mathcal F_{\mathcal S^t}$, giving
\[
\bigcup_{\nu\in\operatorname{Leaves}(\mathcal S^t)}
\mathcal F_{\mathrm N}(\nu)
\subseteq
\mathcal F_{\mathcal S^t}.
\]
This establishes the feasible-set equality.
Since the tree has finitely many leaves and all node problems minimize the same objective,
\[
\begin{aligned}
\operatorname{val}(\mathrm{MP}(\mathcal S^t))
&=\inf_{(x,y)\in\mathcal F_{\mathcal S^t}}F(x,y)\\
&=\min_{\nu\in\operatorname{Leaves}(\mathcal S^t)}
\inf_{(x,y)\in\mathcal F_{\mathrm N}(\nu)}F(x,y)\\
&=\min_{\nu\in\operatorname{Leaves}(\mathcal S^t)}
\operatorname{val}(\mathrm{NP}(\nu)).
\end{aligned}
\]
\end{proof}

If $\mu$ is a descendant of $\nu$, then
\[
\mathcal S^1(\nu)\subseteq\mathcal S^1(\mu),
\qquad
\mathcal S^0(\nu)\subseteq\mathcal S^0(\mu).
\]
Consequently,
\[
\mathcal F_{\mathrm N}(\mu)
\subseteq
\mathcal F_{\mathrm N}(\nu),
\]
and, for the minimization problem,
\begin{equation}
\label{eq:app-node-bound-inheritance}
LB_{\mathrm N}(\nu)
\le
\operatorname{val}(\mathrm{NP}(\nu))
\le
\operatorname{val}(\mathrm{NP}(\mu)).
\end{equation}
Hence a valid lower bound stored at an ancestor remains valid for all descendants.

\subsection{Frontier coverage and registry reuse between master calls}
\label{subsec:app-registry-validity}

Proposition~\ref{prop:app-leaf-representation} characterizes the master feasible set using all leaves of the tree.
During the search, however, \textsc{SolveMaster} may prune entire branches before generating their leaves.
To justify a master lower bound based on the open nodes, it suffices to show that at least one of them contains a master optimizer whenever the minimum is attained.
The lower bound of that node, and hence the smallest lower bound among all open nodes, cannot exceed the master minimum.

\emph{Coverage by the open frontier.}
Since the optimizer is generally unknown, we require the open nodes to cover every master-feasible point that matches or improves upon the incumbent.
Let $\mathrm{UB}$ be the objective value of the stored bilevel-feasible incumbent, or $+\infty$ if none is available.
Define
\begin{equation}
\label{eq:app-relevant-master-set}
\mathcal Q_t
:=
\left\{
(x,y)\in\mathcal F_{\mathcal S^t}
\;\middle|\;
F(x,y)\le\mathrm{UB}
\right\}.
\end{equation}
Since any bilevel-feasible incumbent is feasible for the exact master, $\mathcal Q_t$ contains every master optimizer whenever the minimum is attained.
If $\mathrm{UB}=+\infty$, then $\mathcal Q_t=\mathcal F_{\mathcal S^t}$.

Both $\mathcal S^t$ and $\mathrm{UB}$ remain fixed during a master call, so $\mathcal Q_t$ remains fixed as well.
The \emph{open frontier} $\mathcal V^{\textsc{open}}$ consists of the nodes eligible for selection.
The frontier may change during the search, but at the beginning of each iteration we require
\begin{equation}
\label{eq:app-frontier-coverage}
\mathcal Q_t
\subseteq
\bigcup_{\nu\in\mathcal V^{\textsc{open}}}
\mathcal F_{\mathrm N}(\nu).
\end{equation}
The inclusion can be strict because an internal node may admit points that violate comparisons for unassigned pairs.
Lemma~\ref{lem:app-frontier-preservation} establishes that the search preserves coverage, counting the selected node as part of the frontier during processing.
Lemma~\ref{lem:app-master-bound-validity} uses this property to justify the master lower-bound updates.

\emph{Registry validity.}
The registry $\mathcal V$ stores one record per generated activity assignment, including the assigned pairs, node lower bound, and any optimization certificate or continuation state.
At the beginning of each iteration, the records are partitioned as
\[
\mathcal V
=
\mathcal V^{\textsc{open}}
\mathbin{\dot\cup}
\mathcal V^{\textsc{expanded}}
\mathbin{\dot\cup}
\mathcal V^{\textsc{pruned}}
\mathbin{\dot\cup}
\mathcal V^{\textsc{closed}}.
\]
A solved leaf may remain open with its optimizer and exact value while another open node has a smaller lower bound.
Expanded nodes are represented by their children, pruned nodes are excluded from further search, and closed nodes are retained following a certified return.

A valid registry satisfies \eqref{eq:app-frontier-coverage}, stores valid node lower bounds, and reuses solved-node certificates only for unchanged node problems.
Each internal node is expanded at most once per call.
Pruning requires certified infeasibility or a valid bound $LB_{\mathrm N}(\nu)>\mathrm{UB}$.
A node with $LB_{\mathrm N}(\nu)=\mathrm{UB}$ may still contain a point of $\mathcal Q_t$.

A fresh registry with only the root open satisfies \eqref{eq:app-frontier-coverage} since the root represents the high-point relaxation and hence
\[
\mathcal Q_t
\subseteq
\mathcal F_{\mathcal S^t}
\subseteq
\mathcal F_{\mathrm N}(\nu_{\mathrm{root}}).
\]
The root may use a certified lower bound on this relaxation or $-\infty$.

\emph{Reuse between master calls.}
Adding comparisons restricts the master feasible set, so
\[
\mathcal S^t\subseteq\mathcal S^{t+1}
\quad\Longrightarrow\quad
\mathcal F_{\mathcal S^{t+1}}
\subseteq
\mathcal F_{\mathcal S^t}.
\]
Moreover, Algorithm~\ref{alg:ppid} supplies an incumbent value $\mathrm{UB}'\le\mathrm{UB}$ to the next call.
It follows that
\[
\begin{aligned}
\mathcal Q_{t+1}
&=
\left\{
(x,y)\in\mathcal F_{\mathcal S^{t+1}}
\;\middle|\;
F(x,y)\le\mathrm{UB}'
\right\}\\
&\subseteq
\mathcal Q_t.
\end{aligned}
\]
Previously pruned branches contained no point of $\mathcal Q_t$ and can therefore remain pruned.

A leaf closed upon certifying master optimality may need to be reopened.
A new comparison may exclude the previous optimizer while leaving other points of that leaf in $\mathcal Q_{t+1}$.
The next call must restore \eqref{eq:app-frontier-coverage} for the enlarged master by reopening closed nodes as needed or restarting from the root.

A former leaf becomes an internal node when new pairs remain unassigned.
Its optimizer and certificate remain valid for the unchanged node problem.
Its children inherit the lower bound by \eqref{eq:app-node-bound-inheritance}, although the optimizer may violate their added constraints.

A lower bound on the preceding master remains valid for the enlarged master because
\[
\mathrm{LB}
\le
\operatorname{val}(\mathrm{MP}(\mathcal S^t))
\le
\operatorname{val}(\mathrm{MP}(\mathcal S^{t+1})).
\]
An internal node may omit comparisons enforced by the preceding master, so its infimum may fall below $\mathrm{LB}$.
Thus, \textsc{SolveMaster} tracks $\mathrm{LB}$ separately from $LB_{\mathrm N}(\nu)$ and combines it with the tree lower bound only when updating the global master lower bound.

\subsection{Best-bound search and correctness}

At each iteration, Algorithm~\ref{alg:solve-master} selects an open node with the smallest stored lower bound.
If the node problem is unchanged and a certified optimizer is available, the algorithm reuses it.
Otherwise, it calls \textsc{ProcessNode} under the contract in \ref{app:node-oracle-appendix}.
The search can terminate by certifying either a global optimizer of the current master or global optimality of the supplied bilevel-feasible incumbent.

\setcounter{algorithm}{1}
\begin{algorithm}[H]
\footnotesize
\caption{\textsc{SolveMaster}: best-bound search on the active/inactive tree}
\label{alg:solve-master}
\begin{algorithmic}[1]
\setlength{\baselineskip}{10pt}
\Require Fixed catalog $\mathcal S^t$, a valid master lower bound $\mathrm{LB}$, and a fixed tie-breaking rule.
\Require $\mathrm{UB}=F(\hat x,\hat y)\in\mathbb R$ for a bilevel-feasible incumbent, or $\mathrm{UB}=+\infty$ if none is available.
\Ensure $(\textsc{term},x^\star,y^\star,\mathrm{LB})$; $x^\star,y^\star$ are supplied only for \textsc{master\_optimal}.
\State Prepare a valid registry $\mathcal V$ for $\mathcal S^t$ as in Subsection~\ref{subsec:app-registry-validity}. \label{ln:sm:registry}
\While{$\mathcal V^{\textsc{open}}\ne\emptyset$}
    \State Select and remove $\nu\in\arg\min_{\mu\in\mathcal V^{\textsc{open}}}LB_{\mathrm N}(\mu)$, resolving ties by the fixed rule. \label{ln:sm:select}
    \If{a certified finite optimizer $(x_\nu,y_\nu)$ is stored for the current $\mathrm{NP}(\nu)$}
        \State $\textsc{flag}\gets\textsc{solved}$; reuse $LB_{\mathrm N}(\nu)=F(x_\nu,y_\nu)$. \label{ln:sm:reuse}
    \Else
        \State $\textsc{flag}\gets\textsc{ProcessNode}(\nu;\mathrm{LB},\mathrm{UB})$. \label{ln:sm:process}
        \Comment{contract (N1)--(N5)}
    \EndIf
    \If{$\textsc{flag}\notin\{\textsc{infeasible},\textsc{solved},\textsc{cutoff}\}$}
        \State \Return $(\textsc{nonconverged},\emptyset,\emptyset,\mathrm{LB})$. \label{ln:sm:unsupported}
    \EndIf
    \If{$\textsc{flag}=\textsc{infeasible}$}
        \Comment{Case 1: prune by infeasibility}
        \State Move $\nu$ to $\mathcal V^{\textsc{pruned}}$; \textbf{continue}. \label{ln:sm:prune-infeasible}
    \EndIf
    \If{$LB_{\mathrm N}(\nu)>\mathrm{UB}$}
        \Comment{Case 2: strict bound pruning}
        \State Move $\nu$ to $\mathcal V^{\textsc{pruned}}$; \textbf{continue}. \label{ln:sm:prune-bound}
    \EndIf
    \If{$\textsc{flag}=\textsc{cutoff}$}
        \Comment{Case 3: defer unfinished processing}
        \State Reinsert $\nu$ into $\mathcal V^{\textsc{open}}$ with its updated bound and continuation state. \label{ln:sm:defer}
        \State $\mathrm{LB}\gets\max\bigl\{\mathrm{LB},\min_{\mu\in\mathcal V^{\textsc{open}}}LB_{\mathrm N}(\mu)\bigr\}$; \textbf{continue}. \label{ln:sm:defer-bound}
    \EndIf
    \State $\mathrm{LB}\gets\max\bigl\{\mathrm{LB},\min\{LB_{\mathrm N}(\nu),\min_{\mu\in\mathcal V^{\textsc{open}}}LB_{\mathrm N}(\mu)\}\bigr\}$. \label{ln:sm:tree-bound}
    \Comment{selected node is solved}
    \If{$\mathrm{UB}<+\infty$ and $\mathrm{LB}\ge\mathrm{UB}$} \label{ln:sm:certificate-test}
        \State Move $\nu$ to $\mathcal V^{\textsc{closed}}$; \Return $(\textsc{converged},\emptyset,\emptyset,\mathrm{LB})$. \label{ln:sm:certificate-return}
    \EndIf
    \If{$\nu$ is not a leaf}
        \Comment{Case 4: expand a solved internal node}
        \State Create children $\nu^{(0)},\nu^{(1)}$ for the next unassigned pair; set both child bounds to $LB_{\mathrm N}(\nu)$. \label{ln:sm:children}
        \State Move $\nu$ to $\mathcal V^{\textsc{expanded}}$; insert both children into $\mathcal V^{\textsc{open}}$. \label{ln:sm:expand}
        \State $\mathrm{LB}\gets\max\bigl\{\mathrm{LB},\min_{\mu\in\mathcal V^{\textsc{open}}}LB_{\mathrm N}(\mu)\bigr\}$; \textbf{continue}. \label{ln:sm:expand-bound}
    \Else
        \Comment{Case 5: assess a solved leaf}
        \State $\ell_{\mathrm{comp}}\gets\min_{\mu\in\mathcal V^{\textsc{open}}}LB_{\mathrm N}(\mu)$. \label{ln:sm:competing}
        \If{$LB_{\mathrm N}(\nu)>\ell_{\mathrm{comp}}$}
            \Comment{Case 5a: retain the solved candidate}
            \State Reinsert $\nu$ into $\mathcal V^{\textsc{open}}$, preserving its optimizer and exact value; \textbf{continue}. \label{ln:sm:retain}
        \Else
            \Comment{Case 5b: certify master optimality}
            \State Move $\nu$ to $\mathcal V^{\textsc{closed}}$; $\mathrm{LB}\gets LB_{\mathrm N}(\nu)$. \label{ln:sm:master-value}
            \State \Return $(\textsc{master\_optimal},x_\nu,y_\nu,\mathrm{LB})$. \label{ln:sm:master-return}
        \EndIf
    \EndIf
\EndWhile
\State \Return $(\textsc{nonconverged},\emptyset,\emptyset,\mathrm{LB})$. \label{ln:sm:exhausted}
\end{algorithmic}
\end{algorithm}

A \textsc{solved} node record stores a finite attained optimizer and satisfies
\[
LB_{\mathrm N}(\nu)
=
\operatorname{val}(\mathrm{NP}(\nu))
=
F(x_\nu,y_\nu),
\]
as required by condition (N3).
The reuse step in line~\ref{ln:sm:reuse} applies only while that node problem remains unchanged.
Empty minima are interpreted as $+\infty$.

The first lemma shows that each nonterminal iteration preserves coverage of $\mathcal Q_t$.
The second uses this property to establish validity of the tree and master lower bounds.

\begin{lemma}[Preservation of the open frontier]
\label{lem:app-frontier-preservation}
Suppose Algorithm~\ref{alg:solve-master} begins with a valid registry and \textnormal{\textsc{ProcessNode}} satisfies the node-processing contract.
Then
\[
\mathcal Q_t
\subseteq
\bigcup_{\mu\in\mathcal V^{\textnormal{\textsc{open}}}}
\mathcal F_{\mathrm N}(\mu)
\]
holds at the beginning of every search iteration and after every completed nonterminal iteration.
During the processing of a selected node $\nu$, before its subsequent registry transition, the same coverage property holds with the effective frontier
\begin{equation}
\label{eq:app-effective-frontier}
\mathcal W
:=
\mathcal V^{\textnormal{\textsc{open}}}\cup\{\nu\}.
\end{equation}
\end{lemma}

\begin{proof}
We prove the coverage property by induction on the number of completed nonterminal iterations.
At initialization, registry validity establishes \eqref{eq:app-frontier-coverage}.
Suppose this property holds at the beginning of an iteration, and let $\nu$ be the node selected and removed from the open list in line~\ref{ln:sm:select}.
Since the remaining open nodes together with $\nu$ constitute the preceding frontier,
\[
\mathcal Q_t
\subseteq
\bigcup_{\mu\in\mathcal W}
\mathcal F_{\mathrm N}(\mu).
\]
It remains to establish that the subsequent nonterminal registry transition preserves coverage.

\textit{Case 1: pruning by infeasibility.}
By condition (N2), an infeasibility certificate implies
\[
\mathcal F_{\mathrm N}(\nu)=\emptyset.
\]
Removing $\nu$ in line~\ref{ln:sm:prune-infeasible} therefore removes no point of $\mathcal Q_t$.

\textit{Case 2: strict bound pruning.}
The pruning test requires $LB_{\mathrm N}(\nu)>\mathrm{UB}$.
By validity of the node lower bound, every $(x,y)\in\mathcal F_{\mathrm N}(\nu)$ satisfies
\[
F(x,y)
\ge
\operatorname{val}(\mathrm{NP}(\nu))
\ge
LB_{\mathrm N}(\nu)
>
\mathrm{UB}.
\]
Consequently,
\[
\mathcal Q_t\cap\mathcal F_{\mathrm N}(\nu)=\emptyset.
\]
The selected node can therefore be removed in line~\ref{ln:sm:prune-bound} without losing any relevant master-feasible point.

\textit{Case 3: cutoff and deferral.}
Under condition (N4), a \textsc{cutoff} return preserves the node lower bound and continuation state.
Line~\ref{ln:sm:defer} reinserts the same node with its exact feasible set unchanged, restoring coverage.

\textit{Case 4: expansion of a solved internal node.}
Let $s$ be the next unassigned pair.
The two children $\nu^{(0)}$ and $\nu^{(1)}$ impose the inactive and active blocks of $s$, respectively.
Every master-feasible point satisfies one of these alternatives.
Thus,
\[
\begin{aligned}
\mathcal Q_t\cap\mathcal F_{\mathrm N}(\nu)
=
\mathcal Q_t\cap
\bigl(
\mathcal F_{\mathrm N}(\nu^{(0)})
\cup
\mathcal F_{\mathrm N}(\nu^{(1)})
\bigr).
\end{aligned}
\]
Replacing the parent by its children in line~\ref{ln:sm:expand} therefore preserves coverage of $\mathcal Q_t$.
Moreover, the inherited child bounds are valid by \eqref{eq:app-node-bound-inheritance}.

\textit{Case 5a: retention of a solved leaf.}
If another open node has a smaller competing lower bound, the selected leaf is reinserted with its certified optimizer and exact value in line~\ref{ln:sm:retain}.
Its feasible set remains unchanged, so the preceding coverage is again restored.

The bound-closure return and Case~5b are terminal events, for which no subsequent frontier update is required.
Thus every nonterminal iteration preserves \eqref{eq:app-frontier-coverage}, completing the induction.
\end{proof}

Branching may remove points of an internal-node relaxation that violate a newly imposed conditional comparison.
Lemma~\ref{lem:app-frontier-preservation} ensures that every point of $\mathcal Q_t$ remains covered.

\begin{lemma}[Validity of the master lower bound]
\label{lem:app-master-bound-validity}
Suppose the current master $\mathrm{MP}(\mathcal S^t)$ attains a finite minimum, the supplied $\mathrm{UB}$ is valid, and the input $\mathrm{LB}$ is a valid lower bound on the master minimum.
Under the hypotheses of Lemma~\ref{lem:app-frontier-preservation}, the tree lower bound is valid at each update in lines~\ref{ln:sm:defer-bound}, \ref{ln:sm:tree-bound}, and~\ref{ln:sm:expand-bound} of Algorithm~\ref{alg:solve-master}.
Consequently, each such update preserves
\[
\mathrm{LB}
\le
\operatorname{val}(\mathrm{MP}(\mathcal S^t)).
\]
\end{lemma}

\begin{proof}
Let
\[
z_t:=\operatorname{val}(\mathrm{MP}(\mathcal S^t)),
\]
and let $(x_t^\star,y_t^\star)$ attain this value.
If $\mathrm{UB}$ is finite, the supplied bilevel-feasible incumbent is also feasible for the exact partial-catalog master, so $z_t\le\mathrm{UB}$.
This inequality also holds when $\mathrm{UB}=+\infty$.
Consequently,
\[
(x_t^\star,y_t^\star)\in\mathcal Q_t.
\]

Let $\mathcal W$ denote the effective frontier when a node is being processed, or the open frontier after a completed nonterminal registry update.
By Lemma~\ref{lem:app-frontier-preservation}, there exists a node $\mu^\star\in\mathcal W$ such that
\[
(x_t^\star,y_t^\star)
\in\mathcal F_{\mathrm N}(\mu^\star).
\]
By the validity of the stored node bounds under condition (N1),
\[
\begin{aligned}
\min_{\mu\in\mathcal W}LB_{\mathrm N}(\mu)
&\le LB_{\mathrm N}(\mu^\star)\\
&\le\operatorname{val}(\mathrm{NP}(\mu^\star))\\
&\le F(x_t^\star,y_t^\star)
=z_t.
\end{aligned}
\]
Thus the tree lower bound
\[
LB_{\mathrm{tree}}
:=
\min_{\mu\in\mathcal W}LB_{\mathrm N}(\mu)
\]
is a valid lower bound on the current master minimum.

The global updates in lines~\ref{ln:sm:defer-bound}, \ref{ln:sm:tree-bound}, and~\ref{ln:sm:expand-bound} take the form
\[
\mathrm{LB}_{\mathrm{new}}
=
\max\{\mathrm{LB}_{\mathrm{old}},LB_{\mathrm{tree}}\}.
\]
If $\mathrm{LB}_{\mathrm{old}}\le z_t$, then
\[
\mathrm{LB}_{\mathrm{new}}
=
\max\{\mathrm{LB}_{\mathrm{old}},LB_{\mathrm{tree}}\}
\le z_t.
\]
Since the supplied initial master lower bound is valid, the result follows by induction over the lower-bound updates.
\end{proof}

In particular, the update in line~\ref{ln:sm:tree-bound} includes the selected node because it has been removed from the open list but has not yet been pruned, reinserted, or replaced by its children.
Omitting that node could invalidate the tree lower bound.
The maintained global bound $\mathrm{LB}$ is distinct from the stored node bounds and is not used as a substitute for an individual node lower bound.

\begin{theorem}[Finite termination and correctness of \textnormal{\textsc{SolveMaster}}]
\label{thm:app-solve-master-correctness}
Fix a finite working catalog $\mathcal S^t$ and use the exact active and inactive blocks in \eqref{eq:active-inactive-blocks}.
Suppose that $\mathrm{MP}(\mathcal S^t)$ is feasible and attains a finite minimum, the input $\mathrm{LB}$ is a valid lower bound on that minimum, and the initial registry is valid in the sense of Subsection~\ref{subsec:app-registry-validity}.
Assume that \textnormal{\textsc{ProcessNode}} satisfies the node-processing contract in \ref{app:node-oracle-appendix}, including the restriction to the three permitted return flags and conditions (N1)--(N5).
In particular, every call terminates in finite time, a solved record stores the attained node minimum as its lower bound, and repeated selection of an unresolved node cannot cause indefinite deferral.
Let $\mathrm{UB}$ be the objective value of an available bilevel-feasible incumbent, or $+\infty$ if no incumbent is available.
Then Algorithm~\ref{alg:solve-master} terminates after finitely many node selections with one of the following outcomes.
\begin{enumerate}[label=(\roman*),leftmargin=*]
\item It returns \textnormal{\textsc{master\_optimal}} with a global optimizer $(x^\star,y^\star)$ of $\mathrm{MP}(\mathcal S^t)$ and $\mathrm{LB}=F(x^\star,y^\star)$.
\item It returns \textnormal{\textsc{converged}} with a valid master lower bound certifying that the supplied bilevel-feasible incumbent is globally optimal for the bilevel problem.
\end{enumerate}
\end{theorem}

\begin{proof}
Let $z_t=\operatorname{val}(\mathrm{MP}(\mathcal S^t))$ and let $\beta$ denote the infimum of the original bilevel problem.
Lemmas~\ref{lem:app-frontier-preservation} and~\ref{lem:app-master-bound-validity} establish frontier coverage and validity of the lower bounds used in the search.
Part~(a) verifies the guarantees in items~(i) and~(ii) for the two certified returns.
Part~(b) rules out both \textsc{nonconverged} returns.
Part~(c) shows that the search cannot continue indefinitely.

\textit{(a) Correctness of the two certified returns.}

\textit{(i) Master optimality.}
Suppose the algorithm reaches Case~5b with a solved leaf $\nu$.
By condition (N3) and the certificate-reuse rule, the stored optimizer satisfies
\[
c
:=
LB_{\mathrm N}(\nu)
=
\operatorname{val}(\mathrm{NP}(\nu))
=
F(x_\nu,y_\nu).
\]
Since $\nu$ is a leaf, Proposition~\ref{prop:app-leaf-representation} gives $(x_\nu,y_\nu)\in\mathcal F_{\mathcal S^t}$.
Therefore,
\[
z_t\le c.
\]

The Case~5b condition gives
\[
c\le\ell_{\mathrm{comp}}
=
\min_{\mu\in\mathcal V^{\textsc{open}}}
LB_{\mathrm N}(\mu).
\]
Including the selected leaf in the effective frontier, we obtain
\[
\begin{aligned}
LB_{\mathrm{tree}}
&=
\min_{\mu\in\mathcal W}LB_{\mathrm N}(\mu)\\
&=
\min\{c,\ell_{\mathrm{comp}}\}
=c.
\end{aligned}
\]
Lemma~\ref{lem:app-master-bound-validity} gives $LB_{\mathrm{tree}}\le z_t$ at line~\ref{ln:sm:tree-bound}, and the frontier is unchanged when Case~5b is reached.
Hence
\[
z_t\le c=LB_{\mathrm{tree}}\le z_t,
\]
which establishes
\[
z_t=c=F(x_\nu,y_\nu).
\]
Thus the \textsc{master\_optimal} return in lines~\ref{ln:sm:master-value}--\ref{ln:sm:master-return} supplies a global optimizer of the current master and its exact minimum.

\textit{(ii) Bound closure.}
The certificate test in line~\ref{ln:sm:certificate-test} requires a finite incumbent value and $\mathrm{LB}\ge\mathrm{UB}$.
By Lemma~\ref{lem:app-master-bound-validity}, Proposition~\ref{prop:bound-validity}, and feasibility of the supplied incumbent,
\[
\mathrm{UB}
\le
\mathrm{LB}
\le
z_t
\le
\beta
\le
\mathrm{UB}.
\]
All inequalities must therefore hold as equalities.
In particular,
\[
F(\hat x,\hat y)=\mathrm{UB}=\beta,
\]
so the supplied incumbent is globally optimal for the bilevel problem.
Hence the \textsc{converged} return in line~\ref{ln:sm:certificate-return} is correct.

\textit{(b) Impossibility of an unresolved return.}
The permitted node-oracle flags exclude the unsupported-status return in line~\ref{ln:sm:unsupported}.
It remains to show that the final \textsc{nonconverged} return in line~\ref{ln:sm:exhausted} cannot be reached.

Since the current master attains a finite minimum, there exists a master optimizer $(x_t^\star,y_t^\star)$ satisfying
\[
F(x_t^\star,y_t^\star)=z_t\le\mathrm{UB}.
\]
Consequently,
\[
(x_t^\star,y_t^\star)\in\mathcal Q_t,
\qquad
\mathcal Q_t\ne\emptyset.
\]
By Lemma~\ref{lem:app-frontier-preservation}, at the beginning of the search and after every completed nonterminal iteration,
\[
\mathcal Q_t
\subseteq
\bigcup_{\mu\in\mathcal V^{\textsc{open}}}
\mathcal F_{\mathrm N}(\mu).
\]
At each such point in the search, at least one open node contains $(x_t^\star,y_t^\star)$.

Suppose, for contradiction, that the algorithm reaches line~\ref{ln:sm:exhausted}.
The loop must then have ended without a certified return and with $\mathcal V^{\textsc{open}}=\emptyset$.
However, frontier coverage gives
\[
\emptyset
\ne
\mathcal Q_t
\subseteq
\bigcup_{\mu\in\emptyset}
\mathcal F_{\mathrm N}(\mu)
=
\emptyset,
\]
a contradiction.
The open list may be temporarily empty while the last selected node is being processed, but that node remains in the effective frontier until its registry transition.
Thus neither \textsc{nonconverged} return can occur.

\textit{(c) Finite termination.}
Each branching step assigns a new pair from the finite catalog $\mathcal S^t$, so the tree is finite.
The registry stores each assignment once.
Cases~1 and~2 permanently prune a node, and Case~4 expands each internal node at most once.
By condition (N5), a given node can be deferred in Case~3 only finitely many times because it retains its continuation state.
Thus Cases~1--4 can occur only finitely many times.

Suppose Case~5a reinserts a solved leaf $\nu$ with its certified exact value
\[
c=LB_{\mathrm N}(\nu)=F(x_\nu,y_\nu).
\]
Since $\nu$ was not pruned in Case~2, $c\le\mathrm{UB}$.
If the same leaf is selected again, the best-bound selection rule in line~\ref{ln:sm:select} ensures
\[
c\le
\min_{\mu\in\mathcal V^{\textsc{open}}}
LB_{\mathrm N}(\mu)
=
\ell_{\mathrm{comp}},
\]
where the minimum excludes $\nu$.
Line~\ref{ln:sm:reuse} preserves $c$ because the node problem is unchanged, and $\mathrm{UB}$ remains fixed.
The search therefore returns by bound closure or Case~5b, so Case~5a occurs at most once per leaf.

Only finitely many nonterminal iterations can occur, and each node-processing call terminates in finite time.
By part~(b), the algorithm must therefore return at line~\ref{ln:sm:master-return} or line~\ref{ln:sm:certificate-return}.
Part~(a) establishes that these returns satisfy items~(i) and~(ii), respectively.
\end{proof}

\clearpage
\section{Node-processing contract and indicator formulation}
\label{app:node-oracle-appendix}

This appendix specifies the node-processing contract used by Algorithm~\ref{alg:solve-master} and develops the indicator formulation used in the numerical implementation.
For the exact node problem~\eqref{eq:node-problem-compact}, a conforming invocation of \textsc{ProcessNode} returns one of three flags: \textsc{infeasible}, \textsc{solved}, or \textsc{cutoff}.
The following conditions are required.

\begin{enumerate}[label=(N\arabic*),leftmargin=*]
\item \textit{Valid node lower bound.} Every stored $LB_{\mathrm N}(\nu)$ satisfies
\[
LB_{\mathrm N}(\nu)\le
\operatorname{val}(\mathrm{NP}(\nu)).
\]
A bound update retains the maximum of the old stored bound and the new certified bound, so the stored bound does not decrease while the node problem is unchanged.

\item \textit{Infeasibility certificate.} An \textsc{infeasible} return is made only after
\[
\mathcal F_{\mathrm N}(\nu)=\emptyset
\]
has been certified.

\item \textit{Solved-node certificate.} A \textsc{solved} return stores a finite attained node minimum and a corresponding optimizer $(x_\nu,y_\nu)$ satisfying
\[
LB_{\mathrm N}(\nu)
=
\operatorname{val}(\mathrm{NP}(\nu))
=
F(x_\nu,y_\nu).
\]
The optimizer and its certificate are preserved for reuse while the node constraints remain unchanged.

\item \textit{Cutoff as deferral.} A \textsc{cutoff} return preserves the valid node bound and the continuation information required to resume processing.
The cutoff flag alone does not justify pruning.

\item \textit{Finite completion.} Each invocation returns in finite time.
If a fixed unresolved node continues to be selected with its saved state, after finitely many calls it returns \textsc{solved} or \textsc{infeasible}, or supplies a bound $LB_{\mathrm N}(\nu)>\mathrm{UB}$ that permits pruning in Case~2 of Algorithm~\ref{alg:solve-master}.
\end{enumerate}

These conditions specify the node-processing requirements of Theorem~\ref{thm:app-solve-master-correctness}.
Attainment of the master minimum does not itself guarantee attainment of every internal-node minimum.
In particular, although successful HPR-based initialization bounds subsequent node problems from below, their exact inactive blocks may lead to unattained infima.
An unresolved node-processing outcome therefore cannot be treated as a solved-node or infeasibility certificate.

The exact theorem uses the inactive-region disjunction in \eqref{eq:inactive-region-disjunction}.
The numerical formulation below instead uses the separated inactive block in \eqref{eq:inactive-separated-block}, with $\varepsilon_{\mathrm{CR}}>0$.

\subsection{Indicator formulation of a separated node}
\label{subsec:app-indicator-node}

We first give an indicator encoding applicable to both the monolithic formulation in \eqref{eq:app-full-catalog-indicator-model} and the node formulation in \eqref{eq:node-problem-compact}.
For a catalog pair $s=(k,p)$, introduce a local continuous response $z_s\in\mathbb R^{n_R}$ satisfying
\[
G_p^{\mathsf R}z_s=\theta_p(x,k).
\]
Since $G_p^{\mathsf R}$ is nonsingular,
\[
z_s
=
(G_p^{\mathsf R})^{-1}\theta_p(x,k)
=
y_s^{\mathsf R}(x).
\]
Define the remaining-row residuals by
\[
r_{si}(x,z_s)
:=
G_i^{\mathsf R}z_s-\theta_i(x,k),
\qquad i\in q(p).
\]

Let $\zeta_s\in\{0,1\}$ denote the activity indicator introduced in \eqref{eq:master-activity-indicators}.
The basis equations and active block can be represented as
\begin{subequations}
\label{eq:app-indicator-active}
\begin{align}
G_p^{\mathsf R}z_s
&=\theta_p(x,k),\\
\zeta_s=1
&\Longrightarrow
r_{si}(x,z_s)\ge0,
\qquad i\in q(p),\\
\zeta_s=1
&\Longrightarrow
\psi(y)\le
d^{2\mathsf R\top}z_s+d^{2\mathsf Z\top}k.
\end{align}
\end{subequations}

The separated inactive block requires at least one of the inequalities defining the critical region to be violated by a margin of at least $\varepsilon_{\mathrm{CR}}$.
Since the violated inequality is not known in advance, we introduce a binary witness variable $w_{si}$ for each remaining row $i\in q(p)$.
Setting $w_{si}=1$ selects row $i$ to certify that $x$ lies outside the critical region under the separation convention.
The separated inactive block can then be represented as
\begin{subequations}
\label{eq:app-indicator-inactive}
\begin{align}
\sum_{i\in q(p)}w_{si}
&\ge1-\zeta_s,\\
w_{si}
&\le1-\zeta_s,
\qquad i\in q(p),\\
w_{si}=1
&\Longrightarrow
r_{si}(x,z_s)\le-\varepsilon_{\mathrm{CR}},
\qquad i\in q(p),\\
w_{si}&\in\{0,1\},
\qquad i\in q(p).
\end{align}
\end{subequations}
When $\zeta_s=1$, the first constraint in \eqref{eq:app-indicator-inactive} reduces to $\sum_{i\in q(p)}w_{si}\ge0$, which is automatically satisfied by the binary witness variables.
The second constraint reduces to $w_{si}\le0$ for every $i\in q(p)$, forcing all witness variables to zero.
Consequently, none of the witness implications is activated, and critical-region membership and the objective comparison are enforced by \eqref{eq:app-indicator-active}.

When $\zeta_s=0$, the second constraint reduces to $w_{si}\le1$, which is automatically satisfied.
The first constraint now requires $\sum_{i\in q(p)}w_{si}\ge1$, so at least one witness variable must equal one.
For each row $i$ with $w_{si}=1$, the corresponding indicator constraint enforces
\[
r_{si}(x,z_s)\le-\varepsilon_{\mathrm{CR}}.
\]
Thus, at least one inequality defining the critical region must be violated by a margin of at least $\varepsilon_{\mathrm{CR}}$.
Multiple rows may serve as witnesses, although a single witness is sufficient to establish inactivity.

Together with $x\in X$, $y\in\mathcal P(x)$, and the objective $F(x,y)$, these constraints provide a common indicator formulation with two specializations:

\begin{itemize}
\item \textit{Monolithic formulation.} Include the blocks \eqref{eq:app-indicator-active} and \eqref{eq:app-indicator-inactive} for every $s\in\mathcal S$, leaving all activity indicators free.
This gives the separated counterpart of \eqref{eq:app-full-catalog-indicator-model}.

\item \textit{Node formulation.} Include blocks only for $s\in\mathcal S^1(\nu)\cup\mathcal S^0(\nu)$, fixing $\zeta_s=1$ for the active pairs and $\zeta_s=0$ for the inactive pairs.
Unassigned pairs impose no block.
\end{itemize}

In the node formulation, the fixed activity indicators can be eliminated.
Active pairs require only linear constraints, while inactive pairs retain the binary witness variables and their one-way indicator constraints.
An empty witness set makes the inactive alternative infeasible.

\begin{proposition}[Projection of the indicator node]
\label{prop:app-indicator-node-projection}
For a fixed assignment of activity indicators and $\varepsilon_{\mathrm{CR}}>0$, with all critical-region membership rows represented in \eqref{eq:app-indicator-active} and \eqref{eq:app-indicator-inactive}, the projection onto $(x,y)$ of the indicator-constrained node equals the feasible set of the node formed with the active block and the separated inactive block in \eqref{eq:inactive-separated-block}.
Since the objective depends only on $(x,y)$, their infima agree, and attained solutions project and lift between the two formulations.
\end{proposition}

\begin{proof}
For every included pair $s=(k,p)$, the nonsingular basis equations imply
\[
z_s=y_s^{\mathsf R}(x).
\]
Thus the residuals and objective expressions in the indicator formulation coincide with those defined by the regional response.

For $\zeta_s=1$, \eqref{eq:app-indicator-active} gives
\[
\begin{aligned}
r_{si}(x,z_s)&\ge0,
\qquad i\in q(p),\\
\psi(y)&\le\psi_s(x).
\end{aligned}
\]
These are precisely the conditions of $\mathcal C_s^1(x,y)$.
The witness constraints are satisfied by setting $w_{si}=0$ for all $i\in q(p)$.

For $\zeta_s=0$, the witness constraints imply
\[
\begin{aligned}
\sum_{i\in q(p)}w_{si}\ge1
&\Longrightarrow
\exists i\in q(p):w_{si}=1\\
&\Longrightarrow
\exists i\in q(p):
r_{si}(x,z_s)\le-\varepsilon_{\mathrm{CR}}.
\end{aligned}
\]
This is exactly the separated inactive block $\mathcal C_{s,\varepsilon}^0(x)$.
Conversely, if $\mathcal C_{s,\varepsilon}^0(x)$ holds, choose a witnessing row $i^\star\in q(p)$ and set
\[
w_{si^\star}=1,
\qquad
w_{si}=0
\quad
\forall i\in q(p)\setminus\{i^\star\}.
\]
The witness constraints are then satisfied.

Consequently, each assigned block has the same projection as its corresponding active or separated inactive block.
The auxiliary variables are local to their respective pairs, so the argument applies simultaneously to every assigned pair.
Both models retain the same original feasibility constraints and objective $F(x,y)$, establishing the projection and objective-value equivalence.
\end{proof}

The same blockwise argument applies when the activity indicators remain free, establishing the equivalence between the monolithic separated formulation and the common indicator encoding.
This equivalence concerns the separated formulation, not the exact formulation with strict inactive inequalities.

All rows relevant to critical-region membership must participate in the activity alternatives, including parameter-only rows when present.
The reported implementation stores such rows separately and enforces them in both alternatives.
All reported instances have no separately stored parameter-only rows ($m_0=0$), so this implementation restriction does not affect their node formulations.

\subsection{Witness screening and formulation reuse}

The indicator formulation can be reduced by eliminating witness variables associated with rows that cannot certify a separated violation.
For a remaining row $i\in q(p)$, let $a_{si}$ satisfy the verified row identity
\[
G_i^{\mathsf R}=a_{si}^{\top}G_p^{\mathsf R}.
\]
Writing $A=[A^{\mathsf R}\ A^{\mathsf Z}]$ and substituting the basis equations gives
\begin{equation}
\label{eq:app-witness-residual}
\begin{aligned}
r_{si}(x,z_s)
&=a_{si}^{\top}\theta_p(x,k)-\theta_i(x,k)\\
&=a_{si}^{\top}(g_p-G_p^{\mathsf Z}k)
-(g_i-G_i^{\mathsf Z}k)\\
&\quad +(A_i-a_{si}^{\top}A_p)x.
\end{aligned}
\end{equation}
This expression is affine in the leader decision.
A certified lower bound $\underline r_{si}$ can be obtained over an outer box containing $X$.
If
\[
\underline r_{si}>-\varepsilon_{\mathrm{CR}},
\]
row $i$ cannot satisfy the required witness inequality, so its witness variable can be removed without changing the separated disjunction. Rows for which this condition cannot be certified are retained.

A child node retains its parent's constraints and adds one activity block.
This permits reuse of the parent formulation and, in some cases, its optimal solution.

\begin{lemma}[Transfer of an attained parent optimum]
\label{lem:app-child-optimum-transfer}
Let $\mu$ be a child of $\nu$, with the same objective and node feasible sets satisfying $\mathcal F_{\mathrm N}(\mu)\subseteq\mathcal F_{\mathrm N}(\nu)$ after projection onto $(x,y)$.
Suppose $(x_\nu,y_\nu)$ attains the finite parent minimum.
If this pair admits a feasible extension to the additional constraints of the child, then it attains the child minimum, and the two minima are equal.
\end{lemma}

\begin{proof}
By the ancestor--descendant relation established in \ref{app:master-tree-oracle},
\[
\operatorname{val}(\mathrm{NP}(\nu))
\le
\operatorname{val}(\mathrm{NP}(\mu)).
\]
The feasible extension of the parent optimizer gives the reverse inequality:
\[
\operatorname{val}(\mathrm{NP}(\mu))
\le
F(x_\nu,y_\nu)
=
\operatorname{val}(\mathrm{NP}(\nu)).
\]
Hence
\[
\operatorname{val}(\mathrm{NP}(\mu))
=
\operatorname{val}(\mathrm{NP}(\nu))
=
F(x_\nu,y_\nu),
\]
and the parent optimizer attains the child minimum.
\end{proof}

The lemma applies to both exact and separated node problems, provided the same formulation is used for the parent and child.
Formulation reuse alone does not imply optimum transfer; the additional child constraints must also be satisfied.

\subsection{Numerical node processing}

The reported implementation solves the separated node problem as an indicator-constrained MILP using Gurobi \citep{gurobi2026manual}.
Witness screening, formulation reuse, and parent-optimum transfer are used when their respective numerical checks succeed.
Otherwise, the node is solved directly.
The numerical lower endpoint is the smaller of the solver objective bound and the primal objective, and unresolved solves do not provide optimality certificates.
The reported implementation does not use the optional \textsc{cutoff} return.
All numerical certificates remain subject to solver tolerances and the separation qualification in Subsection~\ref{subsec:nonattainment-separation}; they do not constitute exact certificates for the original strict-inequality formulation.

\subsection{Region separation and numerical tolerances}
\label{subsec:region-separation-tolerances}

A large separation margin can exclude near-optimal decisions just outside a critical region.
A very small margin can make it difficult for the solver to distinguish those decisions from points on the boundary.

\emph{Effect of the margin in exact arithmetic.}
In Subsection~\ref{subsec:nonattainment-separation}, the continuous response $y_{s_1}^{\mathsf R}(x)$ in \eqref{eq:illus-ex1-seed} is zero at $\tau=8$.
A positive margin prevents the binding nonnegativity row from incorrectly certifying inactivity.
At $\tau=8.0001$, the response is $-0.00005$, so the pair is inactive.
A margin of $0.0001$ excludes this decision, whereas any positive margin at most $0.00005$ retains it.
This same reasoning establishes the limit stated in Subsection~\ref{subsec:active-inactive-tree}.

\begin{proposition}[Effect of region separation on the master infimum]
\label{prop:app-region-separation-limit}
For a fixed finite catalog $\mathcal S^t$, let $z_t$ denote the infimum of the exact master \eqref{eq:partial-catalog-master} and $z_t(\varepsilon)$ that of the separated master with $\varepsilon=\varepsilon_{\mathrm{CR}}>0$.
As the margin decreases to zero, the separated master infimum approaches the exact infimum monotonically from above.
Specifically,
\[
z_t\le z_t(\varepsilon_1)\le z_t(\varepsilon_2)
\quad\text{for }0<\varepsilon_1<\varepsilon_2,
\qquad
\lim_{\varepsilon\downarrow0}z_t(\varepsilon)=z_t.
\]
If the exact master attains a finite minimum, there exists $\bar\varepsilon>0$ such that the separated master attains the same minimum for every $0<\varepsilon\le\bar\varepsilon$.
\end{proposition}

\begin{proof}
Reducing the positive margin in \eqref{eq:inactive-separated-block} relaxes the inactive block while still requiring a strictly violated row.
Writing $\mathcal F_{\mathcal S^t,\varepsilon}$ for the separated feasible set, we have
\[
\mathcal F_{\mathcal S^t,\varepsilon_2}
\subseteq\mathcal F_{\mathcal S^t,\varepsilon_1}
\subseteq\mathcal F_{\mathcal S^t}
\qquad (0<\varepsilon_1<\varepsilon_2),
\]
which proves the inequalities for the infima.

Fix any $(x,y)\in\mathcal F_{\mathcal S^t}$.
If all pairs are active, choose any $\bar\varepsilon>0$.
Otherwise, select one strictly violated row for each inactive pair and let $\bar\varepsilon$ be the smallest magnitude of these violations.
This threshold is positive because the catalog is finite.
The point remains feasible for every $0<\varepsilon\le\bar\varepsilon$.
Consequently,
\[
\mathcal F_{\mathcal S^t}
=\bigcup_{\varepsilon>0}\mathcal F_{\mathcal S^t,\varepsilon},
\qquad
z_t=\inf_{\varepsilon>0}z_t(\varepsilon)
=\lim_{\varepsilon\downarrow0}z_t(\varepsilon),
\]
where the last equality follows from monotonicity.
If the chosen point is an exact master optimizer, it remains optimal throughout this interval by feasible-set inclusion.
\end{proof}

The threshold depends on the chosen point and can shrink to zero along a sequence approaching an unattained infimum.
In Subsection~\ref{subsec:nonattainment-separation}, the first separated master has minimum $8+2\varepsilon$ for $0<\varepsilon\le1$.
Reducing the margin brings this value closer to $8$, yet no positive margin recovers that unattained infimum.

\emph{Effect of feasibility tolerances.}
At $\tau=8$, the inactive witness test requires $0\le-\varepsilon$.
If a row violation of up to $\delta$ is accepted, this test can incorrectly admit the boundary point whenever $\varepsilon\le\delta$.

Even a slightly larger margin can be insufficient because errors in the basis equation and the witness inequality can combine.
At $\tau=8$, allowing an absolute violation of at most $\delta$ in the basis equation $2z_{s_1}=8-\tau$ and the witness inequality gives
\[
|2z_{s_1}|\le\delta,
\qquad
z_{s_1}\le-\varepsilon+\delta.
\]
The value $z_{s_1}=-\delta/2$ satisfies both tests when $\varepsilon\le3\delta/2$.

When the pair is active, the follower objective enters the comparison constraint in \eqref{eq:app-indicator-active}.
Here $\psi(y)\le-2z_{s_1}-4$, so the coefficient $-2$ doubles the effect of a response error.
At $\tau=8$, using $-\delta/2$ in place of zero raises the right-hand side from $-4$ to $-4+\delta$ even before allowing for error in the comparison itself.
Increasing $\varepsilon$ cannot correct this error because the margin enters only the inactive block.

The experiments use $\varepsilon_{\mathrm{CR}}=10^{-4}$ (Subsection~\ref{subsec:app-computational-reporting}), compared with the default absolute feasibility tolerance of $10^{-6}$ in Gurobi~12.0 \citep{gurobi2026manual}.
The example illustrates why the choice of margin depends on row scaling and coefficients as well as the solver tolerance.
Since a positive margin can exclude better bilevel-feasible decisions, numerical gap closure alone cannot certify global bilevel optimality.

\clearpage
\section{Literature example of Tsai et al.}
\label{app:prs-example}

For completeness, we restate the LP--MILP numerical example presented in Section~3.3, Equation~(10), of \citet{tsai2026prs}, distributed under the \href{https://creativecommons.org/licenses/by/4.0/}{CC BY 4.0} license.
The numerical coefficients and variable domains are retained, with the formulation rewritten using the notation of this work.
Let $x=(x_1,x_2)\in\mathbb R^2$, and let the follower decision be $y=(y_1,y_2)$ with $y_1\in\{0,1\}$ and $y_2\in\mathbb R$.

In the main-text notation, $y^{\mathsf Z}=y_1$ and $y^{\mathsf R}=y_2$; the column order in $H$ below is $(y_1,y_2)$.
The bilevel problem is
\begin{equation}
\label{eq:app-prs-bilevel}
\begin{aligned}
\min_{x,y}\quad
&28.1x_2+26.2y_2
\\
\text{s.t.}\quad
&-4.85\le x_1\le4.85,
\\
&-4.85\le x_2\le4.85,
\\
&y\in
\arg\min_{\tilde y_1,\tilde y_2}
\left\{
\tilde y_1-3.6\tilde y_2:
H\tilde y\le h+Tx,\;
\tilde y_1\in\{0,1\},\;
\tilde y_2\in\mathbb R
\right\}.
\end{aligned}
\end{equation}

The numerical data are
\[
H=
\begin{bmatrix}
-2.0 & 5.9\\
-3.0 & -3.0\\
7.1 & 4.7\\
0 & 2.0\\
0 & -10.0
\end{bmatrix},
\qquad
h=
\begin{bmatrix}
3\\
14.6\\
6.2\\
10.7\\
100
\end{bmatrix},
\]
and
\[
T=
\begin{bmatrix}
0 & -7.8\\
0 & -9\\
-4.7 & -2.4\\
-7.8 & -5.9\\
0 & 0
\end{bmatrix}.
\]

These coefficients define the instance used for the PPID outer-iteration trace in Subsection~\ref{subsec:literature-bound-progression}.

\clearpage
\section{Generated test families and computational design}
\label{app:computational-details}

This appendix specifies the two synthetic mixed-integer bilevel problem families used in Subsection~\ref{subsec:computational-experiments}, their coefficient generation, the computational study, and the procedure for the paired multiparametric comparison.
The supply-chain (SC) model extends the motivating example in \eqref{eq:app-supply-bilevel} and is representative of decentralized supply-chain formulations \citep{yue2017stackelberg}.
The asset-protection (AP) model introduces directly opposing leader and follower objectives.
The generated instances are intended to evaluate the general bilevel algorithm rather than reproduce a particular industrial supply chain or asset-protection application.

\subsection{Supply-chain model and instance generation}
\label{subsec:app-generated-supply-model}

Consider a complete bipartite network with $I$ suppliers and $J$ retail markets.
The leader chooses installed capacities $x_i^{\mathsf R}\ge0$ and supplier-opening decisions $x_i^{\mathsf Z}\in\{0,1\}$, for $i=1,\ldots,I$.
The follower chooses shipments $y_{ij}^{\mathsf R}\ge0$ on all $IJ$ routes and market-activation decisions $y_j^{\mathsf Z}\in\{0,1\}$, for $j=1,\ldots,J$.
The two-index shipment notation is a reshaping of the continuous follower vector in the main text.

Let $\overline C_i$ be the maximum capacity of supplier $i$, $D_j$ the maximum quantity that can be sold at market $j$, and $\overline B$ the system-wide installed-capacity limit.
Supplier-opening and unit capacity costs are denoted by $f_i$ and $c_i$, respectively.
The follower pays activation cost $a_j$ and earns net margin $b_{ij}$ per unit shipped.
The coefficients $d_{ij}^{1\mathsf R}$ and $d_j^{1\mathsf Z}$ specify the leader's valuation of the follower's shipments and market activations.
The generated optimistic bilevel problem is
\begin{equation}
\label{eq:app-generated-supply-bilevel}
\begin{aligned}
\min_{x,y}\quad
&\sum_{i=1}^{I}\bigl(c_i x_i^{\mathsf R}+f_i x_i^{\mathsf Z}\bigr)
 +\sum_{i=1}^{I}\sum_{j=1}^{J}d_{ij}^{1\mathsf R}y_{ij}^{\mathsf R}
 +\sum_{j=1}^{J}d_j^{1\mathsf Z}y_j^{\mathsf Z}\\
\text{s.t.}\quad
&0\le x_i^{\mathsf R}\le\overline C_i x_i^{\mathsf Z},\qquad i=1,\ldots,I,\\
&\sum_{i=1}^{I}x_i^{\mathsf R}\le\overline B,\qquad x^{\mathsf Z}\in\{0,1\}^{I},\\
&y\in\mathcal R_{I,J}(x),
\end{aligned}
\end{equation}
where the follower reaction set is
\begin{equation}
\label{eq:app-generated-supply-follower}
\begin{aligned}
\mathcal R_{I,J}(x):=\arg\min_{\tilde y}\quad
&\sum_{j=1}^{J}a_j\tilde y_j^{\mathsf Z}
 -\sum_{i=1}^{I}\sum_{j=1}^{J}b_{ij}\tilde y_{ij}^{\mathsf R}\\
\text{s.t.}\quad
&\sum_{i=1}^{I}\tilde y_{ij}^{\mathsf R}\le D_j\tilde y_j^{\mathsf Z},\qquad j=1,\ldots,J,\\
&\sum_{j=1}^{J}\tilde y_{ij}^{\mathsf R}\le x_i^{\mathsf R},\qquad i=1,\ldots,I,\\
&\tilde y^{\mathsf R}\in\mathbb R_+^{IJ},\qquad \tilde y^{\mathsf Z}\in\{0,1\}^{J}.
\end{aligned}
\end{equation}

The market constraints bound sales and do not impose mandatory demand satisfaction.
An inactive market receives no shipments.
Supplier shipments cannot exceed installed capacity, and the follower depends on the leader through these capacities alone.
All upper-level feasibility constraints involve only leader variables, as required by the problem class in \eqref{eq:milp-milp-bilevel}.
The optimistic convention selects a leader-preferred response when several follower responses attain the same minimum.
Unlike the particular coefficients in the motivating example, the generated family allows a nonzero leader valuation of follower market activation.
These are synthetic benchmark coefficients chosen to represent distinct economic objectives while retaining the same network structure.

The generated capacities and market limits are positive and finite.
Zero shipments are feasible for every fixed follower activation assignment and every leader-feasible capacity vector.
Moreover, each feasible shipment satisfies $0\le y_{ij}^{\mathsf R}\le\min\{\overline C_i,D_j\}$.
Thus every fixed-integer follower LP is nonempty and bounded, and the follower MILP attains a finite minimum over its finitely many activation assignments.
These properties concern the original model; attainment of master or node problems with strict inactive-region conditions remains subject to the assumptions stated in the main text.

The four variable-block dimensions are
\begin{equation}
\label{eq:app-generated-dimensions}
n_{x^{\mathsf R}}=I,\qquad n_{x^{\mathsf Z}}=I,\qquad
n_{y^{\mathsf R}}=IJ,\qquad n_{y^{\mathsf Z}}=J.
\end{equation}
The input formulation contains $2I+1$ leader inequalities and $IJ+I+J$ follower inequalities, including continuous-variable nonnegativity but excluding binary bounds and solver auxiliary variables.
There are no additional follower rows without continuous variables in this family.

\paragraph{Coefficient generation}
\label{subsec:app-supply-generation}

All base coefficients are sampled independently from the discrete uniform distributions in Table~\ref{tab:app-supply-generation}.
Here $\mathcal U_{\mathbb Z}[\ell,u]$ denotes the uniform distribution on the integers $\ell,\ell+1,\ldots,u$, including both endpoints.
The same distributions are used at every network size, so increasing the size adds suppliers, markets, and routes without changing the per-element coefficient ranges.

\begin{table}[H]
\centering
\small
\caption{Base coefficient distributions for the generated supply-chain family.}
\label{tab:app-supply-generation}
\begin{tabular}{@{}llc@{}}
\toprule
Parameter & Meaning & Distribution \\
\midrule
$\overline C_i$ & Supplier capacity limit & $\mathcal U_{\mathbb Z}[5,15]$ \\
$D_j$ & Market sales limit & $\mathcal U_{\mathbb Z}[4,12]$ \\
$f_i$ & Supplier-opening cost & $\mathcal U_{\mathbb Z}[6,20]$ \\
$c_i$ & Unit capacity cost & $\mathcal U_{\mathbb Z}[1,4]$ \\
$a_j$ & Follower market-activation cost & $\mathcal U_{\mathbb Z}[6,20]$ \\
$b_{ij}$ & Follower unit shipment margin & $\mathcal U_{\mathbb Z}[3,12]$ \\
\bottomrule
\end{tabular}
\end{table}

The capacity-budget fraction $\beta$ is sampled uniformly from $\{0.55,\allowbreak 0.60,\allowbreak 0.65,\allowbreak 0.70,\allowbreak 0.75,\allowbreak 0.80\}$, independently of the base coefficient draws.
The installed-capacity limit is then set to
\begin{equation}
\label{eq:app-supply-budget-generation}
\overline B=\max\left\{1,\left\lfloor\beta\sum_{i=1}^{I}\overline C_i\right\rfloor\right\}.
\end{equation}

The generated supply-chain family uses independently drawn leader coefficients
\begin{equation}\label{eq:app-supply-objective-regimes}
d_{ij}^{1\mathsf R}\sim\mathcal U_{\mathbb Z}[-8,4],\qquad d_j^{1\mathsf Z}\sim\mathcal U_{\mathbb Z}[-8,8].
\end{equation}
The leader's opening and capacity costs remain positive.
Negative leader coefficients reward the associated follower choices, and positive coefficients penalize them.
The independently varying capacity and demand limits, positive fixed costs, and aggregate capacity budget create competition for limited installed capacity and permit both active and inactive markets.
The coefficient ranges are synthetic design choices, not empirical cost estimates; no instances are rejected based on their realized alignment or computational difficulty.

\subsection{Asset-protection model and instance generation}
\label{subsec:app-asset-protection}

This family is a synthetic budgeted asset-protection model motivated by bilevel infrastructure protection and defensive resource-allocation formulations \citep{scaparra2008bilevel,zhuang2007balancing}.
For $n$ assets, let $U_i$ denote the exposure limit, $p_i$ the damage per unit of attack, $F_i$ the defender setup cost, and $f_i$ the attacker setup cost.
The defender first allocates protection quantities $h_i$ and selects binary setup decisions $z_i$ subject to a defense budget $B_D$.
After observing the protection decisions, the attacker allocates attack quantities $q_i$ and selects binary setup decisions $a_i$ subject to an attack budget $B_A$.
The two decision makers have directly opposing objectives: the defender minimizes total damage, while the attacker maximizes it.

In the notation of the general bilevel formulation, $(x^{\mathsf R},x^{\mathsf Z})=(h,z)$ and $(y^{\mathsf R},y^{\mathsf Z})=(q,a)$.
The resulting defender problem is
\begin{equation}
\label{eq:app-ap-leader}
\begin{aligned}
\min_{h,z,q,a}\quad
&\sum_{i=1}^n p_iq_i\\
\text{s.t.}\quad
&0\le h_i\le U_i z_i,\quad z_i\in\{0,1\},\quad i=1,\ldots,n,\\
&\sum_{i=1}^n(h_i+F_i z_i)\le B_D,\\
&(q,a)\in\mathcal R_{\rm AP}(h),
\end{aligned}
\end{equation}
where
\begin{equation}
\label{eq:app-ap-follower}
\begin{aligned}
\mathcal R_{\rm AP}(h):=\arg\min_{\tilde q,\tilde a}\quad
&-\sum_{i=1}^n p_i\tilde q_i\\
\text{s.t.}\quad
&0\le\tilde q_i\le U_i\tilde a_i,\quad \tilde a_i\in\{0,1\},\quad i=1,\ldots,n,\\
&\tilde q_i+h_i\le U_i,\quad i=1,\ldots,n,\\
&\sum_{i=1}^n(\tilde q_i+f_i\tilde a_i)\le B_A.
\end{aligned}
\end{equation}

The linking constraint $\tilde q_i+h_i\le U_i$ captures the interaction between the two decision makers: increasing protection reduces the residual exposure available for attack.
Both decision makers face a trade-off between concentrating resources on a few assets and distributing resources across several assets, since allocating a positive quantity to an asset requires incurring the corresponding setup cost.
For a fixed attack setup assignment, the attacker can allocate its remaining budget in decreasing order of unit damage, subject to the residual exposure limits.
Selecting the attack setup assignment, however, also requires accounting for the setup costs and available exposure.
The defender must therefore anticipate how protection decisions change the attacker's optimal target selection and resource allocation.
Protecting assets solely in decreasing order of unit damage need not minimize the resulting total damage, since the attacker may redirect resources toward other exposed assets.

At a fixed defense decision, all follower optima yield the same total damage, so optimistic tie selection does not change the leader's objective.
For a fixed attack setup assignment $a$, the follower feasible slice is nonempty if and only if
\[
\sum_{i=1}^n f_i a_i\le B_A.
\]
Indeed, whenever this condition holds, zero attack quantities are feasible.
Moreover, every feasible attack quantity satisfies $0\le q_i\le U_i-h_i\le U_i$.
Thus, every nonempty fixed-integer follower slice is bounded, and the all-zero attack assignment ensures that the follower problem is feasible at every leader-feasible decision.

\begin{table}[H]
\centering\small
\caption{Asset-protection coefficient distributions.}
\label{tab:app-ap-generation}
\begin{tabular}{@{}llc@{}}
\toprule
Parameter & Meaning & Distribution\\
\midrule
$U_i$ & Exposure limit & $\mathcal U_{\mathbb Z}[4,10]$\\
$p_i$ & Unit damage & $\mathcal U_{\mathbb Z}[2,9]$\\
$F_i$ & Defense setup cost & $\mathcal U_{\mathbb Z}[2,6]$\\
$f_i$ & Attack setup cost & $\mathcal U_{\mathbb Z}[2,6]$\\
\bottomrule
\end{tabular}
\end{table}

The coefficients are sampled independently from the distributions in Table~\ref{tab:app-ap-generation}.
The budgets are
\begin{equation}
\label{eq:app-ap-budgets}
B_D=\left\lfloor\frac{30\sum_i(U_i+F_i)}{100}\right\rfloor,\qquad
B_A=\left\lfloor\frac{35\sum_i(U_i+f_i)}{100}\right\rfloor.
\end{equation}
The generated inputs satisfy
\[
0\le B_D<\sum_{i=1}^n(U_i+F_i),
\qquad
B_A>\max_{i=1,\ldots,n}f_i.
\]
The first condition prevents the defender from fully protecting all assets, while the second ensures that the attacker can incur the setup cost and allocate a positive attack quantity to any asset with remaining exposure.
Together with positive damage coefficients, these conditions ensure that some positive damage remains possible under every feasible defense decision.
The coefficient distributions and budget fractions are synthetic design choices rather than calibrated application data.

\subsection{Benchmark design}
\begin{table}[H]
\centering\small\setlength{\tabcolsep}{4pt}
\caption{Dimensions of generated input formulations. Continuous nonnegativity rows are included, while binary bounds and solver auxiliary variables are excluded.}\label{tab:app-input-dimensions}
\begin{tabular}{@{}lrrrrrrr@{}}\toprule
Family & $n_{x^R}$ & $n_{x^Z}$ & $n_{y^R}$ & $n_{y^Z}$ & $m_x$ & $m_g$ & Linking rows\\\midrule
SC $I\times J$ & $I$ & $I$ & $IJ$ & $J$ & $2I+1$ & $IJ+I+J$ & $I$\\
AP $n$ & $n$ & $n$ & $n$ & $n$ & $2n+1$ & $3n+1$ & $n$\\\bottomrule
\end{tabular}
\end{table}
Both families have $m_0=0$ separately stored parameter-only follower rows.
Using the coefficient vectors $d_y^j:=((d^{j\mathsf R})^\top,(d^{j\mathsf Z})^\top)^\top$ introduced in Subsection~\ref{subsec:computational-experiments}, the objective alignment is
\begin{equation}\label{eq:app-objective-alignment}
\alpha=\frac{(d_y^1)^\top d_y^2}{\|d_y^1\|_2\|d_y^2\|_2},
\end{equation}
where both coefficient vectors are nonzero for the generated instances. For SC the vectors contain the shipment and activation coefficients, excluding leader capacity and opening costs. For AP, $d_y^1=(p^\top,0^\top)^\top$ and $d_y^2=(-p^\top,0^\top)^\top$, so $\alpha=-1$. As noted in the main text, the two families also differ in model dimensions and constraint structures. The experiment does not isolate the effect of alignment. Table~\ref{tab:ppid-S1} gives the realized alignment ranges and dimensions of all generated groups.

\paragraph{Benchmark suites}\label{subsec:app-benchmark-suites}

The study contains three fixed illustrations and 65 generated instances, grouped into the suites in Table~\ref{tab:app-benchmark-suites}.
Instances are generated reproducibly using recorded random seeds, with no result-dependent replacement of inputs.
Suite A uses identical input data for PPID and the explicit multiparametric comparison.
Suites B and C increase problem size while retaining the generation rules of the two families.
The actual seeds, generated instances, and execution settings are retained with the computational records.

\begin{table}[H]
\centering\small
\caption{Fixed publication design and recorded PPID outcomes.}\label{tab:app-benchmark-suites}
\setlength{\tabcolsep}{4pt}
\begin{tabular}{@{}lp{0.31\linewidth}crr@{}}\toprule
Group & Sizes & \shortstack{Replicate\\indices} & Count & \shortstack{Numerically\\converged}\\\midrule
Fixed illustrations & Three manuscript examples & Fixed & 3 & 3\\
A: SC comparison & $2\times2,3\times3$ & 401--403 & 6 & 6\\
A: AP comparison & 2, 3, 4 assets & 401--403 & 9 & 9\\
B: SC scaling & $4\times4$ through $8\times8$ & 501--505 & 25 & 14\\
C: AP scaling & 8, 10, 12, 14, 16 assets & 501--505 & 25 & 23\\\midrule
Total & & & 68 & 55\\\bottomrule
\end{tabular}
\end{table}

\begin{table}[htbp]
\centering\small
\caption{Dimensions and objective alignment of the generated instances.}
\label{tab:ppid-S1}
\setlength{\tabcolsep}{4pt}
\begin{tabular}{@{}lrrrrr@{}}
\toprule
Size & Cases & Leader C/B & Follower C/B & Rows U/L & Range of $\alpha$ \\
\midrule
SC2 & 3 & 2/2 & 4/2 & 5/8 & -0.312 to 0.275 \\
SC3 & 3 & 3/3 & 9/3 & 7/15 & 0.156 to 0.468 \\
AP2 & 3 & 2/2 & 2/2 & 5/7 & -1.000 \\
AP3 & 3 & 3/3 & 3/3 & 7/10 & -1.000 \\
AP4 & 3 & 4/4 & 4/4 & 9/13 & -1.000 \\
SC4 & 5 & 4/4 & 16/4 & 9/24 & 0.153 to 0.503 \\
SC5 & 5 & 5/5 & 25/5 & 11/35 & 0.166 to 0.492 \\
SC6 & 5 & 6/6 & 36/6 & 13/48 & 0.174 to 0.489 \\
SC7 & 5 & 7/7 & 49/7 & 15/63 & 0.133 to 0.374 \\
SC8 & 5 & 8/8 & 64/8 & 17/80 & 0.224 to 0.476 \\
AP8 & 5 & 8/8 & 8/8 & 17/25 & -1.000 \\
AP10 & 5 & 10/10 & 10/10 & 21/31 & -1.000 \\
AP12 & 5 & 12/12 & 12/12 & 25/37 & -1.000 \\
AP14 & 5 & 14/14 & 14/14 & 29/43 & -1.000 \\
AP16 & 5 & 16/16 & 16/16 & 33/49 & -1.000 \\
\bottomrule
\end{tabular}\par\smallskip
\begin{minipage}{0.98\linewidth}\footnotesize C/B gives continuous and binary variable counts. U/L gives upper- and lower-level constraint rows, including continuous nonnegativity rows and excluding separately stored binary bounds. Solver auxiliary variables are excluded. Alignment compares objective coefficients on follower variables only.\end{minipage}
\end{table}

\subsection{Computational settings and comparison procedure}
\label{subsec:app-computational-reporting}

We compare both PPID master solution strategies on the same 65 generated instances.
On the 15 Suite A instances, we also compare tree-based PPID with explicit multiparametric construction and regional optimization.
We run the cases sequentially on the workstation described in Subsection~\ref{subsec:computational-experiments}, with a separate budget of 3,600~s per method and instance.
We solve all LPs and MILPs with Gurobi~12.0.3 \citep{gurobi2026manual} using one solver thread.

\paragraph{PPID settings}
Both implementations limit PPID to 10,000 outer iterations.
PPID reserves 5~s for termination, which explains recorded times slightly below 3,600~s for time-limited runs.

The separation margin $\varepsilon_{\mathrm{CR}}=10^{-4}$ in \eqref{eq:inactive-separated-block} affects master feasibility (Subsection~\ref{subsec:region-separation-tolerances}).
The outer test compares the recorded leader objective and master bound with an absolute tolerance of $10^{-4}$.
The follower comparison uses $\tau_\psi=10^{-4}$ to compare the proposed follower objective with the value returned by the primary follower solve.
For optimistic tie-breaking, a second solve minimizes the leader objective subject to a follower objective at most $10^{-6}$ above the primary value.
This solve has a time limit of 60~s.
If the tie-breaking solve reaches its time limit without establishing optimality, the response obtained from the primary follower solve is retained.

\paragraph{Master solution strategies}
The tree-based procedure (Section~\ref{sec:master-tree}) branches on activity indicators and reuses node information as the catalog grows.
The full-indicator formulation solves one MILP per master call, determining the activity indicators jointly for all pairs in the working catalog $\mathcal S^t$.
Both procedures implement the activity conditions in \eqref{eq:app-indicator-active} and \eqref{eq:app-indicator-inactive}.
For each inactive pair, the full-indicator implementation selects exactly one witness, even if several rows qualify.
Any one qualifying row establishes inactivity, so this choice preserves the feasible $(x,y)$ pairs.

Both procedures request zero absolute and relative MIP gaps for the master or node MILPs, subject to solver tolerances.
They share the same initialization, follower verification, extraction procedure (Appendix~\ref{app:extraction}), and stopping rules.
We compare total PPID runtimes because different master solutions can lead to different working catalogs.

\paragraph{Explicit multiparametric comparison}
Following the multiparametric solution principle of \citet{avraamidou2019multiparametric}, we use PPOPT~1.6.12 \citep{kenefake2022ppopt} with one core to construct the fixed-integer follower regions.

For SC, we construct the fixed-integer follower regions over the projected capacity domain defined by $0\le x_i^{\mathsf R}\le\overline C_i$ and $\sum_i x_i^{\mathsf R}\le\overline B$.
For AP, we construct the regions over the parameter domain defined by $0\le h_i\le U_i$ and impose the defense budget and setup constraints in each regional MILP.
We exclude attack assignments whose total setup cost exceeds $B_A$.
In both families, every retained follower-integer assignment is feasible throughout the corresponding parameter domain, since setting all continuous follower variables to zero provides a feasible response.

Let $K$ be the set of retained follower-integer assignments.
For each $k\in K$, let $\mathcal I_k$ index its regions, with domain $\mathcal D_{ki}$ and full follower value $v_{ki}$ for region $i$.
The value $v_{ki}$ includes the objective contribution of the fixed assignment $k$.
Both the domain and the value depend only on the continuous leader variables $x^{\mathsf R}$.
After numerically checking coverage for each assignment, we enumerate combinations $c=(i_k)_{k\in K}$ with one region $i_k\in\mathcal I_k$ per assignment.
For each combination, we solve the upper-level MILP
\begin{equation}
\label{eq:app-paired-regional-milp}
\begin{aligned}
\min_{x,y}\quad
&F(x,y)\\
\text{s.t.}\quad
&x\in X,\qquad y\in\mathcal P(x),\\
&x^{\mathsf R}\in\mathcal D_{k i_k},\qquad k\in K,\\
&\psi(y)\le v_{k i_k}(x^{\mathsf R}),\qquad k\in K.
\end{aligned}
\end{equation}
With exact coverage, every feasible $x$ admits a combination whose regions all contain $x^{\mathsf R}$.
If the regional values are exact, their minimum equals $\psi^\star(x)$.
The comparisons in \eqref{eq:app-paired-regional-milp} and follower feasibility therefore enforce follower optimality.
Retaining $y$ permits optimistic selection among follower optima.

For every improving candidate, we check primal feasibility and solve the original follower problem at the candidate leader decision.
Upon completion, we return the best verified leader objective.
For the domain LPs, coverage checks, regional MILPs, and follower checks outside PPOPT, we set the feasibility, integrality, and optimality tolerances to $10^{-9}$ and both MIP gaps to zero.
Coverage and candidate validation use a tolerance of $10^{-6}$.

\paragraph{Timing and objective agreement}
Regional construction (Map) and subsequent processing (Post) share the 3,600~s budget.
Post includes coverage verification, model construction, regional optimization, and follower checks.
The total is Map plus Post and excludes worker startup, input loading, parameter-domain preparation, and map-file input and output.
Table~\ref{tab:ppid-1} counts agreement only if enumeration finishes and the resulting leader objective is within $3\times10^{-4}$ of both the master bound $LB_{\varepsilon}$ and the leader objective $U_{\mathrm{run}}$ recorded by tree-based PPID.

\clearpage
\subsection{Computational results}
\label{subsec:app-computational-results}

\paragraph{Numerical convergence}
Tree-based PPID reaches numerical convergence on 55 of 68 inputs, including the three illustrations and 52 of the 65 generated instances.
The remaining 13 runs reach the time limit.
With the full-indicator formulation, PPID converges on 41 of the 65 generated instances.
Tree-based PPID converges on all 41 and on 11 additional instances in Suites B and C.

Table~\ref{tab:ppid-master-comparison} compares runtimes when both procedures converge.
Let $T_{\mathrm{ind}}$ and $T_{\mathrm{tree}}$ be the total PPID runtimes with the full-indicator formulation and the tree-based procedure, respectively.
For each such instance, the percentage reduction in runtime is
\[
100\,\frac{T_{\mathrm{ind}}-T_{\mathrm{tree}}}{T_{\mathrm{ind}}}.
\]
Across the 26 instances in Suites B and C for which both procedures converge, the median reduction is $35.19\%$.

\paragraph{Individual runs and computational effort}
Tables~\ref{tab:ppid-S2}--\ref{tab:ppid-S6} report individual results for tree-based PPID in Suites B, C, and A, respectively.
They give the leader objectives, catalog sizes, and node visits recorded at termination.
The asterisk for SC8-501 has the same meaning as in Table~\ref{tab:ppid-3}.
At the saved leader decision, the independent follower check gives a different leader objective from the one recorded during the run.

\begin{table}[htbp]
\centering\small
\caption{Individual results for tree-based PPID in Suite B.}
\label{tab:ppid-S2}
\setlength{\tabcolsep}{4pt}
\begin{tabular*}{\linewidth}{@{\extracolsep{\fill}}lrrrrrl@{}}
\toprule
Instance & $\alpha$ & \shortstack{Recorded\\objective} & Time (s) & \shortstack{Catalog\\size} & \shortstack{Node\\visits} & Status \\
\midrule
SC4-501 & 0.325 & $-49.00$ & 0.04 & 0 & 0 & Conv. \\
SC4-502 & 0.153 & $-43.00$ & 0.45 & 6 & 31 & Conv. \\
SC4-503 & 0.503 & $-53.00$ & 0.71 & 14 & 80 & Conv. \\
SC4-504 & 0.348 & $-49.00$ & 0.20 & 3 & 11 & Conv. \\
SC4-505 & 0.439 & $-19.00$ & 1.14 & 11 & 63 & Conv. \\
SC5-501 & 0.166 & $-36.00$ & 5.64 & 42 & 221 & Conv. \\
SC5-502 & 0.168 & $-61.00$ & 3.06 & 23 & 150 & Conv. \\
SC5-503 & 0.492 & $-32.00$ & 151.92 & 78 & 342 & Conv. \\
SC5-504 & 0.331 & $-6.00$ & 7.04 & 41 & 584 & Conv. \\
SC5-505 & 0.168 & $-68.00$ & 262.32 & 110 & 1,039 & Conv. \\
SC6-501 & 0.270 & $-11.00$ & 23.17 & 50 & 918 & Conv. \\
SC6-502 & 0.288 & $-87.00$ & 3,595.18 & 96 & 192 & Limit \\
SC6-503 & 0.429 & $-28.67$ & 147.05 & 92 & 2,616 & Conv. \\
SC6-504 & 0.489 & $-5.33$ & 108.10 & 80 & 1,550 & Conv. \\
SC6-505 & 0.174 & $-59.80$ & 150.74 & 106 & 1,168 & Conv. \\
SC7-501 & 0.133 & $-25.00$ & 3,595.60 & 163 & 326 & Limit \\
SC7-502 & 0.265 & 19.00 & 3,595.73 & 184 & 368 & Limit \\
SC7-503 & 0.304 & $-83.00$ & 3,596.19 & 185 & 5,354 & Limit \\
SC7-504 & 0.155 & 85.00 & 3,595.40 & 136 & 272 & Limit \\
SC7-505 & 0.374 & $-52.00$ & 3,596.06 & 174 & 1,413 & Limit \\
SC8-501$^{*}$ & 0.242 & $-72.00$ & 3,595.62 & 138 & 380 & Limit \\
SC8-502 & 0.224 & 17.00 & 3,595.41 & 115 & 230 & Limit \\
SC8-503 & 0.476 & 60.00 & 3,595.34 & 99 & 198 & Limit \\
SC8-504 & 0.331 & 53.00 & 3,596.21 & 200 & 400 & Limit \\
SC8-505 & 0.361 & 52.00 & 3,595.97 & 174 & 348 & Limit \\
\bottomrule
\end{tabular*}\par\smallskip
\begin{minipage}{\linewidth}\footnotesize
Conv. denotes numerical convergence and Limit denotes termination at the time limit.
The objective is the leader value recorded during the run.
Table~\ref{tab:ppid-3} reports the final gaps for time-limited runs.
The asterisk identifies SC8-501, for which the independent follower check gives a different leader objective at the saved decision.
\end{minipage}
\end{table}

\begin{table}[htbp]
\centering\small
\caption{Individual results for tree-based PPID in Suite C.}
\label{tab:ppid-S3}
\setlength{\tabcolsep}{4pt}
\begin{tabular*}{\linewidth}{@{\extracolsep{\fill}}lrrrrrl@{}}
\toprule
Instance & $\alpha$ & \shortstack{Recorded\\objective} & Time (s) & \shortstack{Catalog\\size} & \shortstack{Node\\visits} & Status \\
\midrule
AP8-501 & $-1.000$ & 66.24 & 2.62 & 27 & 275 & Conv. \\
AP8-502 & $-1.000$ & 119.20 & 1.24 & 18 & 103 & Conv. \\
AP8-503 & $-1.000$ & 81.20 & 2.07 & 22 & 286 & Conv. \\
AP8-504 & $-1.000$ & 128.40 & 1.58 & 22 & 126 & Conv. \\
AP8-505 & $-1.000$ & 88.00 & 1.60 & 24 & 253 & Conv. \\
AP10-501 & $-1.000$ & 130.00 & 5.25 & 38 & 501 & Conv. \\
AP10-502 & $-1.000$ & 99.00 & 3.54 & 25 & 328 & Conv. \\
AP10-503 & $-1.000$ & 134.33 & 5.47 & 45 & 792 & Conv. \\
AP10-504 & $-1.000$ & 146.09 & 13.85 & 65 & 1,957 & Conv. \\
AP10-505 & $-1.000$ & 112.00 & 2.00 & 23 & 194 & Conv. \\
AP12-501 & $-1.000$ & 156.61 & 27.13 & 78 & 4,130 & Conv. \\
AP12-502 & $-1.000$ & 135.83 & 44.67 & 96 & 5,246 & Conv. \\
AP12-503 & $-1.000$ & 136.77 & 167.06 & 154 & 21,106 & Conv. \\
AP12-504 & $-1.000$ & 159.62 & 143.55 & 141 & 18,649 & Conv. \\
AP12-505 & $-1.000$ & 182.82 & 22.23 & 74 & 2,628 & Conv. \\
AP14-501 & $-1.000$ & 203.37 & 256.71 & 192 & 25,370 & Conv. \\
AP14-502 & $-1.000$ & 162.00 & 356.52 & 205 & 37,319 & Conv. \\
AP14-503 & $-1.000$ & 183.74 & 789.22 & 266 & 62,237 & Conv. \\
AP14-504 & $-1.000$ & 165.86 & 362.10 & 192 & 19,303 & Conv. \\
AP14-505 & $-1.000$ & 247.71 & 503.47 & 228 & 38,335 & Conv. \\
AP16-501 & $-1.000$ & 178.09 & 2,646.36 & 354 & 151,740 & Conv. \\
AP16-502 & $-1.000$ & 242.79 & 3,597.63 & 393 & 158,996 & Limit \\
AP16-503 & $-1.000$ & 161.80 & 753.97 & 263 & 57,394 & Conv. \\
AP16-504 & $-1.000$ & 203.45 & 3,597.50 & 377 & 152,717 & Limit \\
AP16-505 & $-1.000$ & 205.00 & 1,317.26 & 303 & 77,119 & Conv. \\
\bottomrule
\end{tabular*}\par\smallskip
\begin{minipage}{\linewidth}\footnotesize
Conv. denotes numerical convergence and Limit denotes termination at the time limit.
The objective is the leader value recorded during the run.
Table~\ref{tab:ppid-3} reports the final gaps for time-limited runs.
\end{minipage}
\end{table}

\begin{table}[htbp]
\centering\small
\caption{Individual results for tree-based PPID in Suite A.}
\label{tab:ppid-S6}
\setlength{\tabcolsep}{4pt}
\begin{tabular*}{\linewidth}{@{\extracolsep{\fill}}lrrrr@{}}
\toprule
Instance & \shortstack{Recorded\\objective} & Time (s) & \shortstack{Catalog\\size} & \shortstack{Node\\visits} \\
\midrule
SC2-401 & $-3.40$ & 0.101 & 3 & 8 \\
SC2-402 & 0.00 & 0.092 & 2 & 7 \\
SC2-403 & $-25.00$ & 0.076 & 2 & 3 \\
SC3-401 & $-15.00$ & 0.231 & 7 & 15 \\
SC3-402 & $-51.00$ & 0.035 & 0 & 0 \\
SC3-403 & $-2.00$ & 0.176 & 3 & 11 \\
AP2-401 & 12.00 & 0.053 & 1 & 3 \\
AP2-402 & 8.00 & 0.050 & 1 & 3 \\
AP2-403 & 16.00 & 0.048 & 1 & 3 \\
AP3-401 & 28.00 & 0.079 & 3 & 8 \\
AP3-402 & 63.00 & 0.089 & 3 & 8 \\
AP3-403 & 24.80 & 0.123 & 4 & 10 \\
AP4-401 & 30.00 & 0.141 & 5 & 16 \\
AP4-402 & 40.00 & 0.102 & 3 & 8 \\
AP4-403 & 36.00 & 0.094 & 3 & 9 \\
\bottomrule
\end{tabular*}\par\smallskip
\begin{minipage}{\linewidth}\footnotesize
All 15 instances meet the numerical termination criterion.
Tables~\ref{tab:ppid-S7}--\ref{tab:ppid-S9} report the multiparametric comparison.
\end{minipage}
\end{table}

\FloatBarrier

Table~\ref{tab:ppid-S4} distinguishes node visits, formulation builds, and solver calls.
Each call to \textsc{ProcessNode} counts as one visit.
A visit can reuse a stored solution without a new solve, while a numerical retry can require an additional solver call.

\begin{table}[htbp]
\centering\small
\caption{Median node-processing and optimization counts for tree-based PPID.}
\label{tab:ppid-S4}
\setlength{\tabcolsep}{4pt}
\begin{tabular*}{\linewidth}{@{\extracolsep{\fill}}lrrrrr@{}}
\toprule
Size & Iterations & Visits & Builds & Node calls & All calls \\
\midrule
SC2 & 2 & 7 & 6 & 6 & 14 \\
SC3 & 3 & 11 & 10 & 11 & 22 \\
AP2 & 1 & 3 & 2 & 3 & 6 \\
AP3 & 3 & 8 & 6 & 8 & 17 \\
AP4 & 3 & 9 & 8 & 9 & 20 \\
SC4 & 6 & 31 & 28 & 23 & 43 \\
SC5 & 42 & 342 & 338 & 333 & 570 \\
SC6 & 92 & 1,168 & 1,146 & 1,103 & 1,428 \\
SC7 & 174 & 368 & 368 & 368 & 924 \\
SC8 & 138 & 348 & 348 & 348 & 805 \\
AP8 & 22 & 253 & 236 & 222 & 294 \\
AP10 & 38 & 501 & 466 & 448 & 564 \\
AP12 & 96 & 5,246 & 5,152 & 4,847 & 5,139 \\
AP14 & 205 & 37,319 & 37,138 & 36,642 & 37,265 \\
AP16 & 354 & 151,740 & 151,440 & 149,825 & 150,895 \\
\bottomrule
\end{tabular*}\par\smallskip
\begin{minipage}{\linewidth}\footnotesize
Medians include all instances of each size.
Visits include revisits, and builds include new formulations and copies.
Node calls count solver optimizations within node processing.
All calls include the other recorded optimizations as well.
Retries count separately.
\end{minipage}
\end{table}

\begin{figure}[tbp]
\centering
\includegraphics[width=\linewidth]{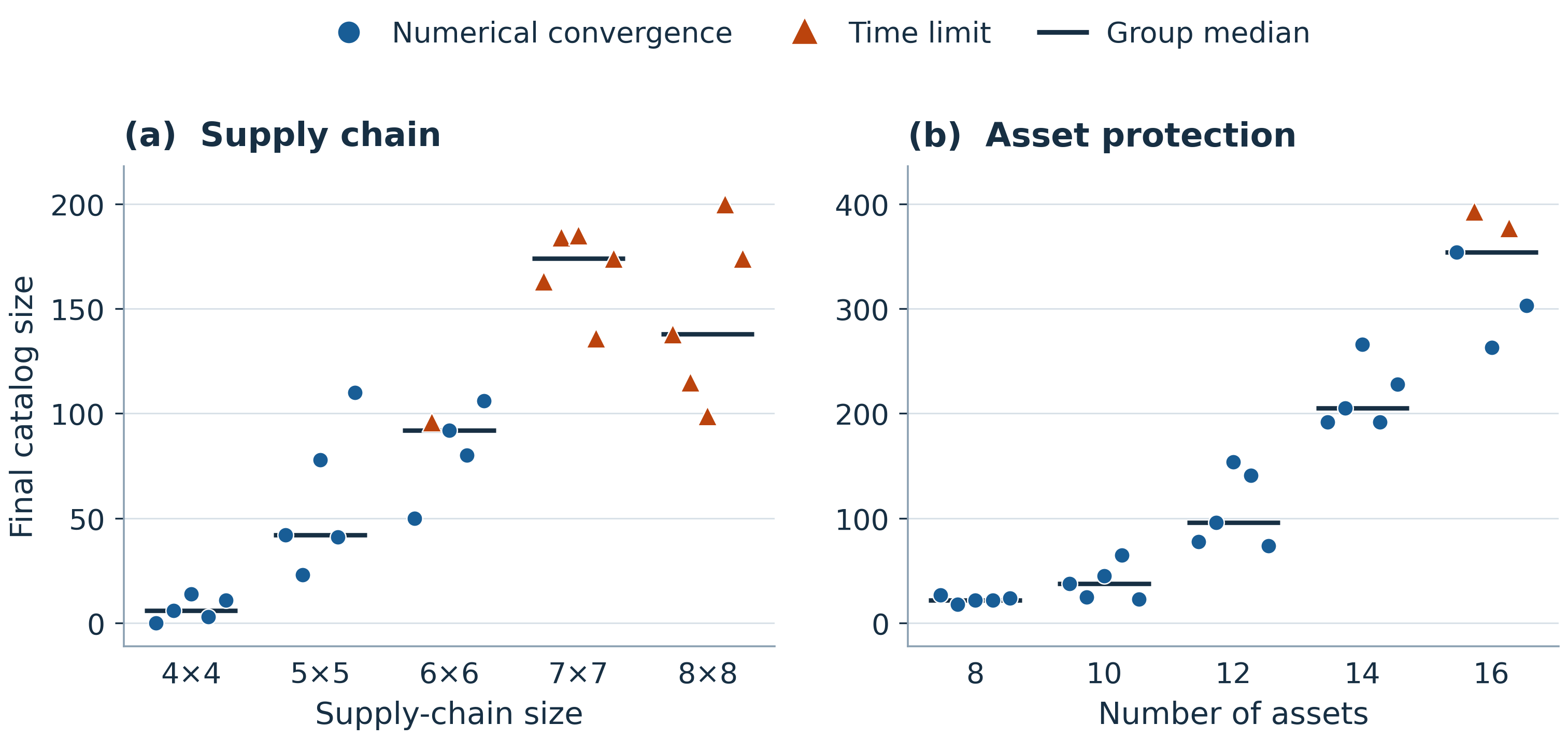}
\caption{Final working-catalog size for each scaling instance.
Circles denote numerical convergence and triangles denote time limits.
Short horizontal lines mark the median over all five instances of each size.}
\label{fig:app-catalog-sizes}
\end{figure}

\begin{figure}[tbp]
\centering
\includegraphics[width=\linewidth]{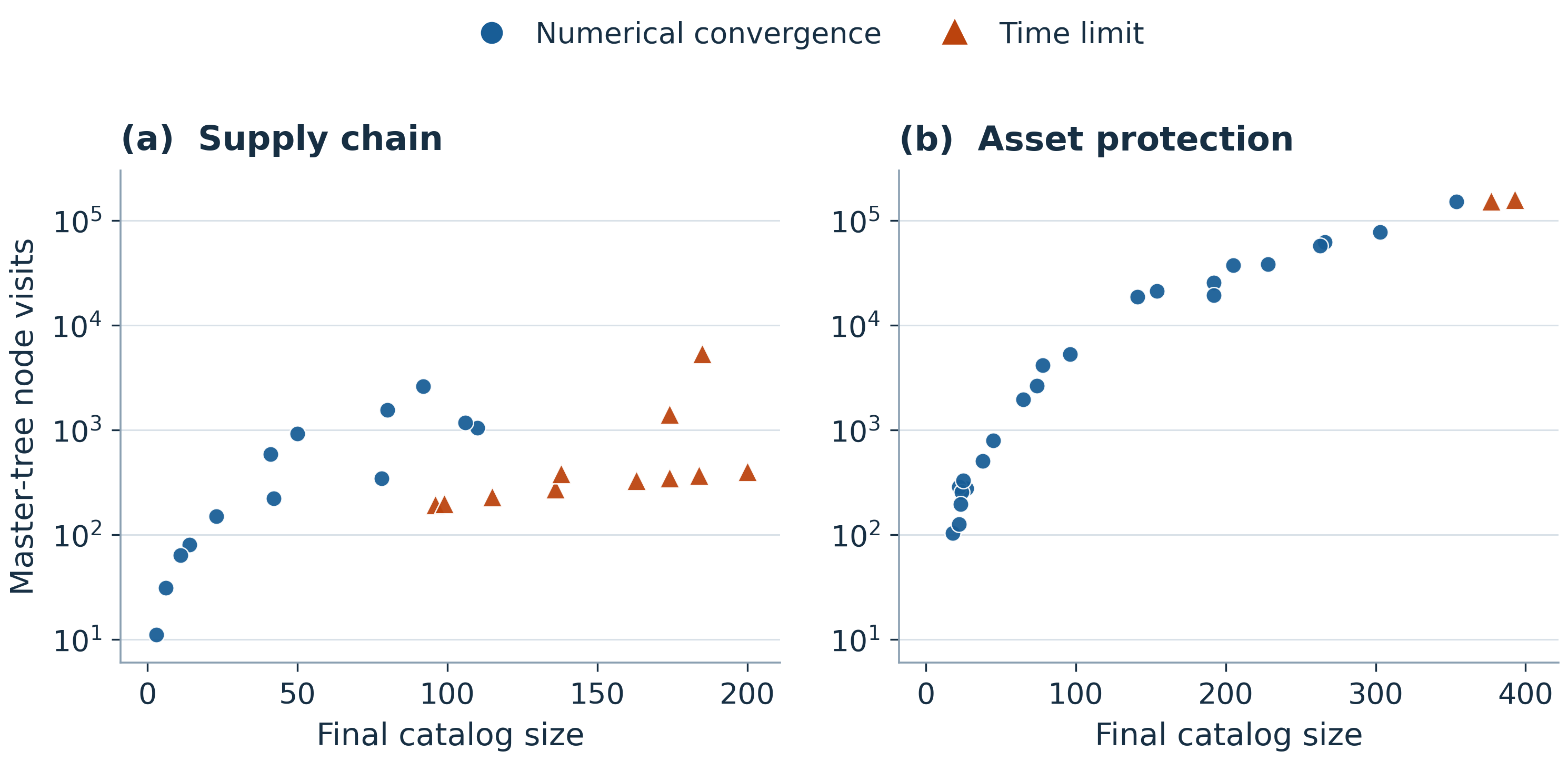}
\caption{Cumulative master-tree node visits and final catalog size for the scaling instances.
Circles denote numerical convergence and triangles denote time limits.
SC4-501 terminates at initialization with zero visits, which cannot be shown on the logarithmic scale.}
\label{fig:app-catalog-visits}
\end{figure}

Table~\ref{tab:ppid-S5} separates computation time into node construction, solver optimization within node processing, other node-processing work, other master work, and work outside the master.
For each size, we sum the time spent on each component across all instances, including time-limited runs, and divide by the total runtime for that size.
Figure~\ref{fig:computational-runtime} shows the first two components separately and combines the last three as other work.
Figures~\ref{fig:app-catalog-sizes} and~\ref{fig:app-catalog-visits} show the final catalog sizes and cumulative node visits for the scaling instances.

\begin{table}[htbp]
\centering\small
\caption{Distribution of computation time for tree-based PPID (\%).}
\label{tab:ppid-S5}
\setlength{\tabcolsep}{4pt}
\begin{tabular*}{\linewidth}{@{\extracolsep{\fill}}lrrrrr@{}}
\toprule
Size & Build & Optimize & Other node & Other master & Outside master \\
\midrule
SC2 & 12.82 & 4.31 & 2.91 & 1.04 & 78.93 \\
SC3 & 8.42 & 13.20 & 4.67 & 0.97 & 72.74 \\
AP2 & 14.41 & 1.35 & 1.65 & 0.56 & 82.02 \\
AP3 & 12.63 & 4.15 & 3.26 & 1.26 & 78.69 \\
AP4 & 12.92 & 4.99 & 3.67 & 1.26 & 77.16 \\
SC4 & 8.09 & 37.97 & 10.49 & 0.87 & 42.58 \\
SC5 & 1.34 & 92.36 & 0.97 & 2.65 & 2.69 \\
SC6 & 0.57 & 98.29 & 0.50 & 0.04 & 0.61 \\
SC7 & 0.31 & 96.27 & 0.32 & 2.71 & 0.39 \\
SC8 & 0.10 & 98.31 & 0.03 & 1.11 & 0.45 \\
AP8 & 10.47 & 38.53 & 6.64 & 1.28 & 43.08 \\
AP10 & 17.56 & 48.03 & 9.61 & 1.56 & 23.25 \\
AP12 & 36.54 & 38.63 & 16.04 & 1.08 & 7.71 \\
AP14 & 42.19 & 36.76 & 16.18 & 0.74 & 4.13 \\
AP16 & 47.17 & 34.13 & 16.48 & 0.50 & 1.72 \\
\bottomrule
\end{tabular*}\par\smallskip
\begin{minipage}{\linewidth}\footnotesize
The five components are mutually exclusive.
Build and Optimize refer to formulation construction and solver time within node processing, respectively.
Percentages use pooled times, including time-limited runs.
Rounding may cause row totals to differ from 100\%.
\end{minipage}
\end{table}

\begin{figure}[tbp]
\centering
\includegraphics[width=\linewidth]{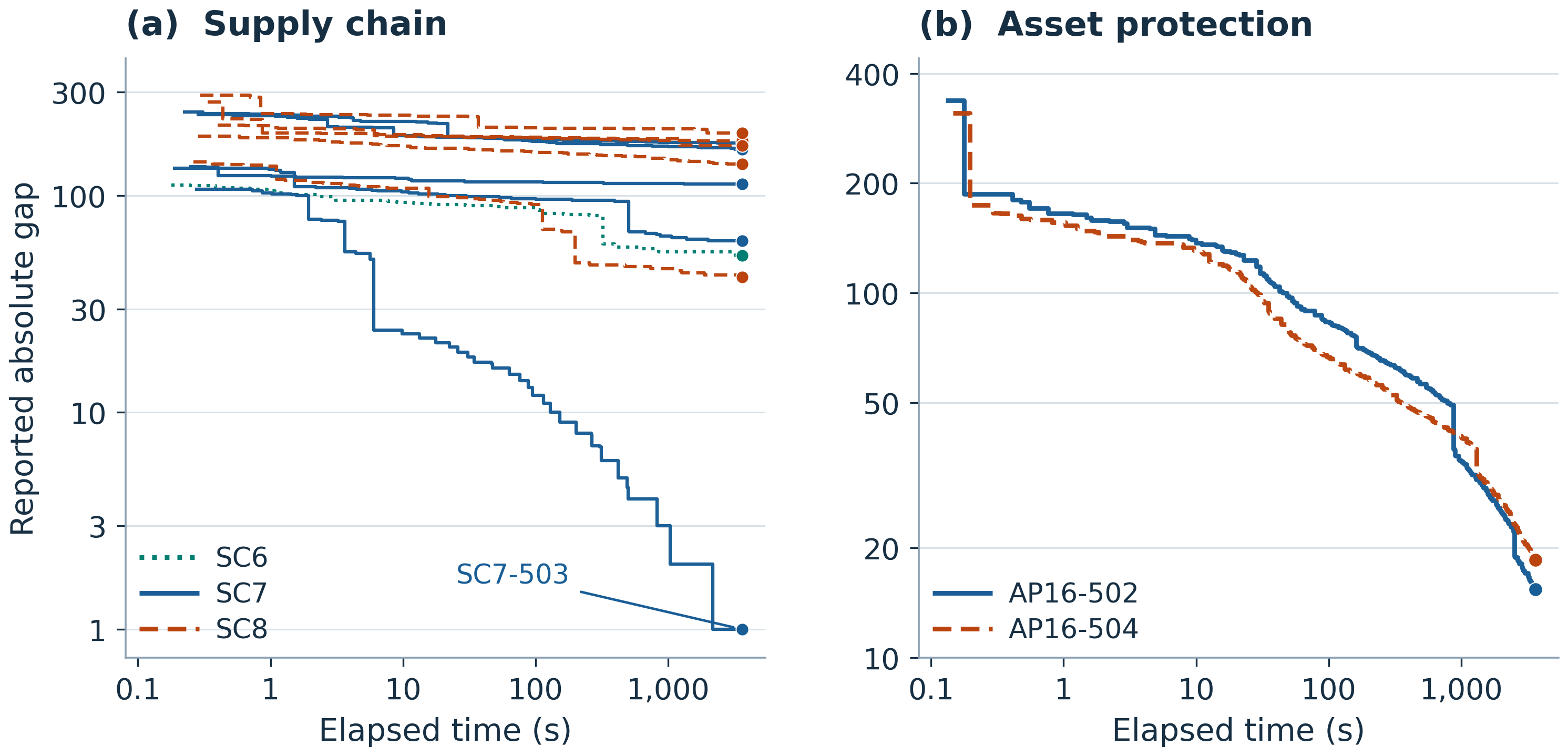}
\caption{Reported absolute gaps for the 13 time-limited runs of tree-based PPID.
Each trajectory represents one instance, and the terminal marker gives its final recorded gap.
Both axes are logarithmic, with separate gap scales for the two families.}
\label{fig:app-all-time-limit-gaps}
\end{figure}

Figure~\ref{fig:app-all-time-limit-gaps} reports the absolute numerical gap $\max\{0,U_{\mathrm{run}}-LB_{\varepsilon}\}$ for each of the 13 time-limited runs of tree-based PPID.
The gaps use the recorded iteration values and final endpoints and are subject to the region-separation qualification in Subsection~\ref{subsec:nonattainment-separation}.

\FloatBarrier

\begin{figure}[tbp]
\centering
\includegraphics[width=\linewidth]{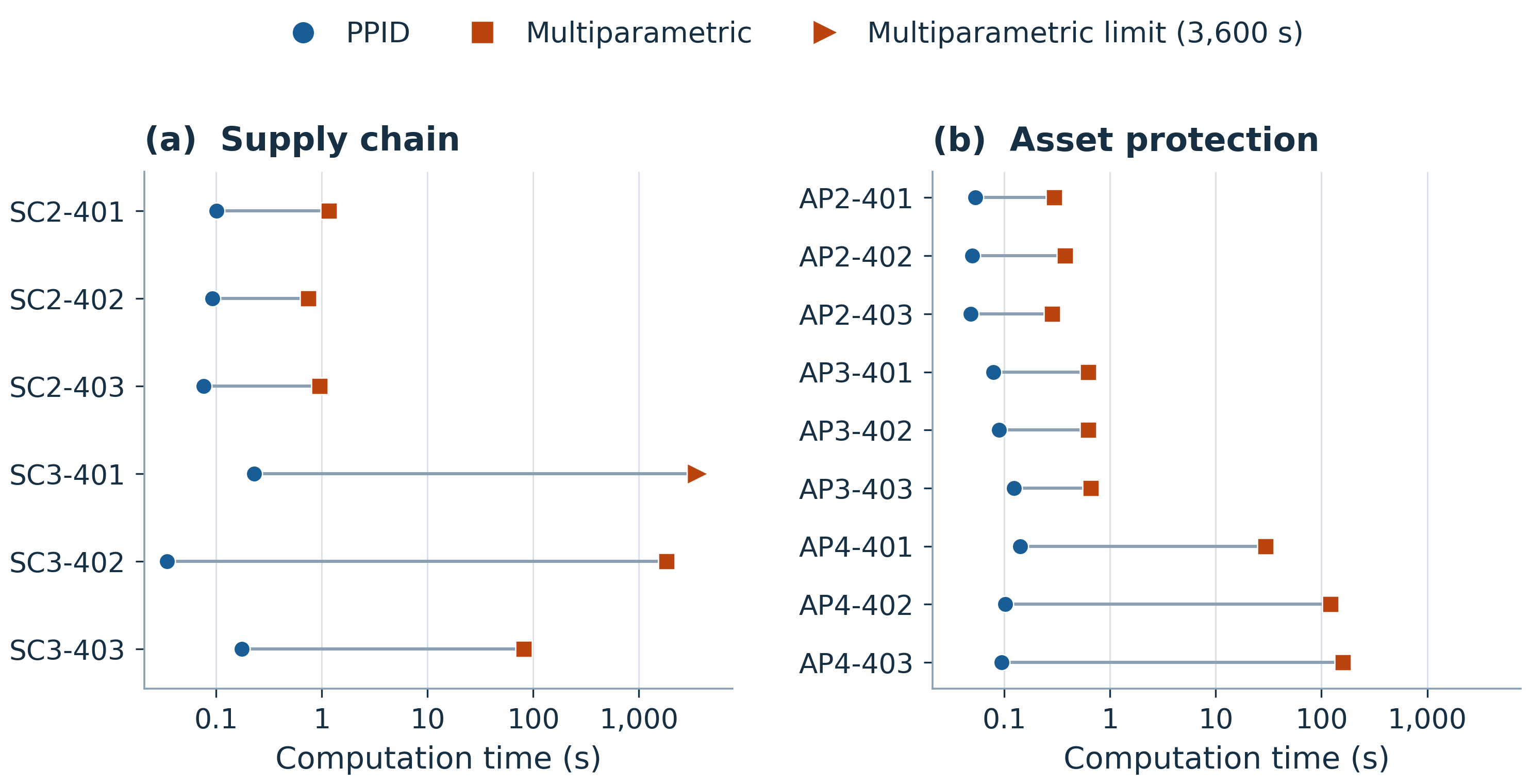}
\caption{Paired computation times for tree-based PPID and the multiparametric approach on Suite A.
Blue circles indicate PPID times, orange squares indicate completed multiparametric runs, and the right-pointing triangle marks the time limit for SC3-401.
Lines connect observations for the same instance.}
\label{fig:app-paired-times}
\end{figure}

\paragraph{Explicit multiparametric comparison}
Tables~\ref{tab:ppid-S7} and~\ref{tab:ppid-S8} report individual computation times, regional enumeration counts, and comparison outcomes for Suite A.
PPOPT completed regional construction for all 15 instances.
Regional processing finished for 14 instances, and all 14 met the objective agreement criterion in Subsection~\ref{subsec:app-computational-reporting}.
For SC3-401, the time limit interrupted enumeration after 4,379,375 of 5,472,000 combinations ($80.03\%$).
The best verified objective was $-15.00$, equal to the value recorded by tree-based PPID (Table~\ref{tab:ppid-S9}).
SC3-401 is excluded from the agreement count because enumeration was incomplete.
Figure~\ref{fig:app-paired-times} compares the individual computation times.

\begin{table}[htbp]
\centering\small
\caption{Individual computation times for Suite A.}
\label{tab:ppid-S7}
\setlength{\tabcolsep}{3pt}
\begin{tabular*}{\linewidth}{@{\extracolsep{\fill}}lrrrrr@{}}
\toprule
Instance & PPID (s) & Map (s) & Post (s) & Loop (s) & Total (s) \\
\midrule
SC2-401 & 0.101 & 0.797 & 0.375 & 0.328 & 1.172 \\
SC2-402 & 0.092 & 0.672 & 0.078 & 0.047 & 0.750 \\
SC2-403 & 0.076 & 0.766 & 0.187 & 0.156 & 0.953 \\
SC3-401 & 0.231 & 55.156 & $\geq$3,544.844 & 3,544.547 & $\geq$3,600.000 \\
SC3-402 & 0.035 & 67.016 & 1,760.297 & 1,760.032 & 1,827.313 \\
SC3-403 & 0.176 & 54.297 & 27.015 & 26.890 & 81.312 \\
AP2-401 & 0.053 & 0.250 & 0.047 & 0.016 & 0.297 \\
AP2-402 & 0.050 & 0.297 & 0.078 & 0.047 & 0.375 \\
AP2-403 & 0.048 & 0.235 & 0.047 & 0.015 & 0.282 \\
AP3-401 & 0.079 & 0.485 & 0.140 & 0.093 & 0.625 \\
AP3-402 & 0.089 & 0.469 & 0.156 & 0.109 & 0.625 \\
AP3-403 & 0.123 & 0.532 & 0.125 & 0.078 & 0.657 \\
AP4-401 & 0.141 & 1.156 & 28.375 & 28.281 & 29.531 \\
AP4-402 & 0.102 & 1.281 & 120.171 & 120.046 & 121.452 \\
AP4-403 & 0.094 & 1.203 & 158.390 & 158.312 & 159.593 \\
\bottomrule
\end{tabular*}\par\smallskip
\begin{minipage}{\linewidth}\footnotesize
PPID refers to the tree-based procedure.
Map, Post, Loop, and Total refer to the multiparametric approach.
Total equals Map plus Post.
Loop is part of Post and includes regional MILP solves, follower checks, and bookkeeping.
For SC3-401, $\geq$ indicates a lower bound on completion time, and Loop gives the time recorded before termination.
\end{minipage}
\end{table}

\begin{table}[htbp]
\centering\small
\caption{Regional enumeration counts and comparison outcomes for Suite A.}
\label{tab:ppid-S8}
\setlength{\tabcolsep}{3pt}
\begin{tabular*}{\linewidth}{@{\extracolsep{\fill}}lrrrrl@{}}
\toprule
Instance & Pairs & Regions & Combinations & Finished & Outcome \\
\midrule
SC2-401 & 3 & 18 & 280 & 280 & matched \\
SC2-402 & 2 & 9 & 18 & 18 & matched \\
SC2-403 & 2 & 14 & 128 & 128 & matched \\
SC3-401 & 7 & 80 & 5,472,000 & 4,379,375 & post timeout \\
SC3-402 & 0 & 66 & 2,094,400 & 2,094,400 & matched \\
SC3-403 & 3 & 34 & 31,104 & 31,104 & matched \\
AP2-401 & 1 & 5 & 2 & 2 & matched \\
AP2-402 & 1 & 10 & 20 & 20 & matched \\
AP2-403 & 1 & 5 & 4 & 4 & matched \\
AP3-401 & 3 & 16 & 90 & 90 & matched \\
AP3-402 & 3 & 16 & 90 & 90 & matched \\
AP3-403 & 4 & 16 & 60 & 60 & matched \\
AP4-401 & 5 & 37 & 31,104 & 31,104 & matched \\
AP4-402 & 3 & 40 & 124,416 & 124,416 & matched \\
AP4-403 & 3 & 41 & 165,888 & 165,888 & matched \\
\bottomrule
\end{tabular*}\par\smallskip
\begin{minipage}{\linewidth}\footnotesize
The Pairs column gives the final catalog size for tree-based PPID.
The Regions column counts regional descriptions returned by PPOPT.
The Combinations column gives the product of the region counts over all retained assignments.
The Finished column counts completed combinations.
Matched denotes a completed run with objective agreement within $3\times10^{-4}$ of both reported PPID endpoints.
\end{minipage}
\end{table}

\begin{table}[htbp]
\centering\small
\caption{Progress of the multiparametric approach at the time limit on SC3-401.}
\label{tab:ppid-S9}
\setlength{\tabcolsep}{3pt}
\begin{tabular*}{\linewidth}{@{\extracolsep{\fill}}lrrrrr@{}}
\toprule
Instance & Processed & Required & Done (\%) & \shortstack{Best\\verified} & PPID \\
\midrule
SC3-401 & 4,379,375 & 5,472,000 & 80.03 & $-15.00$ & $-15.00$ \\
\bottomrule
\end{tabular*}\par\smallskip
\begin{minipage}{\linewidth}\footnotesize
Processed and Required count regional combinations.
Best verified gives the best verified leader objective available to the multiparametric approach at termination.
PPID gives the leader objective recorded by the tree-based procedure.
\end{minipage}
\end{table}

\FloatBarrier

\subsection{Numerical tolerances and independent checks}
\label{subsec:app-numerical-checks}

The asterisk in Table~\ref{tab:ppid-3} highlights how two responses with nearly equal follower values can give substantially different leader objectives.
We first check the follower response at the saved leader decision and then examine how small changes in that decision affect the result.
All checks were performed after the timed runs and leave the reported objectives, runtimes, and termination statuses unchanged.

\paragraph{Independent follower evaluation}
The separation margin $\varepsilon_{\mathrm{CR}}$ affects the feasible set of the master, as discussed in Subsection~\ref{subsec:region-separation-tolerances}.
For the independent checks, we use the original follower problems \eqref{eq:app-generated-supply-follower} and \eqref{eq:app-ap-follower}, which contain no separation margin.

For each of the 65 generated instances and each master solution strategy, we fixed the continuous leader variables at their stored floating-point values.
These variables determine the follower constraints in both families.
We represented each stored value by its exact rational equivalent, enumerated the follower activation patterns, and evaluated each feasible fixed-integer problem using rational arithmetic.
For SC, we solved a transportation problem for each set of active markets.
For AP, we allocated the remaining attack budget in decreasing order of unit damage, subject to the residual exposure limits.
When evaluating the leader objective, we selected the most favorable response among all follower optima.

We compared the resulting minimum follower objective with the follower objective of the recorded response.
For all 13 time-limited runs of tree-based PPID in Table~\ref{tab:ppid-3}, the absolute difference was at most $3\times10^{-4}$.
Of the 130 runs across both master solution strategies, five had differences above $10^{-4}$.
All five reached the time limit and together involved four distinct instances.
Only the full-indicator run on SC6-502 exceeded $3\times10^{-4}$.

\paragraph{Sensitivity of the leader objective on SC8-501}
In the tree-based run marked with an asterisk in Table~\ref{tab:ppid-3}, the seventh installed capacity was approximately $14.9999$.
At the saved decision, activating markets $\{2,4,5\}$ gives a follower objective of approximately $-184.999600$.
Activating $\{2,5,8\}$ gives a slightly worse follower value of approximately $-184.999500$.
The first assignment is optimal for the follower and gives a leader objective of $-51.00$.
The recorded response gives a leader objective of $-72.00$, while its follower objective exceeds the minimum by approximately $1.01\times10^{-4}$.

Using $-51.00$ with the same reported master bound of $-114.00$ increases the absolute gap from $42.00$ to $63.00$ and the relative gap from $58.33\%$ to $123.53\%$.
Increasing only the seventh capacity to $15$ makes the two assignments tie at a follower objective of $-185$.
Optimistic selection then gives the leader objective $-72.00$.
This calculation recovers the reported value at a different feasible leader decision.

\paragraph{Accuracy of the follower solve on SC6-502}
To investigate the discrepancy on SC6-502, we repeated the follower solve at the leader decision saved in iteration~27 of the full-indicator run.
The entry for SC6-502 in Table~\ref{tab:ppid-3} refers to the separate tree-based run.
The primary solve returned $-394.998800$ with a lower bound of approximately $-394.9994167$.
The relative gap of $1.56\times10^{-6}$ satisfied the solver's relative stopping criterion of $10^{-4}$, although the absolute gap was approximately $6.17\times10^{-4}$.
Optimistic tie-breaking selected a response with follower objective $-394.998799$.
Independent enumeration gave $-394.999200$.
The resulting absolute discrepancy is
\[
\underbrace{4.00\times10^{-4}}_{\text{primary solve}}
+
\underbrace{1.00\times10^{-6}}_{\text{tie-breaking}}
=
4.01\times10^{-4}.
\]
The PPID comparison tolerance $\tau_\psi$ in Subsection~\ref{subsec:app-computational-reporting} measures agreement with the primary value returned by the solver.
It does not bound the error in that value.

\paragraph{Numerically converged runs}
On the 41 instances for which both implementations converged, the largest absolute difference between their recorded leader objectives was approximately $2.39\times10^{-6}$.
Inclusion in the paired runtime comparison in Table~\ref{tab:ppid-master-comparison} depended only on numerical convergence of both runs.

Agreement between the two runs does not guarantee that the stored floating-point coordinates preserve a follower tie.
For example, in the tree-based run on SC5-501, the two best activation patterns differ in follower value by approximately $8.88\times10^{-16}$ at the saved capacities.
Treating the stored values as exact gives a leader objective of $61.00$.
Replacing the two positive capacities by $4/3$ and $32/3$ restores the tie and gives the recorded leader objective of $-36.00$ under optimistic selection.

We therefore also examined the $52+41=93$ numerically converged runs at nearby feasible leader decisions.
For each continuous leader coordinate, we computed the closest rational approximation with denominator at most $10^4$ and used it only if the change was at most $10^{-12}$.
For AP, if the resulting allocation exceeded the defense budget by at most $10^{-12}$, we subtracted the excess from the largest allocation.
This procedure yielded feasible leader decisions for 92 runs.
In these runs, each coordinate changed by less than $10^{-12}$, and the independently evaluated optimistic leader objective differed from the recorded value by less than $6.1\times10^{-6}$.
In the remaining run (tree-based PPID on SC6-501), the saved binary opening decision for supplier~6 was approximately $6.57\times10^{-7}$.
Opening only supplier~2 at capacity $3.5$ changed each leader coordinate by less than $3.6\times10^{-6}$ and gave a leader objective of $-11.00$.

The nearby decisions demonstrate that the recorded leader objectives can be reproduced to the stated accuracy.
This agreement does not establish the same objective at the original saved coordinates, validate earlier pruning decisions, or certify global bilevel optimality.

\clearpage
\bibliographystyle{elsarticle-harv}
\bibliography{references}
\end{document}